\documentclass[12pt]{article}

\usepackage{graphicx} 
\usepackage{amsmath,amssymb,amsthm,esint,dsfont,cancel,mathtools}

\usepackage[english]{babel}
\usepackage{lmodern}
\usepackage[T1]{fontenc}
\usepackage[utf8]{inputenc}
\usepackage{color}

\usepackage[top=3cm, bottom=3cm, inner=2.7cm, outer=2.7cm,headsep=0.75cm,footskip=1.25cm]{geometry}

\usepackage{caption}
\ifnum\pdfshellescape=1
  \usepackage[mode=buildnew]{standalone} 
\else
  \usepackage{standalone} 
\fi
\usepackage{csquotes}
\usepackage{enumerate}
\usepackage[shortlabels]{enumitem}

\usepackage{microtype} 

\DeclareUnicodeCharacter{211D}{$\mathbb{R}$}
\DeclareUnicodeCharacter{0393}{$\Gamma$}

\usepackage[backend=biber,style=numeric,isbn=false,alldates=year,url=false,doi=false,eprint=false,giveninits=true,maxbibnames=50]{biblatex}
\usepackage[hypertexnames=false,colorlinks=true, allcolors=blue]{hyperref}
\hypersetup{unicode,colorlinks=true,linkcolor=blue,citecolor=blue,pdfauthor={Bronsard-Monteil-Pegon-Stantejsky},pdftitle={Ginzburg-Landau with heavily penalized divergence}}

\usepackage{tikz}
\usetikzlibrary{calc}
\usetikzlibrary{decorations.pathreplacing}
\usetikzlibrary{arrows.meta}
\usepackage{pgfplots}
\pgfplotsset{compat=1.18}
\definecolor{nred}{RGB}{120,0,60}    %
\definecolor{nblue}{RGB}{50,100,200} %
\definecolor{ngrey}{RGB}{94,106,113} %
\definecolor{ngold}{RGB}{250,190,90} %

\usepackage{xcolor}

\usepackage[capitalize,nameinlink,noabbrev]{cleveref}

\usepackage[normalem]{ulem}

\newcommand{\amdelete}[1]{%
  \ifmmode
    \textcolor{orange}{\cancel{#1}}%
  \else
    \textcolor{orange}{\sout{#1}}%
  \fi
}

\newcommand{\mpegdelete}[1]{%
  \ifmmode
    \textcolor{red}{\cancel{#1}}%
  \else
    \textcolor{red}{\sout{#1}}%
  \fi
}

\usepackage{mdframed}
\newmdenv[
frametitle={TO REMOVE:},
linecolor=orange,
backgroundcolor=orange!5,
fontcolor=orange,
linewidth=1pt
]{amDelete}
\newmdenv[
frametitle={TO ADD:},
linecolor=orange,
backgroundcolor=orange!5,
fontcolor=orange,
linewidth=1pt
]{amAdd}
\newmdenv[
frametitle={TO REMOVE:},
linecolor=red,
backgroundcolor=red!5,
fontcolor=red,
linewidth=1pt
]{mpegDelete}
\newmdenv[
frametitle={TO ADD},
linecolor=red,
backgroundcolor=red!5,
fontcolor=red,
linewidth=1pt
]{mpegAdd}

\newcommand{\bmcomment}[1]{}

\newcommand{\ds}[1]{{\color{blue}#1}}

\DeclarePairedDelimiter{\abs}{\lvert}{\rvert}
\DeclarePairedDelimiter{\norm}{\lVert}{\rVert}
\DeclarePairedDelimiter{\seminorm}{[}{]}

\newcommand{\strongcom}[1]{}

\newcommand{\R}{\mathbb{R}}
\newcommand{\Z}{\mathbb{Z}}
\newcommand{\Sp}{\mathbb{S}}
\newcommand{\T}{\mathbb{T}}

\newcommand{\eps}{\varepsilon}

\newcommand{\be}{\begin{equation}}
\newcommand{\ee}{\end{equation}}
\newcommand{\C}{\mathbb{C}}
\newcommand{\lt}{\left}
\newcommand{\rt}{\right}
\newcommand{\mc}{\mathcal}
\newcommand{\oo}{\infty}
\newcommand{\vhi}{\varphi}
\newcommand{\nb}{\nabla}
\newcommand{\pt}{\partial}
\newcommand{\cd}{\cdot}
\newcommand{\sm}{\setminus}
\newcommand{\sub}{\subset}
\newcommand{\dw}{\downarrow}
\newcommand{\up}{\uparrow}
\newcommand{\ol}{\overline}
\newcommand{\olr}{\overline r}
\newcommand{\olc}{\overline C}
\newcommand{\hatC}{\widehat C}
\newcommand{\longto}{\longrightarrow}
\newcommand{\void}{\varnothing}
\newcommand{\Co}{\mc{C}}
\newcommand{\Om}{\Omega}
\newcommand{\om}{\omega}

\newcommand{\te}{\theta}
\newcommand{\e}{_\eps}
\newcommand{\loc}{_{\Loc}}
\newcommand{\pf} {_\#} 
\newcommand{\we}{\wedge}

\newcommand{\Ne}{\mathcal{N}}
\newcommand{\dif}{\mathop{}\!\mathrm{d}}
\newcommand{\flt}{\mathrm{flat}}

\newcommand{\D}{\mathcal{D}}
\newcommand{\G}{\mathcal{G}}
\newcommand{\h}{\mathcal{H}}

\newcommand{\B}{\mathcal{B}}

\newcommand{\cR}{\mathcal{R}}

\DeclareMathOperator{\F}{F}
\DeclareMathOperator{\E}{E}
\DeclareMathOperator{\GL}{GL}
\DeclareMathOperator{\AG}{AG}

\DeclareMathOperator{\Id}{Id}
\DeclareMathOperator{\dist}{dist}

\DeclareMathOperator{\Loc}{loc}
\DeclareMathOperator{\VMO}{VMO}

\DeclareMathOperator{\OO}{O}

\DeclareMathOperator{\Div}{div}
\DeclareMathOperator{\Cur}{curl}
\DeclareMathOperator{\supp}{supp}

\DeclareMathOperator{\Tr}{Tr}

\DeclareMathOperator{\Ind}{Ind}
\DeclareMathOperator{\Det}{Det}
\DeclareMathOperator{\ENT}{ENT}
\DeclareMathOperator{\Leb}{Leb}

\newcommand{\st}{\stackrel}

\newcommand{\les}{\lesssim}

\def\XXint#1#2#3{{\setbox0=\hbox{$#1{#2#3}{\int}$}
     \vcenter{\hbox{$#2#3$}}\kern-.5\wd0}}

\numberwithin{equation}{section} 

\makeatletter
\newif\ifoldtl
\ifdefined\pdfstrcmp
  \ifnum\pdfstrcmp{\fmtversion}{2026-01-01}<0 \oldtltrue \fi
\fi
\ifoldtl
  \usepackage{thmtools}
  \declaretheorem[name=Theorem,numberwithin=section]{theorem}
  \declaretheorem[name=Lemma,numberlike=theorem]{lemma}
  \declaretheorem[name=Proposition,numberlike=theorem]{proposition}
  \declaretheorem[name=Corollary,numberlike=theorem]{corollary}
  \declaretheorem[name=Definition,numberlike=theorem,style=definition]{definition}
  \declaretheorem[name=Remark,numberlike=theorem,style=remark]{remark}
\else
  \theoremstyle{plain}
  \newtheorem{theorem}{Theorem}[section]
  \newtheorem{lemma}[theorem]{Lemma}
  \newtheorem{proposition}[theorem]{Proposition}
  \newtheorem{corollary}[theorem]{Corollary}
  \theoremstyle{definition}
  \newtheorem{definition}[theorem]{Definition}
  \theoremstyle{remark}
  \newtheorem{remark}[theorem]{Remark}
\fi
\makeatother

\crefname{theorem}{Theorem}{Theorems}
\crefname{lemma}{Lemma}{Lemmas}
\crefname{proposition}{Proposition}{Propositions}
\crefname{corollary}{Corollary}{Corollaries}
\crefname{definition}{Definition}{Definitions}
\crefname{remark}{Remark}{Remarks}
\crefname{equation}{}{}
\crefname{enumi}{}{}

\title{On a Ginzburg--Landau energy with heavily penalized divergence and tangential anchoring}

\author{%
  Lia Bronsard\thanks{bronsard@mcmaster.ca}\,~\textsuperscript{1},
  Benoît Merlet\thanks{benoit.merlet@univ-lille.fr}\,~\textsuperscript{2},
  Antonin Monteil\thanks{antonin.monteil@u-pec.fr}\,~\textsuperscript{3}\\
  Marc Pegon\thanks{marc.pegon@univ-lille.fr}\,~\textsuperscript{2},
  and Dominik Stantejsky\thanks{dominik.stantejsky@univ-lorraine.fr}\,~\textsuperscript{4}\\[0.5em]
  {\tiny\textsuperscript{1} Department of Mathematics and Statistics, McMaster University,
    Hamilton, ON L8S 4L8, Canada}\\[-6pt]
  {\tiny\textsuperscript{2} Université de Lille, Laboratoire Paul Painlevé, UMR 8524 CNRS, Inria,
    F-59000 Lille, France}\\[-6pt]
  {\tiny\textsuperscript{3} Université Paris-Est Créteil Val-de-Marne, Laboratoire d'Analyse et de Mathématiques Appliquées, Bâtiment P, 94010 Créteil, France}\\[-6pt]
  {\tiny\textsuperscript{4} Université de Lorraine, Institut Élie Cartan de Lorraine,
    UMR 7502 CNRS, 54506 Vandœuvre-lès-Nancy Cedex, France}}

\date{}

\begin{document}

\maketitle

\begin{abstract}
We study an energy functional in two dimensions motivated by models of liquid crystals with highly
disparate elastic constants. The energy consists of the classical Ginzburg--Landau functional
augmented by a quadratic divergence penalization term with a coefficient $1\les k\e\les
\log(1/\eps)$. We consider configurations with tangential boundary conditions in a moderate energy
regime corresponding to the minimal number of topological defects induced by the geometry of the
domain.

In this regime, the model exhibits a rigidity phenomenon that goes beyond the classical
Ginzburg--Landau theory. While the latter only yields weak compactness of the order parameter and
convergence of Jacobians to sums of Dirac masses, we prove strong $L^4$-compactness of the order
parameter and we provide a refined description of the defect structures. Our results reveal a close
connection with the theory of the Aviles--Giga functional, in particular a compensated regularity phenomenon.
\end{abstract}
\medskip

\noindent\textbf{Keywords:} Ginzburg--Landau functional, Aviles--Giga functional,
compensated compactness, entropy production, vortices, tangential boundary conditions, liquid crystals.

\medskip
\noindent\textbf{2020 Mathematics Subject Classification:}
35B25, 35B40, 35J60, 49J45, 82D30.

\setcounter{tocdepth}{2}

\clearpage

\tableofcontents

\section{Introduction}
\label{S1}

In this article we are interested in studying a variational model of Ginzburg--Landau type that
arises from both theoretical as well as physical motivations.
Adding a penalization of the divergence (or curl) to the classical Ginzburg--Landau energy with diverging weight yields a formal connection to the Aviles--Giga functional which inspires many of the methods used in this article.
The physical motivation comes from a liquid crystal model in which the elastic constants exhibit high disparity.
The most studied models take into account the elastic properties of the material solely via a Dirichlet-type energy, often called the \emph{one-constant approximation}.
Certain types of liquid crystals such as discotic lyotropic or bent-core (banana) liquid crystals may exhibit elastic properties that cannot be explained by the one-constant approximation as the elastic constants differ by a factor of $10$ and higher \cite{Babakhanova2017,Dietrich2020,Gleeson2014,Paparini2023,Zhou2012}.
A model taking into account unequal elastic constants can be stated as
\begin{align*}
\dfrac{k_s}2 \int_\Om (\Div u)^2
+
\dfrac{k_b}2 \int_\Om (\Cur u)^2
\, ,
\end{align*}
where $k_s,k_b$ are material constants encoding the energetic cost associated to splaying or bending deformations.
The regime we study, $k_s\gg k_b$, 
corresponds physically to favouring bend over splay and is observed in many physical experiments, see for example \cite{Babakhanova2017} or \cite[Table 1]{Dietrich2020} as well as \cite[Table 7]{Gleeson2014}.

The model under consideration can be stated as follows: let $\Om\subset\R^2$ be a bounded connected domain of class $\Co^{2,1}$ and let $k\e$ be a family of positive numbers indexed by $\eps\in(0,1/2]$.
We define the following Ginzburg--Landau energy with a $L^2$-penalization of the divergence:
\[
\E\e(u)\coloneqq\GL\e(u)+\dfrac{k\e}2 \int_\Om (\Div u)^2\,,
\]
for  $u\in W^{1,2}(\Om,\R^2)$ and  where $\GL\e(u)$ is the classical Ginzburg--Landau energy:
\[
\GL\e(u)\coloneqq\dfrac12 \int_\Om |\nb u|^2\, +\dfrac1{4\eps^2}\int_\Om  (1-|u|^2)^2\,.
\]
Note that we replaced the integral of $(\Div u)^2+(\Cur u)^2$ by the integral of $|\nabla u|^2$ using a null-Lagrangian and $k\e=\frac{k_s-k_b}{k_b}$.

We enforce tangential boundary conditions: denoting by $\nu$ the exterior unit normal to $\pt\Om$, we consider the space
\[
W^{1,2}_T(\Om,\R^2)\coloneqq \lt\{u\in W^{1,2}(\Om,\R^2): u\cd \nu=0\text{ on }\pt\Om\rt\}.
\]

Energies of the form $\E\e$ have been studied previously for a variety of boundary conditions and regimes for $k\e$.
In \cite{CK13} the regime $k\e=k_0$ with Dirichlet boundary data has been investigated.
For $k\e=k_0$ and tangential boundary conditions, this has been done in \cite{BCS,BCSV}.
In \cite{GNSV} the potential is altered so as to have an additional zero-state at $|u|=0$ thus allowing for the isotropic state.
The article \cite{GSV} studies the Ginzburg--Landau model with divergence/splay penalization of order $1/\eps$.
As opposed to \cite{GSV} in which $k\e$ dominates, we place ourselves in the regime where $k\e$ is diverging slower than the energy of a point vortex (which is of order $\ln(1/\eps)$).
This means we assume that the family of coefficients $k\e$ falls in the following regime:
\be\label{r1}
 1\les k\e\les\log(1/\eps),\quad \text{that is }  c_0\le k\e \le c_0^{-1} \log(1/\eps)\text{ for some }c_0>0.
\ee

Let $N$ be the number of holes of $\Omega$, that is, since $\Omega$ is connected, the number of
bounded connected components of $\R^2\sm\Om$. 
Note that if a continuous map $u:\Om\to\R^2$ satisfies our tangential boundary
condition, then its restriction to each boundary component has degree one. The existence of such a
map thus implies that the degree of the interior components sum up to the degree of the exterior
component of $\partial\Om$, hence that $N=1$. If $N\neq 1$, our tangential boundary condition
therefore imposes a total topological charge of $1-N$, which gives rise to topological defects
accordingly. The Ginzburg--Landau energy associated with these defects is of order $|1-N|\log
(1/\eps)$. We are interested in the regime where the squared $L^2$ norm of the divergence
does not contribute at leading order $\log (1/\eps)$ and remains bounded instead. We therefore consider configurations ${u\e}$ satisfying
\be
\label{nrj_bound}
\E\e(u\e)\le |1-N|\, \pi\log(1/\eps)+ \olc k\e,
\text{ for some  }\olc>0.
\ee
As we will see in \Cref{prop_split_bound}, this implies in particular that $(u_\eps)_\eps$ has moderate Ginzburg--Landau energy and that $\Div u_\eps$ remains bounded in $L^2(\Om)$, i.e.
\begin{equation}
    \label{main_regime}
    \GL\e(u\e)\le C_0\log(1/\eps)
    \quad\text{and}\quad
\int_\Om (\Div u\e)^2\le C_0,
\end{equation}
for some constant $C_0<+\infty$. This regime is actually the one we
will consider in most of the article, which is mostly concerned with compactness, regularity and the description of point defects.


The energy bound \cref{nrj_bound} deserves a comment. When $k\e=o(\log(1/\eps))$, it naturally splits the energy into the leading
contribution $\pi|1-N|\log(1/\eps)$ of the topological defects, followed by a remainder $\olc k\e$
of strictly smaller order. When $k\e$ is of order $\log(1/\eps)$, which \cref{r1} does not exclude,
it degenerates into the mere bound $\E\e(u\e)\leq C_0\log(1/\eps)$ for some
positive constant $C_0$, but it is obvious in this case that the bound \cref{nrj_bound}
implies \cref{main_regime}. We will see that \cref{main_regime} only allows for defects modeled on
divergence-free vortices, hence of degree $1$, otherwise $\int_\Om (\Div u\e)^2$ could not remain
bounded. Since these degrees sum up to the total topological charge $1-N$, this implies in turn
$1-N\geq 0$, i.e. $N=0$ or $N=1$ (see~\Cref{thm_empty}). Moreover, we will see that boundary defects
(half-vortices) are actually not allowed in our regime. This is not only a consequence of the energy
regime, but also of the tangential boundary condition: it is the conjunction of the two that rules them out (see~\Cref{thm_limit_properties_3}).

If $N\in\{0,1\}$, then the previous energy bounds are indeed satisfied by minimizers of $\E\e$ (see
\Cref{prp_notempty}). Besides, the regime \cref{main_regime} imposes that $u\e$ has the
minimal number of point defects topologically possible, that is $1-N$, even if $k\e$ is of order
$\log(1/\eps)$. Indeed, since every point defect is a vortex of degree $1$ and no boundary defect can occur, the total topological charge $1-N$ is thus necessarily carried by exactly $1-N$ point defect.



\subsection{Specific features of the regime and compensated regularity}

Let us stress here that in the regime~\cref{nrj_bound} that we consider, the energy $\E\e$ is not a mere variant of the Ginzburg--Landau energy, in which two known regimes have been extensively studied:
\begin{enumerate}[i)]
    \item\label{weakGL} $\GL_\eps(u_\eps)\le C_0 \log(1/\eps)$ for some constant $C_0<+\infty$;
    \item\label{strongGL} $\GL_\eps(u_\eps)\le \pi|d|\log(1/\eps)+C$, with $d$ the topological charge induced by the boundary conditions ($d=1-N$ in our case).
\end{enumerate}
Among these two bounds, \cref{nrj_bound} implies \cref{weakGL} but not \cref{strongGL} when
$(k\e)_\eps$ is unbounded.

While it is known that \cref{strongGL} implies strong compactness in $W^{1,p}$ for all $p<2$ for minimizers or more generally critical points of the Ginzburg--Landau energy~\cite{BBH,BBBO2001}, the weaker energy bound \cref{weakGL} with no minimality or criticality assumption only leads to the relative compactness of the family $Ju\e\coloneqq \Det \nb u\e$ in the dual of $\Co^{0,1}(\Om)$ as $\eps\dw0$. A limit $J$ of $Ju\e$ is a sum of at most $C_0/\pi$ Dirac masses (see~\cite{AP14,BBH,SandierSerfaty}).
These Dirac masses are expected to encode the positions and degrees of the limiting vortices.
However with the mere bound \cref{weakGL}, the above heuristic is not realistic, as we can only expect \emph{weak} compactness in $L^4(\Om)$ for the family $u\e$, and the limit needs not be $\Sp^1$-valued in general. A sequence $u_{\eps_n}$ oscillating between $-x/|x|$ and $x/|x|$ in an annulus can for instance weakly converge to $0$ and satisfy \cref{weakGL}. Note that in this case, however, the divergence is not bounded in $L^2$.\\
By contrast, for the regime \cref{main_regime} we consider, we obtain the \emph{strong} compactness of $u\e$ in $L^4(\Om)$.
Moreover, the limit $u$ has some Besov type regularity and we are able to show that the limit of Jacobians $J$ is completely characterized by $u$, either in terms of winding numbers or in terms of blow-ups of $u$.

The reason why the model we consider is more rigid and has more precise compactness properties than~\cref{weakGL} lies in the interplay between the constraint $|u\e|\simeq 1$ and the fact that the family $(\Div u\e)\e$ is bounded in $L^2(\Om)$. This leads to a compensated compactness and compensated regularity phenomenon: we obtain Besov regularity type estimates for $u\e$. Such phenomena are now well-known in the context of the Aviles--Giga functional which is associated to the set of constraints

\[
\Div u =0\quad \text{ and }\quad |u|=1;
\]
see~\cite{ADLM99,DLO03,DKMO01,JOP02} and more recently~\cite{GL2020,GMPS23,LLP20,LP18}.

The closest work to the present one is the article~\cite{BGLS2025}. With our notation, the authors consider the bound
\[
\int_\Om (\Div u\e)^2\, +\dfrac1{k\e}\int_\Om |\nb u\e|^2\,\le C,
\]
under the constraint $|u\e|=1$, with no boundary conditions and with $k\e\to+\oo$. However their model excludes the formation of vortices.  They prove in particular a compensated regularity result, see \cref{coro_uBesov} below.

\subsection{Main results}

We first check by direct construction that the energy bound~\cref{nrj_bound} makes sense for $N=0$
and $N=1$.
\begin{proposition}\label{prp_notempty}
Let $N$ be the number of holes of $\Omega$, that is, the number of bounded connected components
of $\R^2\setminus\Omega$. Assume that $k\e>0$ satisfies~\cref{r1}. Then for $N\in\{0,1\}$, there
exists $C>0$ and a family of configurations $u\e\in W^{1,2}_T(\Om,\R^2)$ such that~\cref{nrj_bound}
holds true.
\end{proposition}

By contrast, a consequence of our results is that no admissible family of functions satisfies
the bound~\cref{nrj_bound} for $N\ge 2$.

\begin{theorem}\label{thm_empty}
Let $N$ be the number of holes of $\Omega$. Assume that $k\e>0$ satisfies~\cref{r1}. Then for
$N\ge2$ and any $\olc>0$ there is no family of configurations $u\e\in W^{1,2}_T(\Om,\R^2)$ complying
with~\cref{nrj_bound}.
\end{theorem}

\begin{remark}
We note that minimizing $\E\e$ in domains with $N\geq 2$ holes is possible, however it would not satisfy the energy bound~\cref{nrj_bound}.
\end{remark}

Next we establish that the energy bound~\cref{nrj_bound} leads to the control of both the Ginzburg--Landau energy of $u\e$ and $L^2$-energy of its divergence.

\begin{proposition}\label{prop_split_bound}
Assume that $k\e>0$ satisfies~\cref{r1} and that $u\e\in W^{1,2}_T(\Om,\R^2)$
satisfies~\cref{nrj_bound} for some $\olc>0$. Then we have the separate bounds:
\begin{align}
\label{nrj_bound_split_1}
\GL\e(u\e)&\le C_0\log(1/\eps),\\
\label{nrj_bound_split_2}
\int_\Om (\Div u\e)^2\,&\le C_0,
\end{align}
for some $C_0\ge 0$ depending on $\Om$ and $\olc$ and for every $0<\eps\le1/2$.
\end{proposition}

As usual, we define the  Jacobian of $u\in W^{1,2}(\Om,\R^2)$ as
\[
Ju = \Det (\nb u) \in L^1(\Om).
\]
Using the energy bounds~\cref{nrj_bound_split_1,nrj_bound_split_2}, we first establish a compactness
result for $u\e$ in a weak topology and for the Jacobians $Ju\e\coloneqq\Det\nb u\e$ in the dual of
$\Co^{0,1}(\ol\Om)$. In the following proposition, $H_{\mathrm{div}}(\Omega,\R^2) \coloneqq \{ u \in L^2(\Omega,\mathbb{R}^2)
: \operatorname{div} u \in L^2(\Omega) \}$ denotes the space of square-integrable vector fields
whose distributional divergence belongs to $L^2(\Omega)$.

\begin{proposition}
\label{thm_weak_compactness}
Let us assume that $N\in\{0,1\}$ and let $u\e\in W^{1,2}_T(\Om,\R^2)$ satisfy the energy
bounds~\cref{nrj_bound_split_1,nrj_bound_split_2}. Then there exist $u\in H_{\Div}(\Om,\R^2)$ with
$\|u\|_{L^\oo}\le1$ and a finite Radon measure $J$ in $\ol\Om$ with the following properties:
\begin{enumerate}[(i)]
\item \label{thm_weak_compactness_i} As $\eps\dw0$, it holds up to extraction of a subsequence,
\[
u\e\to u\quad\text{weakly in }L^4\cap H_{\Div}(\Om,\R^2) ,\qquad J{u\e} \xrightarrow{\flt} J\quad\text{ in
}\lt(\Co^{0,1}(\ol\Om)\rt)',
\]
where the convergence of the Jacobians is in the flat norm, that is, the dual norm of~$\Co^{0,1}(\ol\Om)$.
\item \label{thm_weak_compactness_ii} Moreover, there exist finite sequences of points $x^*_i\in\Om$ and $y_j^*\in\pt\Om$ and corresponding integers $d(x_i^*)$, $d(y_j^*)$ such that
\be\label{formula_J}
J=\sum_i d(x_i^*)\pi\delta_{x_i^*} + \sum_j \dfrac{d(y_j^*)}2\pi\delta_{y_j^*},\qquad\text{and}\qquad\sum_i d(x_i^*)+\sum_j \dfrac{d(y_j^*)}2=1-N.
\ee
By convention, for $x\not\in\{x_i^*\}\cup \{y_j^*\}$ we set $d(x)\coloneqq0$.
\item \label{thm_weak_compactness_iii} We have $u\cdot \nu=0$ on $\pt\Om$ in the sense of
$H_{\Div}(\Om,\R^2)$, that is
\be\label{thm_compactness_normal_trace}
\int_\Om (\Div u)\zeta + u\cdot \nb\zeta \,=0\qquad \text{for every }\zeta\in \Co^1(\ol\Om).
\ee
\end{enumerate}
\end{proposition}

We will see below that we can improve the compactness of the family $u\e$ from weak compactness to
strong compactness in $L^4(\Om)$.  In fact, the bound~\cref{nrj_bound_split_1} alone does not yield
strong compactness in $L^1(\Om)$ but it turns out that, thanks to some compensated compactness
phenomena, the combination of~\cref{nrj_bound_split_1} and~\cref{nrj_bound_split_2} yields strong
compactness. The phenomenon at play has been identified in the study of the Aviles--Giga functional
and is associated with the set of constraints
\be\label{intro_contraintes}
\Div u =0\quad\&\quad |u|=1.
\ee
In the regime we consider, these constraints are relaxed and replaced by the bounds~\cref{nrj_bound_split_1,nrj_bound_split_2}.
The main tools for proving compactness are the div-curl lemma, the theory of Young measures and the notion of entropy production associated to~\cref{intro_contraintes}, see~\cite{DKMO01}.
To carry out this program, we introduce the space of entropies associated to the constraints~\cref{intro_contraintes}.

\begin{definition}[From~\cite{DKMO01}]\label{def_entrop} We fix a cut-off  function  $\chi_0\in \Co^\oo(\R,[0,1])$ supported in $[1/2,2]$ and such that $\chi_0\equiv1$ on $[3/4,3/2]$.\\
Let $\Phi\in \Co^\oo_c(\R^2,\R^2)$ be of the form
\[
\Phi(\xi)=\chi_0(|\xi|)\Phi_0(\xi/|\xi|),
\]
where $\Phi_0\in \Co^\oo(\Sp^1,\R^2)$. We say that $\Phi$ is an entropy if for every $u\in \Co^1(B_1,\R^2)$ it holds
\[
\big[\Div u =0\ \ \&\ \  |u|=1\quad\text{in }B_1\big]\ \implies\ \Div(\Phi\circ u)=0.
\]
Notice the particular case: $\Phi_0=\Id$, for which the implication is trivial.\\
We denote by $\ENT$ the space of entropies. By abuse of notation, we also write $\Phi$ for its restriction $\Phi_0$ on $\Sp^1$.
\end{definition}

The quantity $\Div[\Phi\circ u]$ is called the entropy production of $u$ (with respect to $\Phi$).
It measures the deviation from the constraints~\cref{intro_contraintes}. More precisely, there exists $\alpha_\Phi\in \Co^\oo_c(\R^2)$ and $\Psi_\Phi\in \Co^\oo_c(\R^2,\R^2)$ such that for $u\in \Co^1(\Om,\R^2)$, it holds,
\be\label{intro_entrop_prod}
\Div[\Phi\circ u] = \alpha_\Phi(u)\Div u + \Psi_\Phi(u)\cd\nb(1-|u|^2).
\ee
We establish some control on the entropy productions of the family $u\e$.
\begin{proposition}\label{prop_intro_entrop}
Assuming that~\cref{nrj_bound_split_1,nrj_bound_split_2} hold true then for every $\Phi\in\ENT$, the family
\[
\Div [\Phi \circ u\e]
\]
is relatively compact in $W^{-1,2}(\Om)$.
\end{proposition}
During the proof of the proposition we see that for every $\Phi\in\ENT$, the entropy production of $u\e$ satisfies
\be\label{entropy_production_eps}
\Div [\Phi\circ u\e] = \alpha_{\Phi}(u\e) \Div u\e+ g\e,
\ee
with $g\e$ converging to 0 in $W^{-1,2}(\Om)$. The proposition allows us to apply the method of~\cite{DKMO01} which is based on the theory of Young measures and on the div-curl lemma applied to $[\Phi\circ u\e]\we[\tilde \Phi\circ u\e]$ for pairs $\Phi,\tilde\Phi\in \ENT$. We deduce that the weak convergence of $u\e$ stated in  \cref{thm_weak_compactness} improves to strong convergence.
In addition, passing to the limit in~\cref{entropy_production_eps} we obtain an explicit formula for $\Div [\Phi\circ u]$ and see that it lies in $L^2(\Om)$.

\begin{theorem}
\label{thm_strong_compactness}
With the same assumptions as \cref{thm_weak_compactness},
\begin{enumerate}[(i)]
\item \label{thm_strong_compactness_i}
we have in fact
\[
u\e\to u \text{ strongly in }L^4(\Om)\text{ as }\eps\dw 0.
\]
In particular, $u$ takes values in $\Sp^1$ almost everywhere.
\item\label{thm_strong_compactness_ii}
it holds $\Div [\Phi\circ u]\in L^2(\Om)$ for every $\Phi\in \ENT$. More precisely, with the notation of~\cref{intro_entrop_prod}, it holds
\[
\Div [\Phi\circ u]=\alpha_\Phi(u)\Div u.
\]
\end{enumerate}
\end{theorem}
Interestingly, as a consequence of a result of the recent paper~\cite{BGLS2025}, we deduce from
\cref{thm_strong_compactness}~\cref{thm_strong_compactness_ii} that the limit $u$ has some Besov regularity with regularity parameter $s=1/2$ and integrability parameter $p=3$.
\begin{corollary}
\label{coro_uBesov}
Let $u$ be as in \cref{thm_strong_compactness}, then $u\in B_{3,\oo,\Loc}^{1/2}(\Om)$. More
precisely, given $\om\sub\ol\om\sub\Om$, there exists $C > 0$ such that for $h\in\R^2$ with
$|h|\leq\dist(\om,\R^2\sm\Om)/2$ it holds
\[
\lt(\int_\om |u(x+h)-u(x)|^3\dif x \rt)^{1/3}\le C|h|^{1/2}.
\]
\end{corollary}
\begin{proof}
By ~\cref{thm_strong_compactness}~\cref{thm_strong_compactness_ii},  $u$ satisfies the
condition~(2.2) of~\cite{BGLS2025}. The result then follows from \cite[Lemma~2.1 \& Theorems~2\,\&\,3]{BGLS2025}.
\end{proof}
\begin{remark}
The regularity result of~\cite{BGLS2025} is based on a reformulation of the constraints $\Div u=0$, $|u|=1$ through a kinetic equation whose right-hand side is related to the entropy productions, as in~\cite{GL2020,JOP02}.
It relies heavily on the fact that $u$ is unit-normed, while our regularity results (see \cref{S53}) are valid for functions with $|u_\eps|\neq1$.
We follow instead the strategy of~\cite{GMPS23,LLP20}: using the countable family of
trigonometric entropies $\Phi^{2m+1}$, $m\ge1$, and the algebraic identity
of~\cref{prop_Phin}~\cref{prop_Phin_iii}, where $|u_\eps|$ is bounded away
from~$0$ we control the finite differences $v_\eps^{2m}(\cdot+h)-v_\eps^{2m}(\cdot)$  of all the
even harmonics of the vector field $v_\eps = u_\eps/|u_\eps|$, through sums
with a telescopic structure.

\end{remark}

The next result states that $u$ admits traces on $\pt\Om$.

\begin{theorem}
\label{thm_trace_properties}
Assume that $N\in\{0,1\}$ and let $u$ be a limit provided by \cref{thm_weak_compactness,thm_strong_compactness}.

\begin{enumerate}[(i)]
\item\label{thm_trace_properties_i}
There exist $\sigma_i\in\{\pm1\}$, $0\le i\le N$, such that, denoting
$\Gamma_i$, $0\le i\le N$, the connected components of $\partial\Omega$,
$\Pi$ the nearest point projection onto $\partial\Omega$ and
$\tau\coloneqq\nu^\perp$ with $\nu$ the outer unit normal to $\partial\Omega$,
we have
\[
\lim_{r\dw0} \dfrac1{r^2} \int_{B_r(x')\cap\Om}
  \bigl|u(x) - \sigma_i\,\tau(\Pi x)\bigr|\dif x = 0
\qquad\text{for every }x'\in\Gamma_i,\ 0\le i\le N.
\]
Moreover the convergence is uniform with respect to $x'\in\pt \Om$.

\item\label{thm_trace_properties_ii}
As a consequence the mapping $\sigma_i\tau$ is the $L^1$-trace of $u$ on $\Gamma_i$:
\[
\lim_{r\dw0} \dfrac1r \int_{(\Gamma_i+B_r)\cap\Om} |u(x)-\sigma_i\tau(\Pi x)|\dif x= 0.
\]
\end{enumerate}
\end{theorem}

The main ingredient of the proof is that, since $\Div [\Phi\circ u]$ lies in $L^2(\Om)$, the
limits of blow-ups of $u$ around any point have null entropy production: they are zero-states in the
sense of~\cite{JOP02}. These zero-states are classified: they are either constant vector fields or
divergence-free vortices.
Since the boundary condition $u\cd\nu=0$ excludes vortices as blow-up limits at points of
$\pt\Om$, we conclude that the limits of blow-ups of $u$ around a boundary
point are constant vector fields of the form $\pm\tau$.
The sign is then constant on each connected component of $\partial\Omega$ by a continuity
argument.
This is the essential idea behind the
proof of \cref{thm_trace_properties}~\cref{thm_trace_properties_i}. \medskip

We now address the elephant in the room: \cref{thm_weak_compactness} does not relate the limit $J$ of the Jacobians $Ju\e$ to the limit $u$ of the vector fields $u\e$, so that, at this point, they might as well be independent of each other. It turns out that in fact $J$ is uniquely determined by $u$.

Let us first recall the notion of degree (or winding number) of a mapping
\[
w\in \Co^0(\partial B_r(x^*),\Sp^1).
\]
Using complex notation, we write $w(x^*+re^{i\vhi})=e^{i\theta(\vhi)}$ with $\theta$ uniformly continuous on $[0,2\pi)$. The degree of $w$ on $\pt B_r(x^*)$ is then classically defined by
\[
\deg(w,\pt B_r(x^*))\coloneqq\dfrac{\theta(2\pi^-)-\theta(0)}{2\pi}\ \in\ \Z.
\]
Based on the study of the minimizers of the Ginzburg--Landau functional~\cite{BBH} and a simple formal computation, we expect for $x^*\in\Om$ and $r>0$ small enough,
\[
J(\{x^*\})=\pi \deg(u,\pt B_r(x^*)).
\]

The next theorem relates the degree of $u$ on circles $\pt B_r(x)$ to the limit of the Jacobians~$J$. To state the theorem we point out that we use extensions of $u\e$ and of $u$ (by mirror symmetry) on the domain $\Om_{\olr/4}\coloneqq\Om+B_{\olr/4}$ that is introduced in \cref{S2.2}. We still denote by $u\e$ and $u$ these extensions.
\begin{theorem}
\label{thm_limit_properties_2}
Let $(u,J)$ be a limit provided by \cref{thm_weak_compactness,thm_strong_compactness}. Let $x_0\in
\ol\Om$ and let $B_R(x_0)\sub \Om_{\olr/4}$ such that either $\supp J\cap B_R(x_0)=\{x_0\}$ or $\supp
J\cap B_R(x_0)=\void$. Then for almost every $0<r<R$, it holds  $u_{|\pt B_r(x_0)}\in\Co^0(\pt
B_r(x_0),\Sp^1)$ and with the notation of~\cref{formula_J} we have the identity
\be\label{formula_d(x)}
d(x_0) =\deg(u,\pt B_r(x_0))\qquad\text{for almost every }0<r<R.
\ee
\end{theorem}

A crucial element of the proof is a uniform regularity result: we establish that some approximations
$w\e$ of $u\e$ are uniformly bounded in some Besov space $B_{p,\oo,\Loc}^s(\Om_{\olr/4})$ for some
pairs $(s,p)$ with $0<s<1<p$ such that $1<sp<2$ (see~\cref{thm_reg_veps,lem_properties_weps}).
For this we adapt a method developed in~\cite[Proposition~6.1]{GMPS23}, which
applies to exact $\Sp^1$-valued zero-states. In our setting we apply it to
$\Sp^1$-valued approximations for which the divergence does not
vanish but splits into a part bounded in $L^2(\Om)$ and a part vanishing as
$\eps\to0$ (see~\cref{lem_GLveps}~\cref{lem_GLveps_iv}).
Since $sp>1$, we have that $w\e$ is continuous on almost every circle of $\Om_{\olr/4}$. This result allows us to define the degree of $w\e$ on most of the circles of $\Om_{\olr/4}$ and to relate it to $Jw\e\sim Ju\e$. The uniformity of the Besov regularity with respect to $\eps$ allows us to pass to the limit $\eps\dw0$ and to conclude that $J$ is completely determined by the degree of $u$ on circles via formula~\cref{formula_d(x)}.\medskip

Finally, we study the blow ups of $u$ and significantly reduce the set of possible limits~$J$. More
precisely, we show that if $N=1$ then there are no vortices and if $N=0$ then there is exactly one
vortex which is in the interior of $\Omega$: in particular there is no boundary vortex.
Besides, we completely identify the (unique) limit of blow ups of $u$ at the singular point $x^*$. We
also show that, away from $\supp J$, the limit $u$ has $\VMO$ regularity (see
\cref{thm_limit_properties_iv} below). All these results are based on the uniform Besov regularity
of the family $w\e$ and on the classification of limits of blow-ups of $u$.

\begin{theorem}
\label{thm_limit_properties_3}
Assume that $N\in\{0,1\}$ and let $(u,J)$ be a limit provided by \cref{thm_weak_compactness,thm_strong_compactness}. We have the following properties.
\begin{enumerate}[(i)]
\item  \label{thm_limit_properties_iii}
If $N=1$ then $J=0$ and  if $N=0$, then $J=\pi\delta_{x^*}$ for some $x^*\in\Om$ (in particular $d(x^*)=1$). Besides there exists $\sigma^*=\pm1$ such that
\[
y\mapsto u(x^*+r y)\ \ \st{r\dw0}\longto\ \sigma^* u^*\qquad \text{ in }L^1\loc(\R^2),
\]
where $u^*$ is the divergence-free vortex defined in $\R^2$ by
\be \label{thm_limit_properties_3:x_perp}
u^*(y)\coloneqq \dfrac{y^\perp}{|y|}.
\ee

\item  \label{thm_limit_properties_iv}
If $N=1$, it holds $u\in \VMO(\ol\Om)$ and if $N=0$, we have $u\in \VMO\loc(\ol\Om\sm\{x^*\})$. More explicitly, for $\rho>0$ small enough, it holds
\[
\lim_{r\dw0}\sup_{\substack{x\in\ol\Om\\\dist(x,\supp J)\ge \rho }} \dfrac1{r^4}\int_{B_r(x)\cap\Om}\int_{B_r(x)\cap\Om}|u(y) - u(z)|\dif y\dif z =0.
\]
As a consequence the blow-up limits of $u$ around any point of $\ol{\Om}\sm(\supp J)$  are constant unit vector fields.
\end{enumerate}
\end{theorem}

Notice that for the regularity $u\in B^s_{p,\oo,\Loc}(\Om)$ of \cref{coro_uBesov} with $s=1/2$,
$p=3$, we have  $sp<2=\dim(\R^2)$. Hence the threshold that would ensure the continuity of $u$ (or
even $u\in \VMO(\Om)$) is not reached.  The $\VMO$ regularity stated in
\cref{thm_limit_properties_3}~\cref{thm_limit_properties_iv} may therefore be surprising. It turns
out that this $\VMO$ property is obtained through the study of the topological degree of blow-ups of
$u$. Indeed,  away from the support of $J$ the limits of blow-ups of $u$ are zero-states with $0$
topological degree, hence constant vector fields by~\cite{JOP02}.

\subsection{On \texorpdfstring{$\Gamma$}{Gamma}-convergence}

We have established $L^4$ compactness for families $u\e\in W^{1,2}_T(\Om,\R^2)$ satisfying
\[
\F\e (u\e)\coloneqq \dfrac1{k\e}\lt[\E\e(u\e)-(1-N)\pi\log(1/\eps)\rt]\leq C
\]
and we have shown that the limit  $u$ lies in the set
\begin{multline*}
\mathcal{S}\coloneqq \big\{ u \in L^1(\Om,\Sp^1) : \Div u\in L^2(\Om),\ u\cd\nu=0\text{ on }\pt\Om,\\
\Div[\Phi(u)]=\alpha_{\Phi}(u)\Div u\ \text{for every }\Phi\in \ENT\big\},
\end{multline*}
Moreover, setting
\[ \F_0(u)\coloneqq \begin{cases}
\dfrac12\displaystyle\int_\Om (\Div u)^2&\text{if }u\in\mathcal{S},\\[5pt]
\quad+\oo&\text{in the other cases},
\end{cases}
\]
it follows from calculations in \cref{S2.3}, see~\cref{PourLaGammaConvergenceDanslIntro} and lower semicontinuity of $u\mapsto\displaystyle\dfrac12\int_{\Om}(\Div u)^2\,$, that
\[
\F_0(u)\le \liminf_{\eps\dw0}\,\F\e (u\e).
\]
In other words $\Gamma-\liminf \F\e\ge \F_0$. We conjecture that in the regime $1\ll k\e
\les\log(1/\eps)$, the functional $\F_0$ is the $\Gamma$-limit of the family $\F\e$. However, in the
case $k\e\to k>0$, we expect that $\F\e$ $\Gamma$-converges to a renormalized energy as for the
Ginzburg--Landau functional, with a perturbation due to the divergence penalization, see~\cite{CK13} for a similar situation with Dirichlet boundary conditions.

\subsection{Organization of the paper}
In \cref{S2}, we use previous results on the Ginzburg--Landau energy with tangential anchoring to prove \cref{prp_notempty} (see \cref{S2.1}). In \cref{S2.2} we extend the $W^{1,2}_T$-mappings $u\e$ and the definition of the energy on a larger domain $\Om_{\olr}\coloneqq\Om+B_{\olr}$, where $\olr$ is the reach of $\Om$.  In \cref{S2.3} we prove \cref{prop_split_bound} and the weak compactness result \cref{thm_weak_compactness} (see~\cref{thm_weak_conv_Jac}, \cref{prop_low_GLe} and below).

In \cref{S3} we prove our main compactness result (see \cref{thm_strong_compactness_Omovr} below) which is a version of
\cref{thm_strong_compactness}~\cref{thm_strong_compactness_i} valid in the larger sets $\Om_r$, $0<r<\olr$. For this, we use the compactness theory developed for the Aviles--Giga energy. As a by-product, we obtain in \cref{prop_entropy_prof_of_u} an explicit formula for the entropy
production of $u$ in $\Om_r$ which yields \cref{thm_strong_compactness}~\cref{thm_strong_compactness_ii}.

\cref{S4} deals with blow-ups of the limit $u$. Using the compactness results of \cref{S3}, we show
that these objects exist and are zero-states of the Aviles--Giga functional (namely $\Sp^1$-valued
vector fields with vanishing entropy production). Further, by taking into account the tangential
anchoring and the fact that divergence-free zero-states are either vortices of the form $\pm u^*(\cdot-\ol x)$ or constant vector fields, we obtain the existence of traces of $u$ on $\pt\Om$, that is \cref{thm_trace_properties} (see \cref{prop_unique_blow_ups,cor_boundary_trace}).

In \cref{S5} we show that an appropriate $\Sp^1$-valued approximation $v\e$ of $u\e$
satisfies an estimate of Besov-type $B_{p,\oo,\Loc}^s$ with $sp>1$, valid down
to scales of order $\eps^c$ for some $c>0$ (see \cref{thm_reg_veps}). This result exploits the
compensated regularity associated to the constraint $|v\e|=1$ and the structure of $\Div v\e$.

In \cref{S6}, we deduce a true uniform Besov regularity for a further approximation $w_\eps$ of
$u_\eps$, and finish the proof by establishing~\cref{thm_limit_properties_2,thm_limit_properties_3}.\medskip

\begin{remark}
In \cref{thm_empty}, we stated that if $N\geq 2$, then there are no families satisfying the
energy bound \cref{nrj_bound}. However, this is established only at the end of \cref{S6} in \cref{coro_N}. This means that the cases $N\ge2$ are considered all along the paper and only ruled out at the end in the proof of \cref{thm_limit_properties_3}. At this point we discover that singular points are interior points and that their degree is always one. Together with the second identity of~\cref{formula_J}, this implies that $1-N\ge0$ and rules out the cases $N\ge2$.
\end{remark}

%
%
%
%


\subsection*{Notation and conventions}

\begin{itemize}[leftmargin=*]
\item For a function $f$ defined on a domain $\om\sub\R^2$, we write $\|f\|_{L^p(\om)}$ for its
Lebesgue norms. For a fixed profile function $g$ (such as the trigonometric entropies $\Phi^n$), we
simply write $\|g\|_\oo$ for its supremum norm on its domain of definition.
\item Given an open subset $\om\sub\R^2$, we denote by $H_{\Div}(\om,\R^2)$ the
subspace of $u\in L^2(\om,\R^2)$ whose distributional divergence $\Div u$
belongs to $L^2(\om)$. When $\om$ has Lipschitz boundary, we denote by
$W^{1,2}_T(\om,\R^2)$ the subspace of $u\in W^{1,2}(\om,\R^2)$ with vanishing
normal trace $u\cd\nu=0$ on $\pt\om$. Finally, $W^{-1,2}(\om)$ denotes the
topological dual of $W^{1,2}_0(\om)$.
\item  We extend the Ginzburg--Landau energy on general domains:
 given an open subset $\om\sub\R^2$, and a function $v\in W^{1,2}(\om,\R^2)$ we denote
\[
\GL\e(v;\om)\coloneqq\dfrac12 \int_\om |\nb v|^2\, +\dfrac1{4\eps^2}\int_\om  (1-|v|^2)^2.
\]
Similarly, we set
\[
 \E\e(v;\om)\coloneqq\GL\e(v;\om)+\dfrac{k\e}2 \int_\om (\Div v)^2\,.
\]
If no domain is specified, it is implicitly assumed that $\om=\Om$.\medskip
\item In \cref{S2.2} we introduce an extension of the mappings $u:\Om\to\R^2$ to $B_{\olr}(\Om)$ where $\olr$ is the reach of $\pt\Om$. This extension is introduced as $Eu$ but it is always denoted by $u$ in the sequel by abuse of notation.\medskip
\item The letter $C$ denotes a nonnegative constant that may change from line to line and may depend on:
\begin{itemize}
\item the domain $\Om$,
\item the constant $\olc$ of~\cref{nrj_bound},
\item the constant $\hatC$ of~\cref{hyp_bound_on_GLe},
\item the constant $C_0$ of~\cref{nrj_bound_split_1,nrj_bound_split_2},
\item the fixed smooth functions $\chi_0$ and $\breve \chi$ introduced respectively in~\cref{def_entrop} and at the beginning of \cref{S5}.
\end{itemize}
Finally, to denote constants that also depend on other parameters, say $a,b,\dotsc$, we write $C(a,b,\dotsc)$.
\end{itemize}

\section{Lower bounds, upper bounds and  weak convergence}
\label{S2}
\subsection{Upper bound on the minimal energy}
\label{S2.1}
In this very short subsection, we prove \cref{prp_notempty} by building configurations with moderate energy in the cases $N=0$ and $N=1$.
\begin{proof}[Proof of \cref{prp_notempty}]
Recall that $\Om$ is of class $\Co^{2,1}$ (hence of class $\Co^2$). We first
assume that $N=1$. In this case there exists a $\Co^2$ diffeomorphism $\Psi$
from $\ol\Om$ onto the closed annulus $\ol{A}$, where $A\coloneqq B_2\sm \ol{B_1}$,
with $\Psi(\Om)=A$. Since $\ol\Om$ is compact, $\|D^2\Psi\|_\oo<\oo$. We notice
that the divergence-free vortex $u_0(x)=\nabla^\perp |x|$ satisfies
$u_0\in W^{1,2}_T(A,\R^2)$ with $\E\e(u_0;A)=\pi\log 2$.\\
Setting $f(x)\coloneqq|\Psi(x)|$,
we mimic this construction on $\Om$ by setting
\[
u(x)\coloneqq \dfrac{\nabla^\perp f(x)}{|\nabla f(x)|} \qquad\text{for }x\in\Om.
\]
This is well defined since $\nabla f\neq0$ on $\Om$: indeed, by the chain
rule, $\nabla f = (D\Psi)^T\Psi/|\Psi|$ on $\Om$, which is nonzero because $D\Psi$
is invertible and $\Psi(\Om)=A$ does not contain the origin.
We easily see that $u\in W^{1,2}(\Om,\Sp^1)$ and that $\E\e(u)\le C(\Psi)(1+k\e)$.
Besides, since $f$ is locally constant on $\pt\Om$, we have
$\nabla^\perp f(x')\cd\nu(x')=0$ on $\pt\Om$, hence $u\in W_T^{1,2}(\Om,\R^2)$.
This settles the case $N=1$.\medskip


Next, assume that $N=0$. Then there exists a $\Co^2$ diffeomorphism $\Psi\colon\ol\Om\to \ol{B_1}$, which
maps $\Om$ onto $B_1$ with $\|D^2\Psi\|_\oo<\oo$ and such that at $x^*\coloneqq\Psi^{-1}(0)$
we have $\Psi(x^*+z)=z$ for $|z|<r$, for some $0<r<\dist(x^*,\pt\Om)$.
We define $f(x)\coloneqq|\Psi(x)|$
as above and introduce a cut-off function $\vhi\in\Co^1(\R_+,[0,1])$ such that $\vhi\equiv0$ on
$[0,1]$, $\vhi\equiv1$ on $[2,+\oo)$ and $\vhi'\geq 0$ on $\R_+$. Then, for $0<\eps\le\min(1/2,r/2)$
we define $u\e:\Om\to\R^2$ by:
\[
u\e(x)\coloneqq \vhi\lt(\dfrac{|x-x^*|}\eps\rt)\dfrac{\nabla^\perp f(x)}{|\nabla f(x)|}.
\]
We have $u\e\in W_T^{1,2}(\Om,\R^2)$ by construction. Moreover,
\[
\dfrac1{\eps^2}\int_\Om (1-|u\e|^2)^2 = \int_{B_2(0)} (1-\vhi^2(|z|))^2\dif z \eqqcolon C_1<\oo.
\]
Next, we compute for $x^*+z\in \Om$,
\begin{align*}
\nb u\e(x^*+z)&= \frac1\eps \vhi'\lt(\frac{|z|}{\eps}\rt) \dfrac{z}{|z|}\otimes \dfrac{\nabla^\perp
f}{|\nabla f|}(x^*+z) + \vhi\lt(\frac{|z|}{\eps}\rt)\nb \left(\dfrac{\nabla^\perp f}{|\nabla
f|}\right)(x^*+z)
\end{align*}
and for $z\in B_r\setminus\{0\}$, noticing that $f(x^*+z)=|z|$,
\[
\dfrac{\nabla^\perp f}{|\nabla f|}(x^*+z)=\dfrac{z^\perp}{|z|},\quad
\nb \left(\dfrac{\nabla^\perp f}{|\nabla f|}\right)(x^*+z)
=-\dfrac{1}{|z|}\left(\dfrac{z}{|z|}\otimes \dfrac{z^\perp}{|z|}\right).
\]
Expanding $|\nb u \e(x^*+z)|^2$ and observing that the cross-term vanishes for $z \notin B_r$, we obtain
\begin{align*}
\dfrac12\int_{\Om} |\nb u\e|^2
& =\dfrac12\int_{\Om - x^*}\dfrac{1}{\eps^2}\vhi'\lt(\dfrac{|z|}{\eps}\rt)^2+ \vhi\lt(\frac{|z|}{\eps}\rt)^2
\lt|\nb \dfrac{\nabla^\perp f}{|\nabla f|}\rt|^2(x^*+z)
-\int_{B_r}\dfrac{1}{\eps}(\vhi'\vhi)\lt(\dfrac{|z|}{\eps}\rt)\dif z\\
&\le
\int_{B_2(0)} \vhi'(|z|)^2\dif z
+ \dfrac12 \int_{B_r\sm B_\eps} \dfrac{\dif z}{|z|^2}
+\int_{[\Om-x^*]\sm B_r}\lt|\nb \left(\dfrac{\nabla^\perp f}{|\nabla f|}\right)\rt|^2(x^*+z)\dif z\\
& \le \pi\log(1/\eps) + O(1).
\end{align*}
where we have used that $\vhi'\vhi\ge 0$ on $\R_+$.

Further, we have $\Div u\e= 0$ in $B_r(x^*)$ and $|\nb u\e|\le C$ in $\Om\setminus B_r(x^*)$ so that
$\abs{\Div u\e}=O(1)$ in $\Om$. We deduce that $\E\e(u\e)\le \pi\log(1/\eps) + C(\Psi,\vhi)(1+k_\eps)$ for $0<\eps\le \min(1/2, r/2)$ and \cref{prp_notempty} is proved.
\end{proof}

\subsection{Extension of \texorpdfstring{$u_\varepsilon$}{u\_epsilon} to \texorpdfstring{$\Om_{\olr}$}{Omega\_rbar}}
\label{S2.2}

As we work with tangential boundary condition, it is convenient to extend $u\e$ by reflection on a
slightly larger domain $B_{\olr}(\Om)$. This strategy was already used
in~\cite{ABC24,BCS,BCSV,JMS04} in a close context and earlier for a similar purpose, see
\textit{e.g.}~\cite{Sch,IO11}.\\
We first introduce some notation about the geometry of $\pt\Om$ and a parametrization of some $\olr$-neighborhood of $\pt\Om$.

\subsubsection*{Parametrization of the neighborhood of $\pt\Om$}

For $x'\in\pt\Om$, we denote by $\nu(x')$ the exterior unit normal to $\pt\Om$ at $x'$ and by
$\tau(x')$ the tangent unit vector such that $(\nu(x'),\tau(x'))$ is positively oriented. The
signed curvature of $\pt\Om$ is denoted by $\kappa$ with the following sign convention
\be\label{pt_tau_nu}
\pt_\tau \nu(x')=\kappa(x')\tau(x')\quad \text{ and consequently }\quad  \pt_\tau \tau(x')=-\kappa(x')\nu(x')\quad\text{on }\pt\Om.
\ee

For $r>0$, we denote
\[
\Om_r\coloneqq\Om+B_r,
\qquad \Ne(r)\coloneqq\pt\Om+B_r,
\qquad \Ne_-(r)\coloneqq\Ne(r)\cap\Om,
\qquad \Ne_+(r)\coloneqq\Ne(r)\sm\ol{\Om}.
\]
If a given point $x\in\R^2$ admits a unique closest point on $\pt\Om$, we denote it by $\Pi x$. We denote by $\olr>0$ the reach of the set $\pt\Om$. Namely, $\olr$ is defined as the largest radius $r$ such that $\Pi$ is well-defined on $\Ne(r)$. In particular,
\be\label{bound_ovr}
\olr\le1/\|\kappa\|_{L^\oo(\pt\Om)}.
\ee

We have the following parametrization of $\Ne(\olr)$:
\[
\begin{array}{rcl}
\Upsilon :\pt\Om\times (-\olr,\olr)&\longto&\Ne(\olr),\\
(x', t)&\longmapsto& x'+t\nu(x').
\end{array}
\]
Since $\Om$ is of class $\Co^{2,1}$, $\Upsilon$ is of class $\Co^{1,1}$ (see \textit{e.g.}
~\cite[Lemma~14.16]{GT2001}).
Besides, $\Upsilon$ is one-to-one and onto. Indeed, by~\cite[Lemma~14.16]{GT2001},
for every $x'\in\pt\Om$ and $|t|<\olr$ the point $x'+t\nu(x')$ has
$\Pi(x'+t\nu(x'))=x'$ and signed distance $t$ to $\pt\Om$: hence if
$x=x_1'+t_1\nu(x_1')=x_2'+t_2\nu(x_2')$ with $|t_i|<\olr$, then
$x_1'=x_2'=\Pi x$ and then $t_1=t_2$.
The inverse is
\[\begin{array}{rcl}
\Upsilon^{-1}:\Ne(\olr)&\longto&\pt\Om\times (-\olr,\olr),\\
x&\longmapsto& (\Pi x,h(x) ),
\end{array}
\]
where $h(x)\in(-\olr,\olr)$ is the signed distance from $x$ to $\pt \Om$, with the sign convention $\pm h(x)>0$ for $x\in \Ne_\pm(\olr)$.
Notice the relation
\be\label{relxPixh}
x=\Pi x+h(x)\nu (\Pi x).
\ee
We extend the mappings  $\nu$, $\tau$ and $\kappa$ defined on $\pt\Om$ on $\Ne(\olr)$ by setting
\[
\nu(x)\coloneqq\nu(\Pi x),\qquad \tau(x)\coloneqq\tau(\Pi x),\qquad\kappa(x)\coloneqq\kappa(\Pi x).
\]
In particular,~\cref{relxPixh} reads
\[
x=\Pi x + h(x) \nu(x).
\]
The differential of $\Upsilon$ satisfies
\be\label{DUpsilon}
\pt_{\tau}\Upsilon(x',t)=(1+\kappa(x') t)\tau(x'),\qquad \pt_t\Upsilon (x',t)= \nu(x').
\ee
As a consequence the Jacobian determinant of  $D \Upsilon(x',t)$ is $\Det(D\Upsilon(x',t))=1+t\kappa(x')$. It follows by~\cref{bound_ovr} that for $(x',t)\in\pt\Om\times (-\olr,\olr)$, $D \Upsilon(x',t)$ is invertible. We deduce  from the inverse mapping theorem that $\Upsilon^{-1}$ is of class $\Co^{1,1}$ on $\Ne(\olr)$. Hence $\Pi$ and $h$ are of class $\Co^{1,1}$ on $\Ne(\olr)$. Notice that by composition, $\nu$ and $\tau$ are of class $\Co^{1,1}$ on $\Ne(\olr)$ and  $\kappa$ is of class $\Co^{0,1}$ on $\Ne(\olr)$.\\
Computing the inverse $D\Upsilon^{-1}(x)=[D\Upsilon]^{-1}(\Upsilon^{-1}(x))$ from~\cref{DUpsilon} we have for $x\in\Ne(\olr)$,
\be\label{diff_Pi_h}
D\Pi(x)=\dfrac{\tau(x)\otimes\tau(x)}{1+\kappa (x)h(x)} \qquad\text{ and }\qquad Dh(x)=\nu(x).
\ee

\medskip

\subsubsection*{Extension of $u$ on $\Om_{\olr}$}

Now, we introduce a reflection mapping $\cR\in \Co^{1,1}\loc(\Ne(\olr))$ defined by
\be\label{def_R}
\cR(x)=\Upsilon(\Pi x,-h(x)) =  x-2h(x)\nu(x).
\ee
In other words,
\[
\cR(x'+s\nu(x'))=x'-s\nu(x')\qquad\text{for }x'\in\pt\Om\text{ and }-\olr<s<\olr.
\]
\begin{figure}
\centering
\begin{tikzpicture}[scale=1]
\pgfmathsetmacro{\rr}{2} 	
\pgfmathsetmacro{\RR}{10} 

\pgfmathsetmacro{\maxa}{60} 	
\pgfmathsetmacro{\mina}{120} 
\pgfmathsetmacro{\mida}{70}  
\pgfmathsetmacro{\xa}{100} 	
\pgfmathsetmacro{\bra}{80} 	

\fill[gray!20!white] plot[domain={\mina}:{\maxa}, variable=\t] ({\RR*cos(\t)}, {\RR*sin(\t)}) -- ({(\RR-\rr)*cos(\maxa)}, {(\RR-\rr)*sin(\maxa)}) plot[domain={\maxa}:{\mina}, variable=\s] ({(\RR-\rr)*cos(\s)}, {(\RR-\rr)*sin(\s)}) -- ({\RR*cos(\mina)}, {\RR*sin(\mina)});
\draw[dashed] plot[domain={\maxa}:{\mina}, variable=\s] ({(\RR-\rr)*cos(\s)}, {(\RR-\rr)*sin(\s)});
\node[shift={(0.15,0)}] at ({(\RR-\rr/2)*cos(\mida)}, {(\RR-\rr/2)*sin(\mida)}) {$\mathcal{N}_{-}(r) = \mathcal{N}(r)\cap\Omega$};

\fill[gray!30!white] plot[domain={\mina}:{\maxa}, variable=\t] ({\RR*cos(\t)}, {\RR*sin(\t)}) -- ({(\RR+\rr)*cos(\maxa)}, {(\RR+\rr)*sin(\maxa)}) plot[domain={\maxa}:{\mina}, variable=\s] ({(\RR+\rr)*cos(\s)}, {(\RR+\rr)*sin(\s)}) -- ({\RR*cos(\mina)}, {\RR*sin(\mina)});
\draw[dashed] plot[domain={\maxa}:{\mina}, variable=\s] ({(\RR+\rr)*cos(\s)}, {(\RR+\rr)*sin(\s)});
\node[shift={(-0.05,0)}] at ({(\RR+\rr/2)*cos(\mida)}, {(\RR+\rr/2)*sin(\mida)}) {$\mathcal{N}_{+}(r) = \mathcal{N}(r)\setminus\overline{\Omega}$};

\draw[line width=1, domain={\mina}:{\maxa}, variable=\t] plot ({\RR*cos(\t)}, {\RR*sin(\t)});

\fill[nred] ({\RR*cos(\xa)}, {\RR*sin(\xa)}) circle (1.5pt) node[above left] {$\Pi x$};
\coordinate (xxx) at ({(\RR-\rr/2)*cos(\xa)}, {(\RR-\rr/2)*sin(\xa)});
\fill[nred] (xxx) circle (1.5pt) node[below] {$x=\Pi x + h(x)\nu(\Pi x)$};

\draw[line width=0.75pt, nred, decorate, decoration = {brace}] ({-0.1+(\RR-\rr/2)*cos(\xa)}, {-0.01+(\RR-\rr/2)*sin(\xa)}) -- ({-0.15+\RR*cos(\xa)}, {-0.06+(\RR)*sin(\xa)});
\node[nred] at ({-0.7+(\RR-\rr/2)*cos(\xa)}, {-0.1+(\RR-\rr/4)*sin(\xa)}) {$h(x)$};

\fill[nblue] ({(\RR+\rr/2)*cos(\xa)}, {(\RR+\rr/2)*sin(\xa)}) circle (1.5pt) node[above] {$\mathcal{R}(x)=\Pi x - h(x)\nu(\Pi x)$};
\draw[nblue,line width=1pt,{Stealth[length=3mm, width=2.2mm]}-] ({0.999*(\RR+\rr/2)*cos(\xa)}, {0.999*(\RR+\rr/2)*sin(\xa)}) to [out=-50,in=60] (xxx);
\node[nblue] at ({\RR*cos(\xa)+0.5}, {\RR*sin(\xa)+0.5}) {$\mathcal{R}$};

\draw[densely dotted, domain=0:360, line width=0.5pt, samples=200, variable=\t] plot ({\RR*cos(\bra) + \rr*cos(\t)}, {\RR*sin(\bra) + \rr*sin(\t)});
\draw[line width=0.75] ({\RR*cos(\bra)}, {\RR*sin(\bra)}) -- ({\RR*cos(\bra) + \rr*cos(60)}, {\RR*sin(\bra) + \rr*sin(60)});
\node at ({\RR*cos(\bra) + 0.5*\rr*cos(60) -0.2}, {\RR*sin(\bra) + 0.5*\rr*sin(60) +0.2}) {$r$};

\draw[line width=0.6pt,->] ({\RR*cos(\mina)}, {\RR*sin(\mina)}) -- ({\RR*cos(\mina)+(0.7)*cos(\mina)}, {\RR*sin(\mina)+(0.8)*sin(\mina)}) node[above right] {\large$\nu$};

\draw[line width=0.6pt,->] ({\RR*cos(\mina)}, {\RR*sin(\mina)}) -- ({\RR*cos(\mina)-(0.7)*sin(\mina)},{\RR*sin(\mina)+(0.8)*cos(\mina)}) node[below right] {\large$\tau$};

\end{tikzpicture}
\caption{The tubular neighborhood $\Ne(\olr)=\Ne_-(\olr)\cup\pt\Om\cup\Ne_+(\olr)$, the projection $\Pi x$ and signed distance $h(x)$ of a point $x$, and the reflection $\cR\colon\Ne_+(\olr)\to\Ne_-(\olr)$ across $\pt\Om$.}
\label{fig:reflection}
\end{figure}
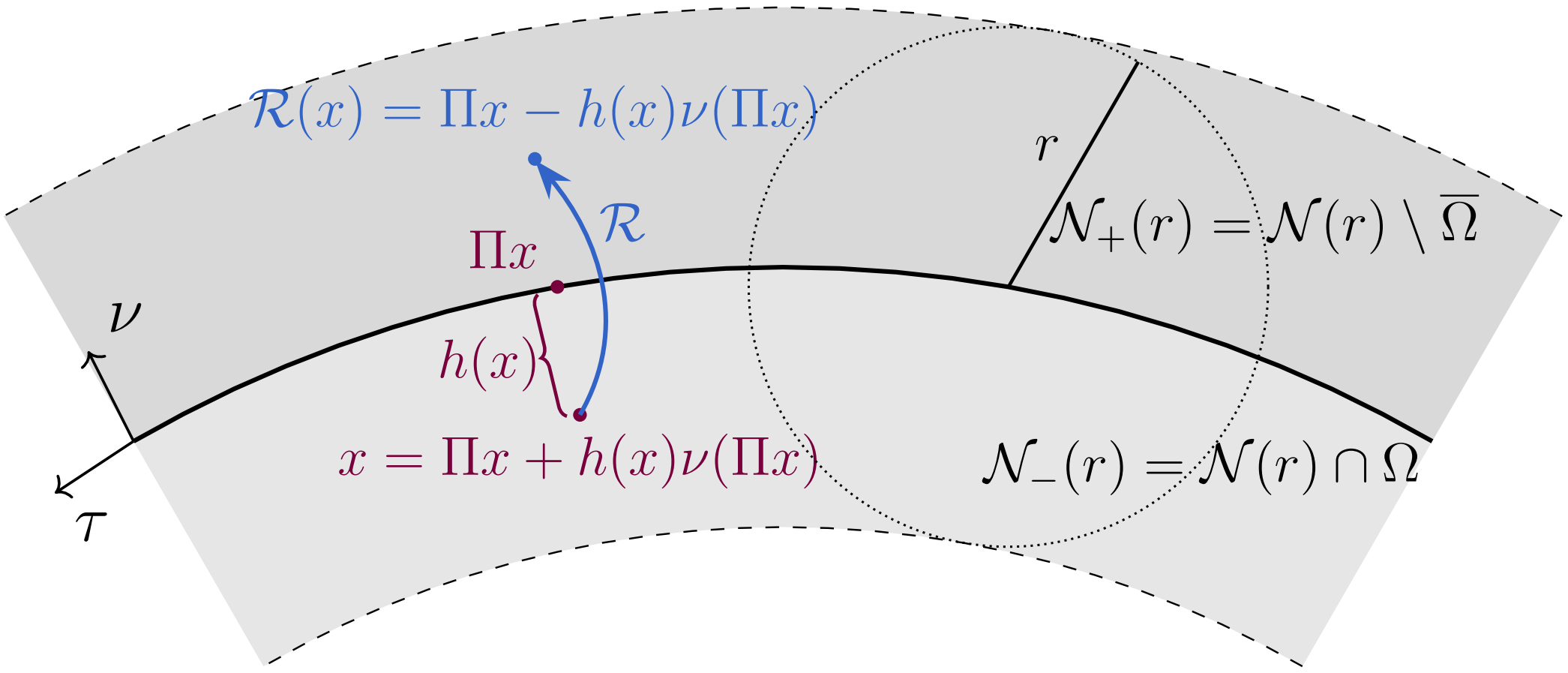%
By construction $\cR\circ\cR=\Id_{\Ne(\olr)}$, in particular,  $\cR$ is one-to-one and onto.
Besides, for $0<r\le\olr$, $\cR$ maps $\Ne(r)$ onto itself and $\Ne_+(r)$ onto $\Ne_-(r)$.
See~\cref{fig:reflection}.
Using~\cref{DUpsilon},~\cref{diff_Pi_h} and the chain rule, we have for $x\in \Ne(\olr)$,
\be\label{diff_R}
D\cR= -\nu\otimes\nu  +\dfrac{1-\kappa h}{1+\kappa h}\tau\otimes\tau.
\ee
Notice that in particular,
\[
\cR(x')=x'\quad\text{and}\quad D\cR(x')=(\tau\otimes\tau - \nu\otimes \nu)(x')\quad\text{on }\pt\Om.
\]
For further use, we remark here that
\be\label{Det_DR}
J\cR(x)=\Det D\cR(x) = -\dfrac{1-\kappa h}{1+\kappa h}(x)=-1 +O(h(x))\qquad \text{in }\Ne(\olr).
\ee
 Next, given $u\in L^1(\Om,\R^2)$, we extend $u$ on $\Om_{\olr}$ by \enquote{mirror symmetry}: we define the extension $E u\in L^1(\Om_{\olr},\R^2)$ by
\be\label{def_Eu}
E u(x)\coloneqq
\begin{cases}
\qquad u(x)
&\text{for }x\in\Om,\smallskip\\
S(x) u(\cR(x))&\text{for }x\in\Ne_+(\olr),
\end{cases}
\ee
where $S(x)\in \OO_2(\R)$ is the reflection
\be
\label{def_S}
S(x)\coloneqq(-\nu\otimes\nu+\tau\otimes\tau)(x).
\ee
Notice in particular that $|u(x)|=|u(\cR x)|$ for $x\in\Ne(\olr)$.
In the sequel, we make systematically an abuse of notation by writing $u(x)$ for $Eu(x)$.

For $x\in \Ne(\olr)$ we denote $u_N(x), u_T(x)$ the components of $u(x)$ in the basis $(\nu(x),\tau(x))$, that is
\be\label{decomp_uN_uT}
u(x)= u_N(x)\nu(x)+u_T(x) \tau(x).
\ee
With this notation, the definition of the extension reads
\be\label{def_Eu_uN_uT}
u_N(\cR(x))=-u_N(x),\qquad u_T(\cR(x))=u_T(x)\qquad\text{for }x\in\Ne(\olr).
\ee

\subsubsection*{Ginzburg--Landau energy of the extension}
We check that the extension operator behaves well with respect to the Ginzburg--Landau energy, at least for mappings with tangential boundary conditions.
\begin{lemma}
\label{lemma_WT_W}
Let $u\in W^{1,2}_T(\Om,\R^2)$. Then  $u\in W^{1,2}\loc(\Om_{\olr},\R^2)$ and for every $r\in (0,\olr)$, we have the estimates
\be\label{lemma_WT_W_1}
\int_{\Ne_+(r)} (1-|u|^2)^2\, \le (1+O(r)) \int_{\Ne_-(r)} (1-|u|^2)^2\,,
\ee
\be\label{lemma_WT_W_2}
\int_{\Ne_+(r)} |\nb u|^2\, \le C(r)\lt[  \int_{\Ne_-(r)}  |\nb u|^2\, + \int_{\Ne_-(r)} |u|^2\rt].
\ee
\end{lemma}
\begin{proof} Let $u\in W^{1,2}_T(\Om,\R^2)$ and let us still denote by $u$ its extension to $\Om_{\olr}$ as defined by~\cref{def_Eu}. \medskip

\noindent
\textit{Step 1. $u\in W^{1,2}\loc(\Om_{\olr},\R^2)$.}\\[5pt]
Recalling that $\cR$ and $S$ are of class $\Co^{1,1}\loc$ in $\Ne(\olr)$, we deduce from~\cref{def_Eu} that  $u\in W^{1,2}\loc(\Om_{\olr}\sm\pt\Om,\R^2)$. Let $0<r<\olr$. We have to establish that $ u\in W^{1,2}(\Ne(r))$. First, using the decomposition~\cref{decomp_uN_uT}, we have
\[
u_N=u\cdot \nu\ \in W^{1,2}(\Ne_\pm(r))\quad\text{ and  }\quad u_T=u\cdot\tau\ \in
W^{1,2}(\Ne_\pm(r)).
\]
Moreover, by~\cref{def_Eu_uN_uT}, $u_T$ has the same trace on both sides of $\pt\Om$. It follows that $u_T\in W^{1,2}(\Ne(r))$. Next, since $u\cd\nu=0$ on $\pt\Om$, we have that the traces of $u_N$ vanish on both sides of $\pt\Om$ and again $u_N
\in W^{1,2}(\Ne(r))$. Since $\nu$ and $\tau$ are of class $\Co^{1,1}$, we conclude that
$u=u_N\nu+u_T\tau\in W^{1,2}(\Ne(r))$. This proves that $u\in W^{1,2}\loc(\Om_{\olr},\R^2)$.\medskip

\noindent
\textit{Step 2. Proof of inequality~\cref{lemma_WT_W_1}.}\\[5pt]
Let $0<r<\olr$, we compute, using $|u(x)|=|u(\cR(x))|$ for $x\in\Ne(\olr)$ and the change of variables $y=\cR(x)\iff x=\cR(y)$,
\begin{align*}
\int_{\Ne_+(r)} (1-|u|^2)^2\, & = \int_{\Ne_+(r)} (1-|u(\cR(x))|^2)^2\dif x= \int_{\Ne_-(r)} (1-|u(y)|^2)^2 |J\cR(y)|\dif y.
\end{align*}
The estimate~\cref{lemma_WT_W_1} then follows from~\cref{Det_DR}.\medskip

\noindent
\textit{Step 3. Proof of inequality~\cref{lemma_WT_W_2}.}\\[5pt]
Let $0<r<\olr$.  Using the chain rule with~\cref{pt_tau_nu,diff_Pi_h}, we compute in $\Ne(r)$
\[
D\tau=\dfrac{-\kappa}{1+\kappa h}\nu\otimes\tau
\quad\text{and}\quad
D\nu=\dfrac{\kappa}{1+\kappa h}\tau\otimes\tau .
\]
Writing again the decomposition $u=u_N\nu+u_T\tau$ as in Step 1, we deduce
\begin{equation} \label{formula_nbu}
\begin{aligned}
Du&=\nu\otimes\nabla u_N+u_N D\nu
+ \tau\otimes \nabla u_T + u_T D\tau\\
&=(\pt_\nu u_N) \nu\otimes \nu
+ \lt(\pt_\tau u_N
- \dfrac{\kappa  u_T}{1+\kappa h} \rt) \nu\otimes \tau
+ (\pt_\nu u_T) \tau\otimes \nu\\
&\qquad + \lt(\pt_\tau u_T+\dfrac{\kappa u_N}{1+\kappa h}\rt) \tau\otimes \tau.
\end{aligned}
\end{equation}
Then, using~\cref{def_Eu_uN_uT} and~\cref{diff_R}, we deduce that
\begin{multline}
\label{formula_nbu(Rx)}
D u(\cR(x))=\Bigl[
(\pt_\nu u_N) \nu\otimes \nu
+  \Bigl(-\dfrac{1+\kappa h}{1-\kappa h}\,\pt_\tau u_N - \dfrac{\kappa  u_T}{1-\kappa h} \Bigr) \nu\otimes \tau
- (\pt_\nu u_T) \tau\otimes\nu\\
 +\Bigl(\dfrac{1+\kappa h}{1-\kappa h}\,\pt_\tau u_T -\dfrac{\kappa u_N}{1-\kappa h}\Bigr) \tau\otimes \tau
\Bigr](x).
\end{multline}
It follows by Young's inequality that for $0<r<\olr$, we have for $x\in \Ne(r)$,
\be\label{estimate_|nbu|^2}
|\nb u|^2(x)\le a(r) |\nb u(\cR(x))|^2 + b(r) |u(\cR(x))|^2
\ee
with
\[
a(r)\coloneqq2\lt(\dfrac{1+\|\kappa\|_\oo r}{1-\|\kappa\|_\oo r}\rt)^2,\qquad b(r)\coloneqq 2 \lt(\dfrac{\|\kappa\|_\oo}{1-\|\kappa\|_\oo r}\rt)^2.
\]
Recalling~\cref{bound_ovr} we have $\|\kappa\|_\oo\olr\le 1$, hence $a(r)$ and $b(r)$ are finite. Integrating~\cref{estimate_|nbu|^2} over $\Ne_-(r)$ and using the change of variables $x=\cR(y)$ as in the previous step, we get~\cref{lemma_WT_W_2}.
\end{proof}

\subsubsection*{Jacobian determinant of the extension}

We observe here that for $u\in W^{1,2}_T(\Om,\R^2)$, the restriction of $Ju$ to $\Ne_+(\olr)$ is the push-forward of its restriction to $\Ne_-(\olr)$ by the mapping $\cR$, up to a remainder term controlled by the Ginzburg--Landau energy.
\begin{lemma}
\label{lem_Jacobien_reflechi}
Let $u\in W^{1,2}_T(\Om,\R^2)$ and $\vhi\in \Co^{0,1}(\Om)$ supported in $\ol{\Ne_-(r)}$ for some $0<r<\olr$. Extending $\vhi$ on $\Ne(\olr)$ by setting
\[
\vhi(x)=\vhi(\cR(x))\qquad\text{for }x\in\Ne_+(\olr),
\]
we have
\[
\int_{\Ne_-(\olr)} Ju\, \vhi\, = \dfrac12 \int_{\Ne(\olr)} Ju\, \vhi \, + R(u,\vhi),
\]
where the remainder satisfies
\[
|R(u,\vhi)|\,\to\, 0\quad\text{ as }\quad \|1-|u|^2\|^{1/2}_{L^2(\Om)} \lt(1+\|\nb u\|_{L^2(\Om)}\rt) \,\to\,0.
\]
\end{lemma}
This result can be extracted from the proof of the main result of~\cite{ABC24}
(see~\cite[Identity~(39) and below]{ABC24}) but it is not explicitly stated. We provide a proof for
the reader's convenience.
\begin{proof}[Proof of \cref{lem_Jacobien_reflechi}]
Taking the determinant of~\cref{formula_nbu,formula_nbu(Rx)}, we have for $x\in\Ne(\olr)$,
\begin{align}
\nonumber
Ju(x)&=\lt(\pt_\nu u_N\pt_\tau u_T -\pt_\nu u_T\pt_\tau u_N\rt)(x) +\dfrac{\kappa}{1+\kappa h}(x)\pt_\nu\lt(\dfrac{|u|^2}2\rt)(x),\\
\nonumber
Ju(\cR(x))&=\dfrac{1+\kappa h }{1-\kappa h}(x)\lt(\pt_\nu u_N\pt_\tau u_T -\pt_\nu u_T\pt_\tau u_N\rt)(x)
-\dfrac{\kappa}{1-\kappa h}(x)\pt_\nu\lt(\dfrac{|u|^2}2\rt)(x).
\end{align}
It follows that
\be
\label{proof_lem_Jacobien_reflechi_1}
Ju(\cR(x))=\dfrac{1+\kappa h }{1-\kappa h}(x)Ju(x)
-\dfrac{2\kappa}{1-\kappa h}(x)\pt_\nu\lt(\dfrac{|u|^2}2\rt)(x).
\ee
Now, multiplying $Ju(x)$ by $\vhi(x)$, integrating on $\Ne_+(\olr)$ and then making the change of variables $x=\cR(y)$, we obtain
\[
\int_{\Ne_+(\olr)} Ju(x)\,\vhi(x)\dif x =\int_{\Ne_-(\olr)} Ju(\cR(y))\,\vhi(y) |J\cR(y)|\dif y.
\]
Using~\cref{proof_lem_Jacobien_reflechi_1} and the fact that $|J\cR|=(1-\kappa h)/(1+\kappa h)$ by~\cref{Det_DR}, we get
\[
\int_{\Ne_+(\olr)} Ju(x)\,\vhi(x)\dif x = \int_{\Ne_-(\olr)} Ju(y)\,\vhi(y)\dif y - \int_{\Ne_-(\olr)}\dfrac{\kappa}{1+\kappa h}(y)\pt_\nu(|u|^2)(y)\vhi(y)\dif y.
\]
Adding $ \int_{\Ne_-(\olr)} Ju(y)\,\vhi(y)\dif y $ on both sides and rearranging, we obtain
\[
 \int_{\Ne_-(\olr)} Ju(y)\,\vhi(y)\dif y =\dfrac12 \int_{\Ne(\olr)} Ju(x)\,\vhi(x)\dif x + R(u,\vhi),
\]
with
\begin{align*}
R(u,\vhi)
\coloneqq&\int_{\Ne_-(\olr)}\dfrac{\kappa}{1+\kappa h}(y)\pt_\nu\lt(\dfrac{|u|^2}2\rt)(y)\vhi(y)\dif y\\
=&-\int_{\Ne_-(\olr)}\dfrac{\kappa}{1+\kappa h}(y)\pt_\nu\lt(\dfrac{1-|u|^2}2\rt)(y)\vhi(y)\dif y.
\end{align*}
We have to estimate $|R(u,\vhi)|$. Integrating by parts, we compute
\begin{multline*}
R(u,\vhi) = \int_{\Ne_-(\olr)}\Div\lt[\dfrac{\kappa}{1+\kappa h}(y)\vhi(y)\nu(y)\rt] \lt(\dfrac{1-|u|^2}2\rt)(y) \dif y\\
-\int_{\pt\Om} \kappa(y')\vhi(y')\, \lt(\dfrac{1-|u|^2}2\rt)(y')\dif\h^1(y')
\eqqcolon R_1(u,\vhi)+R_2(u,\vhi),
\end{multline*}
since $h=0$ on the boundary.
First, since $\kappa,h,\vhi$ and $\nu$ are Lipschitz continuous and $|\kappa h|<1$ on the support of $\vhi$, we have
\be
\label{proof_lem_Jacobien_reflechi_2}
\lt|R_1(u,\vhi)\rt|\le \norm{\vhi}_{\Co^{0,1}}\lt\|1-|u|^2\rt\|_{L^2(\Om)}.
\ee
For the boundary term, we use the fact that $\vhi$ and $\kappa$ are bounded to get
\[
\lt|R_2(u,\vhi)\rt|\le \norm{\vhi}_{L^\oo} \int_{\pt\Om}|1-|u|^2|\dif\h^1.
\]
Writing $1-|u|^2=(1-|u|)(1+|u|)$ and using the Cauchy--Schwarz inequality, we get
\[
\lt|R_2(u,\vhi)\rt|\le \norm{\vhi}_{L^\oo} \|1-|u|\|_{L^2(\pt\Om)} \|1+|u|\|_{L^2(\pt\Om)}.
\]
By the multiplicative trace inequality (see \textit{e.g.} \cite[Theorem 1.5.1.10]{Gri2011}), we have
\[
 \|1\pm |u|\|_{L^2(\pt\Om)} \le  C \lt(\|1\pm |u|\|^{1/2}_{L^2(\Om)}\|\nb u\|^{1/2}_{L^2(\Om)} + \|1\pm |u|\|_{L^2(\Om)}\rt).
\]
It follows that
\begin{multline*}
\lt|R_2(u,\vhi)\rt|\le \norm{\vhi}_{L^\oo} \lt(\|1- |u|\|^{1/2}_{L^2(\Om)}\|\nb u\|^{1/2}_{L^2(\Om)} + \|1- |u|\|_{L^2(\Om)}\rt)\\
\times \lt(\|1+ |u|\|^{1/2}_{L^2(\Om)}\|\nb u\|^{1/2}_{L^2(\Om)} + \|1+ |u|\|_{L^2(\Om)}\rt).
\end{multline*}
Using $\|1+ |u|\|^{1/2}_{L^2(\Om)}\le C(1+ \|1- |u|\|^{1/2}_{L^2(\Om)})$ and $|1- |u||\le |1-|u|^2|$ we get that
\begin{multline}
\label{proof_lem_Jacobien_reflechi_3}
\lt|R_2(u,\vhi)\rt|\le \norm{\vhi}_{L^\oo} \lt(\|1- |u|^2\|^{1/2}_{L^2(\Om)}\|\nb u\|^{1/2}_{L^2(\Om)} + \|1- |u|^2\|_{L^2(\Om)}\rt)\\
\times \lt((1+\|1- |u|^2\|^{1/2}_{L^2(\Om)})\|\nb u\|^{1/2}_{L^2(\Om)} + 1 + \|1- |u|^2\|_{L^2(\Om)}\rt).
\end{multline}
Finally, we see from~\cref{proof_lem_Jacobien_reflechi_2,proof_lem_Jacobien_reflechi_3} that $R(u,\vhi)$ goes to 0 as
\[
\|1- |u|^2\|_{L^2(\Om)} \qquad \text{and}\qquad \|1- |u|^2\|^{1/2}_{L^2(\Om)}\|\nb u\|_{L^2(\Om)}
\]
go to 0.
\end{proof}

\subsubsection*{Extension of the divergence operator}

The divergence of $u$ at $x\in\Ne_+(\olr)$ is not controlled by the divergence of $u$ at $\cR(x)$. For this reason, we replace the divergence operator in $\Ne_+(\olr)$ by an operator of the form $\Div(A(x)\cd)$.
\begin{definition}\label{def_A}
For $x\in \Om_{\olr}$ we define the matrix $A(x)\in\R^{2\times 2}$  by
\be\label{def_A_eq}
A(x)\coloneqq\begin{cases}\ \Id
&\text{if }x\in\ol{\Om},\\
\nu\otimes\nu(x) + \dfrac{1+\kappa h}{1-\kappa h}(x)\tau\otimes\tau(x)
&\text{if }x\in\Ne_+(\olr).
\end{cases}
\ee
\end{definition}
\begin{lemma}
\label{lem_DivAu}~
We have $A\in \Co^{0,1}\loc(\Om_{\olr},\R^{2\times 2})$, so that if $u\in W^{1,1}_T(\Om,\R^2)$, then $Au\in W^{1,1}\loc(\Om_{\olr},\R^2)$.
In addition, there exists $g\in L^\oo\loc(\Ne(\olr),\R^2)$ only depending on $\Om$ such that for almost every $x\in\Om_{\olr}$,
\[
\Div (A u)(x)=\begin{cases}
(\Div u)(x)&\text{if }x\in\Om,\\
(\Div u)(\cR(x)) + g(x)\cd u(x)&\text{if }x\in \Ne_+(\olr).
\end{cases}
\]
\end{lemma}
\begin{proof}
Recall that $h$ is of class $\Co^{1,1}\loc$ and $\kappa$ of class $\Co^{0,1}\loc$ in $\Ne(\olr)$. Besides, $h$ vanishes on $\pt\Om$ and it follows from the definition that $A$ is locally Lipschitz continuous in $\Om_{\olr}$.

Next, let $u\in W^{1,1}_{T}(\Om,\R^2)$. Then, we have $Au\in W^{1,1}\loc(\Ne(\olr),\R^2)$ and we obviously have $\Div (A u)=\Div u$ in $\Om$. \\
In $\Ne_+(\olr)$, we write
\[
\Div ( A u )  = \Tr (A Du) +[(\pt_\nu A)u]\cd\nu + [(\pt_\tau A)u]\cd\tau.
\]

For the first term, we use that $(\tau\otimes\tau,\tau\otimes\nu,\nu\otimes\tau,\nu\otimes\nu)$
forms an orthonormal basis for the Frobenius inner product $(A:B)=\Tr (A^TB)$ together
with~\cref{formula_nbu(Rx),def_A_eq}. The matrix $A$ being symmetric, we get that for any $y\in \Ne_-(\olr)$,
\begin{align*}
 \Tr (A Du)(\cR(y)) &=(A(\cR(y)):Du(\cR(y)))\\
 &=  \pt_\nu u_N(y)+ \dfrac{1-\kappa h}{1+\kappa h}(y) \left[ \dfrac{1+\kappa h}{1-\kappa h} \pt_\tau u_T - \dfrac{\kappa u_N}{1-\kappa h} \right](y) \\
 &= \pt_\nu u_N(y)+ \pt_\tau u_T(y)  -\dfrac{\kappa u_N}{1+\kappa h}(y)
\end{align*}
and, from~\cref{formula_nbu},
\[
\Div u(y)= \pt_\nu u_N(y) +  \pt_\tau u_T(y) +\dfrac{\kappa u_N}{1+\kappa h}(y).
\]
The previous equations applied to $y=\cR(x)$ yield for every $x\in\Ne_+(\olr)$
\begin{align}
\nonumber
\Tr(A Du)(x) &= (\Div u)(\cR (x)) -\dfrac{2\kappa u_N}{1+\kappa h}(\cR(x))\\
\label{proof_lem_DivAu_1}
&=(\Div u)(\cR(x)) +\dfrac{2\kappa u_N}{1-\kappa h}(x).
\end{align}
Then, from~\cref{def_A_eq}, we compute
$
[(\pt_\nu A)u]\cd\nu =0
$
and, using that $\pt_\tau\nu=\dfrac{\kappa}{1+\kappa h}\tau$ and $\pt_\tau\tau=\dfrac{-\kappa}{1+\kappa h}\nu$,
\begin{align*}
[(\pt_\tau A)u]\cd\tau
&=\pt_\tau(\nu\otimes\nu)u\cdot\tau+\pt_\tau\lt(\dfrac{1+\kappa h}{1-\kappa h}\rt) u_T+\lt(\dfrac{1+\kappa h}{1-\kappa h}\rt)\pt_\tau (\tau\otimes\tau)u\cdot\tau\\
& = \dfrac{\kappa u_N}{1+\kappa h}+ \pt_\tau\lt(\dfrac{1+\kappa h}{1-\kappa h}\rt) u_T
-
\lt(\dfrac{1+\kappa h}{1-\kappa h} \dfrac{\kappa }{1+\kappa h}\rt)u_N\\
& = \dfrac{2h(\pt_\tau\kappa) u_T}{(1-\kappa h)^2} - \dfrac{2\kappa^2 h u_N}{1- (\kappa h)^2}
.
\end{align*}
With~\cref{proof_lem_DivAu_1} we obtain for $x\in \Ne_+(\olr)$
\[
\Div(A u)(x)=(\Div u)(\cR (x)) + g(x)\cd u(x),
\]
where $g$ is defined almost everywhere in $\Ne(\olr)$ by
\[
g(x)\coloneqq \lt[\dfrac{2\kappa}{1-\kappa h} - \dfrac{2\kappa^2 h}{1-(\kappa h)^2} \rt](x)\, \nu(x) +  \dfrac{2h(\pt_\tau\kappa)}{(1-\kappa h)^2}(x)\,\tau(x).
\]
Recalling that, by~\cref{bound_ovr}, we have $\|\kappa\|_\oo \olr\le 1$, we see that $g$ is locally
bounded in $\Ne(\olr)$. This proves the lemma.
\end{proof}

\begin{corollary}\label{coro_DivAu}
For $u\in W^{1,2}_T(\Om,\R^2)$ and $0<r<\olr$, we have
\[
\int_{\Om_{r}} (\Div(A u))^2\, \le C(r) \lt(\int_\Om (\Div u)^2\, +\int_\Om |u|^2\,\rt).
\]
\end{corollary}
\begin{proof}
By the lemma, we have $\Div (Au)=\Div u$ in $\Om$ and for $0<r<\olr$,
\[
\int_{\Ne_+(r)} (\Div(A u))^2\le 2 \int_{\Ne_+(r)} (\Div u)^2(\cR(x)) \dif x + 2\|g\|_{L^\oo(\Ne_+(r))}^2 \int_{\Ne_+(r)} |u|^2(\cR( x)) \dif x.
\]
Making the change of variables $x=\cR(y)$, the corollary follows from the fact that the Jacobian determinant $J\cR$ is bounded in $\Ne_-(r)$.
\end{proof}

\subsection{Weak convergence}
\label{S2.3}
First, we focus on the Ginzburg--Landau part of the energy $\E\e$. We consider, for each $\eps\in
(0,1/2]$, a map $u\e\in W^{1,2}_T(\Om,\R^2)$ such that for some $\hatC$, there holds
\be\label{hyp_bound_on_GLe}
\GL\e(u\e)\le \hatC\pi \log(1/\eps)\qquad\text{for every }\eps\in(0,1/2].
\ee

As explained in the heuristics we expect that, in this regime, finitely many vortices form with their degrees adding up to $1-N$.  This is contained in the main result of the article~\cite{ABC24} about the Ginzburg--Landau energy with tangential anchoring except for the last part concerning the convergence of the Jacobian of the extended maps across $\partial\Om$. Under this extension, half-vortices become full vortices, while vortices located near the boundary are reflected across it.
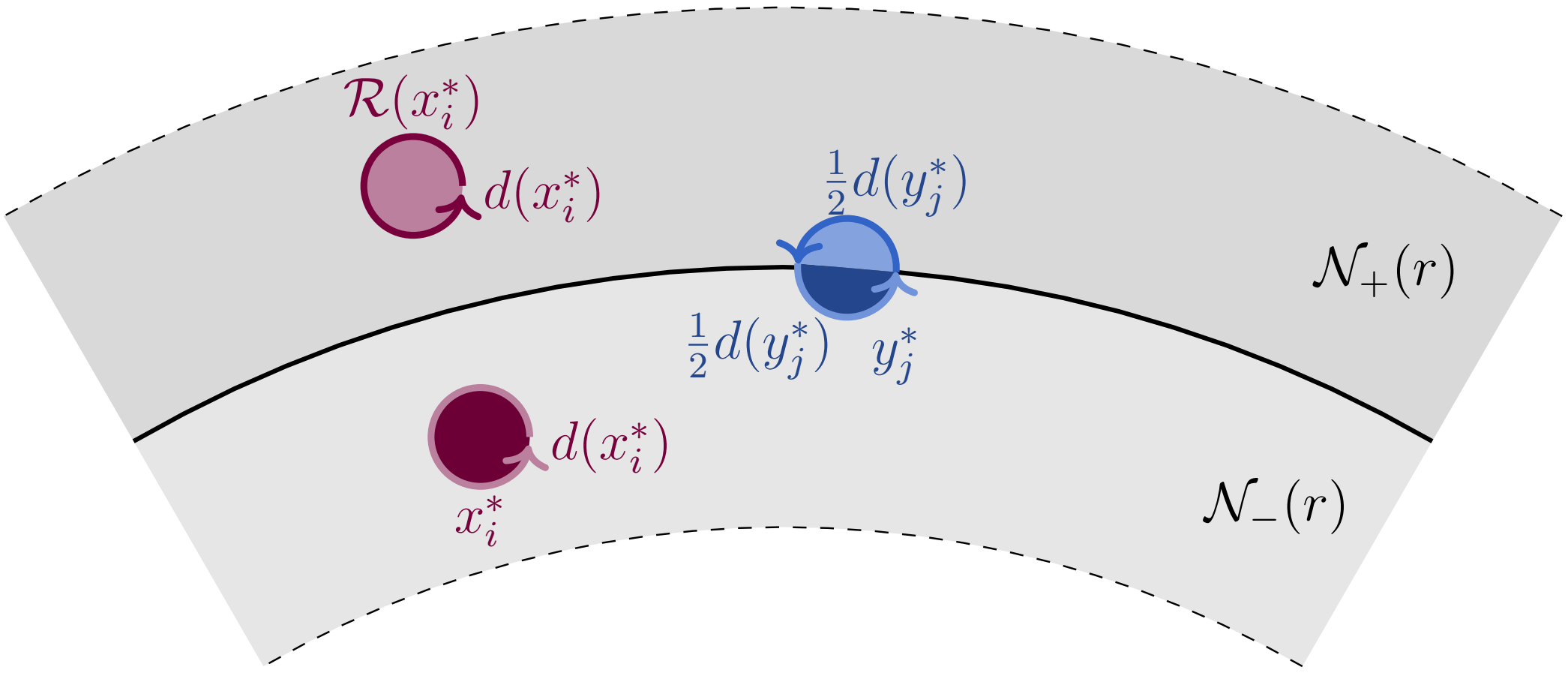
\begin{figure}
\centering
\begin{tikzpicture}[scale=1]
\pgfmathsetmacro{\rr}{2} 	
\pgfmathsetmacro{\RR}{10} 
\pgfmathsetmacro{\dd}{0.38} 

\pgfmathsetmacro{\maxa}{60} 	
\pgfmathsetmacro{\mina}{120} 
\pgfmathsetmacro{\mida}{65}  
\pgfmathsetmacro{\xa}{105} 	
\pgfmathsetmacro{\ya}{85} 	

\fill[gray!20!white] plot[domain={\mina}:{\maxa}, variable=\t] ({\RR*cos(\t)}, {\RR*sin(\t)}) -- ({(\RR-\rr)*cos(\maxa)}, {(\RR-\rr)*sin(\maxa)}) plot[domain={\maxa}:{\mina}, variable=\s] ({(\RR-\rr)*cos(\s)}, {(\RR-\rr)*sin(\s)}) -- ({\RR*cos(\mina)}, {\RR*sin(\mina)});
\draw[dashed] plot[domain={\maxa}:{\mina}, variable=\s] ({(\RR-\rr)*cos(\s)}, {(\RR-\rr)*sin(\s)});
\node[] at ({(\RR-\rr/2)*cos(\mida)}, {(\RR-\rr/2)*sin(\mida)}) {$\mathcal{N}_{-}(r)$};

\fill[gray!30!white] plot[domain={\mina}:{\maxa}, variable=\t] ({\RR*cos(\t)}, {\RR*sin(\t)}) -- ({(\RR+\rr)*cos(\maxa)}, {(\RR+\rr)*sin(\maxa)}) plot[domain={\maxa}:{\mina}, variable=\s] ({(\RR+\rr)*cos(\s)}, {(\RR+\rr)*sin(\s)}) -- ({\RR*cos(\mina)}, {\RR*sin(\mina)});
\draw[dashed] plot[domain={\maxa}:{\mina}, variable=\s] ({(\RR+\rr)*cos(\s)}, {(\RR+\rr)*sin(\s)});
\node[] at ({(\RR+\rr/2)*cos(\mida)}, {(\RR+\rr/2)*sin(\mida)}) {$\mathcal{N}_{+}(r)$};

\draw[line width=1, domain={\mina}:{\maxa}, variable=\t] plot ({\RR*cos(\t)}, {\RR*sin(\t)});

\coordinate (xxx) at ({(\RR-\rr/2)*cos(\xa)}, {(\RR-\rr/2)*sin(\xa)});
\fill[nred!90!black] (xxx) circle ({\dd});
\node[nred] at ({(\RR-\rr/2)*cos(\xa)}, {(\RR-\rr/2)*sin(\xa)-1.7*\dd}) {$x_{i}^{*}$};
\fill[nred!50!white] ({(\RR+\rr/2)*cos(\xa)}, {(\RR+\rr/2)*sin(\xa)}) circle ({\dd});
\node[nred] at ({(\RR+\rr/2)*cos(\xa)}, {(\RR+\rr/2)*sin(\xa)+1.7*\dd}) {$\mathcal{R}(x_{i}^{*})$};

\draw[nred!50!white, line width=1.5, ->] ({(\RR-\rr/2)*cos(\xa)+\dd}, {(\RR-\rr/2)*sin(\xa)}) arc({0}:{350}:{\dd}) node[nred,right] {$d(x_{i}^{*})$};

\draw[nred, line width=1.5, ->] ({(\RR+\rr/2)*cos(\xa)+\dd}, {(\RR+\rr/2)*sin(\xa)}) arc({0}:{350}:{\dd}) node[right] {$d(x_{i}^{*})$};

\coordinate (yyy) at ({\RR*cos(\ya)}, {\RR*sin(\ya)});
\fill[nblue!70!black] (yyy) -- +({\dd/2}:{0}) arc({0+(\ya-90)}:{-180+(\ya-90)}:{\dd}) -- cycle;
\node[nblue!70!black] at ({\RR*cos(\ya)}, {\RR*sin(\ya)-1.7*\dd}) {$y_{j}^{*}$};
\fill[nblue!60!white] (yyy) -- +({\dd/2}:{0}) arc({0+(\ya-90)}:{180+(\ya-90)}:{\dd}) -- cycle;

\draw[nblue!70!white, line width=1.5, <-] ({\RR*cos(\ya)}, {\RR*sin(\ya)}) arc({0+(\ya-90)}:{-180+(\ya-90)}:{\dd});
\draw[nblue, line width=1.5, ->] ({\RR*cos(\ya)}, {\RR*sin(\ya)}) arc({0+(\ya-90)}:{180+(\ya-90)}:{\dd});
\node[nblue!70!black] at ({\RR*cos(\ya)}, {\RR*sin(\ya)+1.8*\dd}) {$\frac12 d(y_{j}^{*})$};
\node[nblue!70!black] at ({\RR*cos(\ya)-2.8*\dd}, {\RR*sin(\ya)-1.5*\dd}) {$\frac12 d(y_{j}^{*})$};


\end{tikzpicture}
\caption{Representation of the Jacobian determinant of the extended function as in
\cref{hatJ}.}
\label{fig:reflectionjac}
\end{figure}%
\begin{theorem}[From {\cite[Theorem~0.1]{ABC24}}] \label{thm_cvJe}
\label{thm_weak_conv_Jac}
Let $(u\e)_{0<\eps\le1/2}$ be a family in $W^{1,2}_T(\Om,\R^2)$ satisfying~\cref{hyp_bound_on_GLe}. There exists a Radon measure $J$ over $\ol\Om$ such that, up to extraction of a subsequence,
\[
Ju\e\xrightarrow{\flt} J\quad\text{ in }[\Co^{0,1}(\ol \Om)]'.
\]
Additionally, there exist finitely many pairwise distinct points $x_i^*\in\Om$ ($1\leq i\leq N_{\text{int}}$) and $y^*_j\in\pt\Om$ ($1\leq j\leq N_{\text{bdry}}$) and corresponding integers $d(x_i^*)$, $d(y_j^*)\in\Z$ such that
\be\label{barJ}
J=\sum_{i=1}^{N_{\text{int}}} d(x_i^*)\pi\delta_{x^*_i}+\sum_{j=1}^{N_{\text{bdry}}} \dfrac{d(y_j^*)\pi}2 \delta_{y_j^*}.
\ee
Moreover, the coefficients $d(x_i^*)$, $d(y_j^*)$ satisfy
\be\label{cond_di*dj*}
\sum_{i=1}^{N_{\text{int}}} d(x_i^*) +\sum_{j=1}^{N_{\text{bdry}}} \dfrac{d(y_j^*)}2  =1-N.
\ee
Further, denoting by $u\e$ the extension of $u\e$ across $\partial\Om$ as before, we have
\[
Ju\e\xrightarrow{\flt} \hat J\quad\text{ in }[\Co_c^{0,1}(\Om_{\olr})]'
\]
where
\be\label{hatJ}
\hat J \coloneqq\sum_{i=1}^{N_{\text{int}}} d(x_i^*)\pi\delta_{x^*_i}+ \sum_{j=1}^{N_{\text{bdry}}} d(y_j^*)\pi \delta_{y_j^*}
+\sum_{\substack{k\text{ such that }\\x_k^*\in \Ne_-(\olr)}} d(x_k^*)\pi \delta_{\cR(x^*_k)}.
\ee
Here the weights of the boundary points are doubled and each interior vortex
close to $\pt\Om$ contributes a mirror image, both effects being consequences of the reflection across
$\pt\Om$. See \cref{fig:reflectionjac}.
\end{theorem}
\begin{remark}\label{rmkConvention} By convention for
$x\in\Om_{\olr}\sm[\{x_j^*\}\cup\{y_j^*\}\cup\{\cR(x_k^*)\}]$, with $x_k^*\in\Ne_-(\olr)$ we set $d(x)=0$.
\end{remark}
Notice that the theorem~implies \cref{thm_weak_compactness}~\cref{thm_weak_compactness_ii}.

\begin{proof}[Proof of \cref{thm_weak_conv_Jac}]
By \cite[Theorem~0.1]{ABC24} we get existence of a Radon measure $J$ over $\ol\Om$ and finitely many
points $x_i^*$ and $y_i^*$ such that, up to a subsequence, $Ju\e\xrightarrow{\flt} J$ in
$[\Co^{0,1}(\ol\Om)]'$ and \cref{barJ,cond_di*dj*} hold true.
There only remains to prove the last point related to the extension.
By \cref{lemma_WT_W} we have for $0<r<\olr$,
\[
\GL\e(u\e;\Om_{r})\le C(r)\log(1/\eps),
\]
for $0<\eps\le1/2$. It follows from~\cite[Theorem~4.1 (i)]{AP14} that, up to a further
	extraction, there exists a measure $\hat J$ on $\Om_{\olr}$ such that
\be\label{Jue_to_J}
Ju\e\xrightarrow{\flt} \hat J\quad\text{ in }[\Co_c^{0,1}(\Om_{\olr})]',
\ee
and there exists a countable set $Z$ of  pairwise distinct points $z_l^*\in \Om_{\olr}$
such that, for all $0<r<\olr$, $Z\cap\Om_r$ is finite, and corresponding integers $d(z^*_l)$
such that
\[
\hat J=\sum_l d(z_l^*)\pi\delta_{z^*_l}.
\]
There remains to prove \cref{hatJ}, that is, to link $\hat J$ with $J$. By restriction to $\Om$, we obtain in particular
\[
Ju\e\llcorner\Om
\to
\sum_{z_l^*\in Z\cap\Om} d(z_l^*) \pi \delta_{z_l^*} \quad\text{ in }[\Co_c^{0,1}(\Om)]'.
\]
Since $J\llcorner\Omega$ and $\hat J\llcorner\Omega$ are locally finite sums of Dirac masses and
agree against all functions in $\Co_c^{0,1}(\Omega)$, we have in fact $J\llcorner\Omega = \hat
J\llcorner\Omega$ as measures.
We now show that $\hat J\llcorner \Ne_+(r)$ is the pushforward of $\hat J\llcorner\Ne_-(r)$ by~$\cR$.
To this aim, we take a test function $\vhi\in \Co_c^{0,1}(\Ne_-(r))$ and extend it across $\partial\Om$ by setting $\vhi(x)\coloneqq\vhi(\cR(x))$ for every $x\in\Ne_+(r)$.
By \cref{lem_Jacobien_reflechi}, we have
\be\label{proof_thm_weak_conv_Jac_1}
\int_{\Ne_-(r)} Ju\e\, \vhi\, = \dfrac12 \int_{\Ne(r)} Ju\e\, \vhi \, + R(u\e,\vhi).
\ee
From the energy bound $\GL\e(u\e;\Om)\le \hatC\log(1/\eps)$, we have
\[
\|1-|u\e|^2\|^{1/2}_{L^2(\Om)} \lt(1+\|\nb u\e\|_{L^2(\Om)}\rt) \le C
\lt(\eps^2\log(1/\eps)\rt)^{1/4}\lt(1+\sqrt{\log(1/\eps)}\rt)
\,\to\,0\quad\text{ as }\eps\dw0.
\]
It follows from \cref{lem_Jacobien_reflechi} that $R(u\e,\vhi)$ goes to 0 as $\eps$ goes to $0$.
Passing to the limit in~\cref{proof_thm_weak_conv_Jac_1} for all test functions of the above form,
we get
\[
\langle\hat J\llcorner\Ne_-(r),\varphi\rangle =
\frac{1}{2}\langle\hat J\llcorner\Ne_-(r),\varphi\rangle
+\frac{1}{2}\langle\hat J\llcorner\Ne_+(r),\varphi\rangle
\]
so that
\[
\langle\hat J\llcorner\Ne_-(r),\varphi\rangle = \langle\hat J\llcorner\Ne_+(r),\varphi\rangle.
\]
Recall that $\vhi=\vhi\circ\cR$, thus we have, as measures,
\begin{equation}\label{proof_thm_weak_conv_Jac_pushf_meas}
\hat J\llcorner\Ne_+(r) = \cR_\#\bigl(\hat J\llcorner\Ne_-(r)\bigr).
\end{equation}
Since every $\vhi\in\Co_c^{0,1}(\Ne_-(\olr))$ is supported in $\overline{\Ne_-(r)}$
for some $r<\olr$, the identity \cref{proof_thm_weak_conv_Jac_pushf_meas} holds with $r=\olr$.
As a consequence $Z$ is actually a finite set since $Z\cap\ol\Omega$ is finite (recall $\supp\hat J$ is
locally finite in $\Om_{\olr}$) and $\#(Z\setminus\ol\Om)\leq \#(Z\cap\Om)$.
Thus \cref{proof_thm_weak_conv_Jac_pushf_meas} implies
\begin{equation}\label{proof_thm_weak_conv_Jac_00}
\hat J =\sum_{i=1}^{N_{\text{int}}} d(x_i^*)\pi\delta_{x^*_i}
+\sum_{k\,|\,x_k^*\in \Ne_-(\olr)} d(x_k^*)\pi \delta_{\cR(x^*_k)}
+\sum_{l\,|\, z_l^*\in Z\cap\pt\Om} d(z_l^*)\pi \delta_{z_l^*}.
\end{equation}
We now identify the points in $Z\cap\partial\Omega$.
Considering now test functions $\vhi\in \Co_c^{0,1}(\Ne_-(\olr)\cup\partial\Omega)$ extended as
above, passing to the limit in \cref{proof_thm_weak_conv_Jac_1}, splitting $\Ne(\ol r)$ along
$\Ne_-(\olr)\sqcup\partial\Omega\sqcup\Ne_+(\olr)$ and using the previous identity,
we find
\[\begin{aligned}
\langle J\llcorner\Ne_-(\olr),\varphi\rangle+\langle J\llcorner\partial\Omega,\varphi\rangle
&= \frac{1}{2}\langle \hat J\llcorner\Ne_-(\olr),\varphi\rangle+ \frac{1}{2}\langle \hat J\llcorner\Ne_+(\olr),\varphi\rangle+ \frac{1}{2}\langle \hat J\llcorner\partial\Omega,\varphi\rangle\\
&= \langle J\llcorner\Ne_-(\olr),\varphi\rangle+ \frac{1}{2}\langle \hat J\llcorner\partial\Omega,\varphi\rangle,
\end{aligned}
\]
hence $J\llcorner\partial\Omega=\frac{1}{2}\hat J\llcorner\partial\Omega$ in the sense of measures.
This shows that $Z\cap\partial\Om = \{ y_j^* ~:~ 1\le j\le N_{\text{bdry}}\}$ which, combined
with \cref{proof_thm_weak_conv_Jac_00}, gives \cref{hatJ}. This concludes the proof.
\end{proof}

In~\cite{ABC24} it is also stated that $\GL\e(u\e)- D \pi
\log(1/\eps)\ge -o(\log(1/\eps))$, where $D=\sum |d(x_i^*)|+\sum |d(y_j^*)|/2$. We need here a more precise lower bound for the smallest value of $D$, namely $|1-N|$. The required result is established in~\cite{ABV23}:
\begin{proposition}[Inequality~(5.4) in \cite{ABV23}]
\label{prop_low_GLe}
With the same assumptions as in \cref{thm_cvJe}, it holds
\[
\liminf_{\eps\dw0} \GL\e(u\e)-  |1-N| \pi \log(1/\eps) \ge - C.
\]
\end{proposition}

As a corollary, we obtain \cref{prop_split_bound}:

\begin{proof}[Proof of \cref{prop_split_bound}]
The estimate~\cref{nrj_bound_split_1} follows from
\[
\GL\e(u\e)\le \E\e(u\e)\le |1-N|\, \pi\log(1/\eps)+ \olc k\e = O(\log(1/\eps)).
\]
Next, by \cref{prop_low_GLe}, we have
\be\label{PourLaGammaConvergenceDanslIntro}
\dfrac{k\e}2\int_\Om(\Div u\e)^2\, \le   |1-N|\, \pi\log(1/\eps)+ \olc k\e  - \GL\e(u\e) \le  \olc k\e +C.
\ee
Dividing by $k\e\gtrsim 1$, we get~\cref{nrj_bound_split_2}.
\end{proof}

\begin{proof}[Proof of \cref{thm_weak_compactness}]
The convergence of $Ju\e$ up to extraction of a subsequence and the form of the limit follow from \cref{thm_cvJe}.\\
For the compactness of $u\e$ we observe that by~\cref{nrj_bound_split_1} we have that $u\e$ is bounded in $L^4(\Om)$ and from the bound~\cref{nrj_bound_split_2} that $u\e$ is bounded in $H_{\Div}(\Om,\R^2)$. Therefore, up to further extraction  of a subsequence, we obtain $u\e\to u$ weakly in $L^4\cap H_{\Div}(\Om,\R^2)$ for some $u\in L^4\cap H_{\Div}(\Om,\R^2)$.\\
We now show that $\|u\|_{L^\infty}\leq 1$. Take $\varphi\in L^\infty(\Om,\R_+)$. Then we have
$\varphi^{1/4} u\e$ converges weakly to $\varphi^{1/4} u$ in $L^4(\Om)$, thus by weak lower
semicontinuity of the $L^4$ norm and the fact that $|u\e|^4\to 1$ in $L^1(\Om)$, we have
\[
\int_{\Om} \varphi |u|^4 \leq \liminf_{\eps\to 0} \int_{\Om} \varphi |u\e|^4 = \int_{\Om} \varphi.
\]
Hence $\int_{\Om} \varphi (1-|u|^4) \geq 0$ for all $\varphi\in L^\infty(\Om,\R_+)$. Choosing
$\varphi = \mathbf{1}_{\{|u|>1\}}$ we then obtain $|\{|u|>1\}|=0$, so that $\|u\|_{L^\infty}\leq 1$.
Finally, since $u\e\cd\nu=0$ on $\pt\Om$, the identity~\cref{thm_compactness_normal_trace} holds true with $u\e$ in place of $u$. Passing to the limit $\eps\to0$, we recover~\cref{thm_compactness_normal_trace} by continuity of the normal trace operator in $H_{\Div}(\Om,\R^2)$ in the weak topology.
\end{proof}

\section{Entropies and strong compactness}
\label{S3}

The main goal of this section is to establish the strong compactness of a sequence of maps satisfying the energy bounds~\cref{nrj_bound_split_1,nrj_bound_split_2}.

We first explain how an energy bound on the energy and the divergence provides a control on the entropy production:

\begin{theorem}\label{thm_AG_strong_compactness}
Let $\om\sub\R^2$ be a bounded domain, let $\delta>0$ and let $M_j\in \Co^{0,1}(\ol{\om},\R^{2\times 2})$ be a sequence such that  $\Det(M_j)\ge \delta$ for every $j\ge1$ and $\|DM_j\|_\oo$ is bounded.\\
For each $j\geq 1$, let $\eps_j\dw0$ and $v_j\in W^{1,2}(\om,\R^2)$. Assume that there exists $\widetilde C\ge0$ such that for every $j\geq 1$,
\[
\GL_{\eps_j}(v_j;\om)\le \widetilde C\log(1/\eps_j)\qquad \text{and}\qquad \int_\om (\Div (M_j\circ
v_j))^2\, \le \widetilde C.
\]
Then for every $\Phi\in\ENT$ (recall \cref{def_entrop}), the sequence $\Div(M_j\Phi\circ v_j)$ is relatively compact in $W^{-1,2}(\om)$.
\end{theorem}

In the previous statement, we need to incorporate a left composition by $M_j$ because of the distortion of the divergence operator across the boundary of $\Omega$ (see \cref{def_A}).

From the preceding control of the entropy production, we obtain $L^4$-compactness exactly as in~\cite{ADLM99,DKMO01}:
\begin{theorem}\label{thm_EntropyImpliesCompactness}
Let $\om\sub\R^2$ be a bounded domain, let $\delta>0$ and let $(M_j)_j$ be as in \cref{thm_AG_strong_compactness}. If $(v_j)_j$ is a sequence in $W^{1,2}(\om,\R^2)$ such that $|v_j|\to 1$ in $L^4(\omega)$ and for every $\Phi\in\ENT$, the sequence $\Div(M_j\Phi\circ v_j)$ is relatively compact in $W^{-1,2}(\om)$, then, there exists $v\in L^1(\om,\Sp^1)$ such that up to extraction of a subsequence, $v_j\to v$ in $L^4(\om)$ as $j\up\oo$.
\end{theorem}

As a consequence we have the following:

\begin{corollary}
\label{thm_strong_compactness_Omovr}
Let $u\e\in W^{1,2}_T(\Om,\R^2)$ satisfy the energy bounds~\cref{nrj_bound_split_1,nrj_bound_split_2}. Then the family $\Div(A \Phi \circ u\e)$, $0<\eps\le1/2$ is relatively compact in $W^{-1,2}\loc(\Om_{\olr})$ for every $\Phi\in \ENT$ and there exists $u\in L^1(\Om_{\olr},\Sp^1)$ such that up to extraction of a subsequence $u\e\to u$ in $L^4\loc(\Om_{\olr})$.
\end{corollary}
In particular, restricting to $\Om$, this corollary yields \cref{prop_intro_entrop} and
\cref{thm_strong_compactness}~\cref{thm_strong_compactness_i}.
\begin{proof}[Proof of \cref{thm_strong_compactness_Omovr}]
Let $0<r<\olr$. First, from \cref{def_A} we have
\[
A\in \Co^{0,1}(\Om_{r},\R^{2\times 2})
\quad
\text{with}
\quad
\Det A\ge \inf_{\Ne(r)}\dfrac{1+\kappa h}{1-\kappa h}
\ge \frac{1-\|\kappa\|_\oo r}{1+\|\kappa\|_\oo r}>0,
\]
where we have used that $\olr\|\kappa\|_\oo\le 1$ by~\cref{bound_ovr} and that the map
$x\mapsto\frac{1+x}{1-x}$ is increasing in~$(-\infty,1)$.\\
Using the Cauchy--Schwarz inequality, we have
\[
\||u\e|^4-1\|_{L^1(\Omega)} \leq \||u\e|^2-1\|_{L^2(\Omega)}\||u\e|^2+1\|_{L^2(\Omega)}.
\]
By the bound~\cref{nrj_bound_split_1}, the first factor in the right-hand side of the previous
inequality goes to $0$ and the second factor is bounded,
so that $|u\e|^4\to 1$ in $L^1(\Omega)$. In particular, $(u_\eps)_\eps$ is bounded in $L^2(\Omega)$, thus from \cref{lemma_WT_W}, \cref{coro_DivAu} and the bounds~\cref{nrj_bound_split_1,nrj_bound_split_2}, it follows that $u_\eps\in W^{1,2}(\Om_r,\R^2)$ together with the estimates
\[
\GL_{\eps}(u\e;\Om_r)\le C(r)\log(1/\eps)\qquad \text{and}\qquad \int_{\Om_r} (\Div
(A u\e))^2\, \le C(r).
\]
The result follows by applying \cref{thm_AG_strong_compactness,thm_EntropyImpliesCompactness} with $M=A$ and $\om=\Om_r$.
\end{proof}

  The proof of \cref{thm_AG_strong_compactness,thm_EntropyImpliesCompactness} is based on methods developed for the study of the
  Aviles--Giga functional, and more specifically in~\cite{ADLM99,DKMO01}. Let us give a brief overview before going to the detailed proof. The main ingredient is the notion of entropy associated to the constraints $|u|=1$ and $\Div u=0$ introduced in \cref{def_entrop} for the Aviles--Giga functional, defined  for $\eps>0$ and for vector fields $v\in W^{1,2}(\om,\R^2)$ satisfying  $\Div v=0$ on a bounded domain $\om\sub\R^2$ by
 \begin{align*}
 \AG\e(v;\om) &\coloneqq \eps \GL\e(v;\om)  =\dfrac\eps2\int_\om|\nb v|^2+ \dfrac1{4\eps}\int_\om (1-|v|^2)^2.
 \end{align*}
 It is established in~\cite{ADLM99,DKMO01} that given a family of divergence-free vector fields $v\e\in W^{1,2}(\om,\R^2)$ with $0<\eps\le 1$ such that
 \[
 \sup_{0<\eps\le 1} \AG\e(v\e;\om)<\oo,
 \]
 there exists $v\in L^1(\om,\Sp^1)$ such that up to extraction of a subsequence $v\e\to v$ in $L^4(\om)$ as~$\eps\dw0$. As a variant, the constraint $\Div v=0$ can be relaxed and replaced by the addition of a penalization term
 \[ P(v\e)=\eps^{-1}\norm{\Div v\e}_{\dot H^{-1}(\R^2)}^2 \]
 to $\AG\e(v\e;\om)$ (where $v\e$ is extended by $0$ on $\R^2\sm\om$, see~\cite{DLO03}). With the same method, we can consider instead a $L^1$-penalization of the divergence,
 \[
 P(v\e)=\int_\om \abs{\Div v\e}\,,
 \]
 (see~\cite[Theorem~5.4]{GMPS23}). In this case the limit $v$ may not be divergence-free. A fortiori, this covers the case of a $L^2$-penalization of the divergence $P(v\e)=\int_\om (\Div v\e)^2\,$ which is close to our situation. Indeed, we have by~\cref{nrj_bound_split_1,nrj_bound_split_2},
 \[
 \sup_{0<\eps\le1/2} \AG\e(u\e;\Om) +\dfrac12\int_\Om (\Div u\e)^2\,<\oo.
 \]
 However, here we also need compactness of the family of extensions $u\e\in
 W\loc^{1,2}(\Om_{\olr},\R^2)$ and for this, we have to consider the operator  $\Div (A(x)\cd)$ instead of $\Div$. For this reason, we provide a complete proof.  The section is organized as
 follows: in a first subsection we introduce some material about entropies and in a second subsection, we prove \cref{thm_AG_strong_compactness,thm_EntropyImpliesCompactness}.

\subsection{Entropies and their properties}
\label{S31}

In this subsection, we present a constructive way to build entropies.

\begin{definition}
\label{def_entrop2}
Denoting $\T\coloneqq\R/2\pi\Z$ the 1-dimensional torus, we define for $\lambda\in \Co^\oo(\T)$ the mapping $\Phi_\lambda\in \Co^\oo(\Sp^1,\R^2)$ by
\[
\Phi_\lambda\binom{\cos\te}{\sin\te} = \lambda(\te) \binom{\cos\te}{\sin\te} +\lambda'(\te) \binom{-\sin \te}{\ \cos\te}.
\]
We extend $\Phi_\lambda$ on $\R^2$ by setting
\[
\Phi_\lambda(\xi)=\chi_0(|\xi|)\Phi_\lambda(\xi/|\xi|),\qquad\text{for }\xi\in\R^2,
\]
where $\chi_0$ is the cut-off function of \cref{def_entrop}.
\end{definition}
%
%
%
%

We will use the following properties from~\cite{DKMO01,JOP02}, see also~\cite{GMPS23}.\footnote{In~\cite{GMPS23}, the linear constraint is $\nb^\perp\cd v=0$ or equivalently $\Div( v^\perp)=0$ instead of $\Div v=0$. As a consequence, we have to apply a rotation of angle $\pm\pi/2$ when borrowing formulas from this paper.}

\begin{lemma}[{\cite[Lemmas~1,2,3,5]{DKMO01}, see also \cite[Lemmas~3.2,3.3,4.5]{GMPS23}}]~
\label{lem_entrop}
\begin{enumerate}[(i)]
\item   \label{lem_entrop_i}
The mapping $\lambda\mapsto\Phi_\lambda$ defines a bijection from $ \Co^\oo(\T)$ onto $\ENT$. In other words,
\[
\forall \lambda\in \Co^\oo(\T),\ \  \Phi_\lambda\in \ENT\qquad\text{and}\qquad \forall\Phi\in \ENT\ \  \exists !\lambda\in \Co^\oo(\T)\ \ \text{s.t. }\Phi_\lambda=\Phi.
\]
\item  \label{lem_entrop_ii}
Let $\lambda\in \Co^\oo(\T)$. There exist $\Psi_\lambda\in \Co^\oo_c(\R^2,\R^2)$ and $\alpha_\lambda\in \Co^\oo_c(\R^2,\R)$ both supported in $\ol B_2\sm B_{1/2}$ such that
\be\label{lem_entrop_DPhi}
D \Phi_\lambda(\xi) + 2\Psi_\lambda(\xi)\otimes {\xi} =\alpha_\lambda(\xi)\Id\qquad \text{for every }\xi\in\R^2.
\ee
In particular, for $v\in W^{1,1}(\om,\R^2)$, $\om\sub\R^2$ open set, taking $\xi=v$, right multiplying by $Dv$ and taking the trace we obtain
\be\label{lem_entrop_muPhi}
\Div(\Phi_\lambda\circ v)= \alpha_\lambda(v)\Div  v + \Psi_\lambda (v)\cd\nb(1-|v|^2).
\ee
The distribution $\Div(\Phi_\lambda\circ v)$ is called the entropy production of $v$ with respect to $\Phi_\lambda$.\\
Writing $\xi=re_r$ with $r\ge0$ and using the standard notation
\[
e_r=\binom{\cos\te}{\sin \te},\qquad e_\te=\binom{-\sin \te}{\cos\te},
\]
the identity \cref{lem_entrop_DPhi} implies that the functions $\Psi_\lambda$ and $\alpha_\lambda$ have the explicit expressions
\begin{align}
\label{lem_entrop_Psi}
\Psi_\lambda(re_r)&=
\dfrac{\chi_0(r)}{2r^2}(\lambda(\te)+\lambda''(\te))e_r
- \dfrac{\chi_0'(r)}{2r}\lt(\lambda(\te)e_r+\lambda'(\te)e_\te\rt), \\
\label{lem_entrop_alpha}
\alpha_\lambda(re_r)&=\dfrac{\chi_0(r)}r(\lambda(\te)+\lambda''(\te)).
\end{align}
%
\item \label{lem_entrop_iii}Let $\nu$ be a Borel probability measure on $\Sp^1$ such that
\[
\lt(\int_{\Sp^1} \Phi\dif \nu \rt)\we\lt(\int_{\Sp^1} \tilde \Phi\dif \nu \rt) =\int_{\Sp^1}  \lt(\Phi\we\tilde \Phi\rt)\dif \nu\qquad\text{for every }\Phi,\, \tilde \Phi\in \ENT.
\]
Then  $\nu$ is a Dirac mass.
\end{enumerate}
\end{lemma}

First, we extend the identity~\cref{lem_entrop_muPhi} to the modified operator $\Div(P\cdot)$, when $P$ is a fixed matrix.

\begin{lemma}
\label{lem_identity_divP}
Let $P\in\R^{2\times 2}$ and let  $\lambda\in \Co^\oo(\T)$. It holds for $v\in W^{1,1}(\om,\R^2)$ for some open set $\omega\subset\R^2$,
\[
\Div(P\Phi_\lambda\circ v) = [P\Psi_\lambda(v)]\cd\nb(1-|v|^2) +\alpha_\lambda(v) \Div (Pv).
\]
\end{lemma}
\begin{proof}
Using $\xi=v$ in  the identity~\cref{lem_entrop_DPhi}, left multiplying by $P$, right multiplying by $Dv$ and taking the trace leads to
\begin{align*}
\Div(P\Phi_\lambda\circ v)
&=-2\Tr(P(\Psi_\lambda(v)\otimes v) Dv)+\alpha_\lambda(v)\Tr(P Dv)\\
&= [P\Psi_\lambda(v)]\cd\nb(1-|v|^2) +\alpha_\lambda(v)  \Div (Pv),
\end{align*}
which is the result.
\end{proof}

\begin{remark}
Mimicking~\cref{def_entrop} we could define the $P$-entropies as the mappings $\tilde \Phi=\chi_0(|\cd|)\tilde\Phi_0$ with $\tilde \Phi_0\in \Co^\oo(\Sp^1,\R^2)$ such that for every $v\in \Co^1(\omega,\R^2)$,
\[
\lt[\Div(P v)=0\quad\&\quad |v|= 1\quad\text{in }\om\rt]\quad \Longrightarrow\quad \Div [\tilde \Phi\circ v]= 0\quad\text{in }\omega.
\]
We see from the above computation that $\tilde \Phi$ is a $P$-entropy if and only if $\tilde \Phi=P\Phi$ for some $\Phi\in \ENT$.  In this sense the space $P\ENT$ is the space of entropies associated to the linear constraint $\Div (P v)=0$ and the pointwise nonlinear constraint $|v|=1$.
\end{remark}

We also need to consider matrices $P=M(x)$ depending on $x$. Using the rule for the differentiation of products and \cref{lem_identity_divP}, we get immediately:
\begin{lemma}
\label{lem_identity_divM}
Let $M\in \Co^{0,1}(\om,\R^{2\times 2})$ and let  $\lambda\in \Co^\oo(\T)$. It holds for $v\in W^{1,1}(\om,\R^2)$,
\[
\Div(M\Phi_\lambda\circ v) = [M\Psi_\lambda(v)]\cd\nb(1-|v|^2) +\alpha_\lambda(v) \Div (Mv)
+\Tr(DM [\Phi_\lambda(v) - \alpha_\lambda(v)v]),
\]
with $DM[\xi]\coloneqq (\sum_k \partial_j M_{ik}\xi_k)_{i,j}$.\\
\end{lemma}

\subsection{Proof of \texorpdfstring{\cref{thm_AG_strong_compactness,thm_EntropyImpliesCompactness}}{Theorems}}
\label{S32}

We start with a useful lemma to control the entropy productions.

\begin{lemma}
\label{lem_DivMv}
Let $\om\subset \R^2$ be a  bounded domain and let $M\in \Co^{0,1}(\om,\R^{2\times 2})$. 
For every $\Phi\in\ENT$ there exists $C=C(\Phi,\om)\ge0$  such that
 for every $v\in W^{1,1}(\om,\R^2)$ and every $\zeta\in \Co_c^1(\om)$,
\begin{multline*}
\lt|\int_\om\Div(M\Phi\circ v)\,\zeta\, \rt| \le C\|M\|_\oo \lt\|1-|v|^2\rt\|_{L^2(\om)} \|\nb\zeta\|_{L^2(\om)}.\\
+C\Big(
\| DM\|_{L^1(\om)}+ \norm{\Div (Mv)}_{L^2(\om)}
 +\|M\|_\oo \|1-|v|^2\|_{L^2(\om)}\|\nb v\|_{L^2}\\
+ \| DM\|_{L^2(\om)} \|1-|v|^2\|_{L^2(\om)}
\Big)  \|\zeta\|_\oo.
\end{multline*}
\end{lemma}

\begin{proof}
Let $\lambda\in \Co^\oo(\T)$ such that $\Phi=\Phi_\lambda$ and {recalling \cref{lem_entrop_DPhi}, we} denote $\Psi=\Psi_\lambda$, $\alpha=\alpha_\lambda$. By~\cref{lem_identity_divM}, we have for $v\in W^{1,1}(\om,\R^2)$,
\begin{align*}
\Div (M\Phi\circ v) &= [M\Psi(v)]\cd\nb(1-|v|^2) +\alpha(v) \Div (Mv)
+\Tr(DM [\Phi(v) - \alpha(v)v])\\
& \eqqcolon\, f_1 + f_2 + f_3.
\end{align*}
Let $\zeta\in \Co_c^1(\om,\R^2)$. We estimate successively the terms $\lt|\int f_j\zeta\,\rt|$ for  $j=1,2,3$.

\noindent
(1) For the first term, we integrate by parts and use Cauchy--Schwarz. Recalling that $\Psi$ and $D\Psi$ are bounded we get
\begin{multline}
\lt|\int_{\om} f_1\zeta\,\rt|
\le \lt\|1-|v|^2\rt\|_{L^2(\om)} \big[\|M\|_\oo\|\Psi\|_\oo\|\nb \zeta\|_{L^2(\om)}\\
\qquad \qquad\qquad\qquad\qquad+  \lt(\|M\|_\oo\|D\Psi\|_\oo\|\nb v\|_{L^2(\om)} + \|DM\|_{L^2(\om)}
\|\Psi\|_\oo\rt) \|\zeta\|_\oo\big]\\
\le C(\Phi)\lt\|1-|v|^2\rt\|_{L^2(\om)} \lt[ \|M\|_\oo\|\nb \zeta\|_{L^2(\om)} +  (\|M\|_\oo \|\nb
v\|_{L^2(\om)}+ \|DM\|_{L^2(\om)} )\|\zeta\|_\oo\rt].
\label{estimate_f1}
\end{multline}
(2) For the second term, we have by Cauchy--Schwarz and since $\alpha$ is bounded
\[
\lt|\int_{\om} f_2\zeta\,\rt| \le\sqrt{|\om|}\, \|\alpha\|_\oo \norm*{\Div (Mv)}_{L^2(\om)} \|\zeta\|_\oo \le C(\Phi,\om) \norm*{\Div (Mv)}_{L^2(\om)} \|\zeta\|_\oo.
\]
(3) For the last term, we have
\[
\lt|\int_{\om} f_3\zeta\,\rt|\le \|\Phi-\alpha \Id\|_\oo \lt\| DM\rt\|_{L^1(\om)} \|\zeta\|_\oo\le C(\Phi) \lt\| DM\rt\|_{L^1(\om)} \|\zeta\|_\oo.
\]
Summing the estimates for $j=1,2,3$ concludes the proof.
\end{proof}

\begin{proof}[Proof of \cref{thm_AG_strong_compactness}]
The proof closely follows~\cite{DKMO01}, except for the presence of the matrices $M_j$. Let $\om$,
$M_j$, $\delta$, $v_j$ and $\widetilde C$ be as in the statement of the theorem. We observe that
given $\Phi\in \ENT$, the sequence $\Div \lt[M_j\Phi\circ v_j\rt]$  is relatively compact in $W^{-1,2}(\om)=(W^{1,2}_0(\om))'$. Indeed, applying \cref{lem_DivMv} with $M=M_j$, $v=v_j$, this is proved exactly as in~\cite[Lemma~3.1]{DKMO01} (see also~\cite{Murat81} or~\cite[Lemma~28]{Tartar79}). We do not repeat the arguments.
\end{proof}

\begin{proof}[Proof of \cref{thm_EntropyImpliesCompactness}]~\\
\noindent\textit{Step 1.}  Up to extraction of a subsequence, we assume that $M_j\to M$ in $\Co^0(\om)$ for
some $M\in \Co^{0,1}(\om)$ such that $\Det M\ge\delta$ on $\om$. We consider the sequence of Radon measures over $\om\times \R^2$ defined by
\[
\langle \mu_j,\vhi\rangle \coloneqq\int_\om \vhi(x,v_j(x))\dif x\qquad \text{for }\vhi\in \Co_c^0(\om\times\R^2).
\]
This sequence is uniformly bounded, hence, up to further extraction of a subsequence, we have
$\mu_j\to\mu_\oo$ weakly-$\star$ in the space of Radon measures. This convergence corresponds to the
convergence of $v_j$ as Young measures. By disintegration, $\mu_\infty = \nu_x\otimes\Leb$, where
for $x\in\om$, $\nu_x$ is a Borel probability measure on $\Sp^1$ and $x\mapsto \int \psi(\xi) \cd
	\dif\nu_x(\xi)$ is measurable for every $\psi\in \Co^0(\Sp^1)$. This is an application of the fundamental theorem for Young measures, see \textit{e.g.}~\cite{Ball89} 
where we use the fact that $|v_j|^2\to1$ in $L^2(\om)$ to deduce  that the $\nu_x$ are probability measures supported on $\Sp^1$.

For every $\Phi,\tilde\Phi\in\ENT$ and $\zeta\in \Co_c^0(\om,\R^2)$, $\eta\in \Co_c^0(\om)$, by the
uniform convergence $M_j\to M$, the convergence of $v_j$ as Young measures and the fact that
$\Phi,\tilde\Phi$ are uniformly bounded, it holds
\begin{equation}
\label{Young_Phi}
\lim_{j\to\infty} \int_\om  M_j(x)\Phi(v_j(x))\cdot\zeta(x)\dif x
=
\int_\om M(x)\left(\int_{\mathbb S^1} \Phi(\xi)\dif \nu_x(\xi)\right)\cdot\zeta(x)\dif x,
\end{equation}
and, recalling that $P\xi \we P\tilde \xi=(\Det P)\xi \we \tilde \xi$ for any $2\times 2$ real matrix $P$
and any $\xi,\tilde\xi\in\R^2$,\\
\begin{multline}\label{Young_PhiTildePhi}
\lim_{j\to\infty} \int_\om
M_j(x)\Phi(v_j(x))\wedge M_j(x)\tilde\Phi(v_j(x))\eta(x)\dif x\\
= \int_\om \Det M(x)
\left(\int_{\mathbb S^1} \Phi(\xi)\wedge\tilde\Phi(\xi)\dif \nu_x(\xi)\right) \eta(x)\dif x.
\end{multline}

\noindent
\textit{Step 2.}
 By Step~1, using the div-curl lemma\footnote{In the present setting, the terminology “div-div
 lemma” may be more appropriate, as the compensated compactness mechanism is applied to a wedge
 product $u_k\wedge v_k=u_k\cdot v_k^\perp$ and $\operatorname{curl}(v_k^\perp)=\Div(v_k)$.}
 \cite{Murat78,Tartar79}, we conclude that for every pair of entropies $\Phi$, $\tilde \Phi\in \ENT$ we have, as weak limits in $L^2\loc(\om)$,
\[
 \lim_{j\up \infty} \lt[M_j\Phi(v_j)\we M_j\tilde\Phi(v_j)\rt]\, =\lt[ \lim_{j\up \infty}M_j\Phi(v_j)\rt]\we\lt[\lim_{j\up \infty}M_j\tilde\Phi(v_j)\rt].
\]
Using the representations~\cref{Young_Phi,Young_PhiTildePhi} and
the identity $P\xi \we P\tilde \xi=(\Det P)\xi \we \tilde \xi$
 we see that for almost every $x\in\om$, it holds
\[
(\Det M)\int_{\Sp^1}  \lt(\Phi\we\tilde \Phi\rt)\dif \nu_x=(\Det M)\lt(\int_{\Sp^1} \Phi\dif \nu_x
\rt)\we\lt(\int_{\Sp^1} \tilde \Phi\dif \nu_x \rt).
\]
Since $\Det M\ge\delta>0$, it follows from \cref{lem_entrop}~\cref{lem_entrop_iii} that $\nu_x$ is a
Dirac mass for almost every $x\in\omega$. Denoting $\nu_x\eqqcolon \delta_{v(x)}$ this limit, by \cite[Corollary~3.2]{Mul99}, we have that $(v_j)_j$
converges to $v$ in measure.
Since $|v_j|^4\to 1$ in $L^1(\om)$, $|v_j|^4$ is uniformly integrable in $\omega$, and since $\om$ is bounded, the
convergence of $v_j$ to $v$ in measure upgrades to a convergence in $L^4(\om)$ by the Vitali convergence
theorem. Note that in particular $|v|=1$ almost everywhere. This ends the proof of the theorem.
\end{proof}

\subsection{Entropy production of the limit}
We establish that the entropy production of any limit $u$ provided by \cref{thm_strong_compactness_Omovr} is controlled in $L^2$. More precisely, we have:
 \begin{proposition}
 \label{prop_entropy_prof_of_u}
 Let $u$ be a limit provided by \cref{thm_strong_compactness_Omovr}. Then, the following holds:
 \begin{enumerate}[(i)]
\item \label{prop_entropy_prof_of_u_i} $\Div (A u)\in L^2\loc(\Om_{\olr})$,
\item \label{prop_entropy_prof_of_u_ii}
 for every $\lambda\in \Co^\infty(\T)$ it holds, in $\D'(\Om_{\olr})$,
 \be\label{Identity_divAPhiu}
 \Div(A\Phi_\lambda\circ u)
=\alpha_\lambda(u) \Div(A u) +
\Tr\lt(DA\lt[\Phi_\lambda(u)-\alpha_\lambda (u)u\rt]\rt).
 \ee
 \end{enumerate}
 \end{proposition}

 Restricting to $\Om$ and recalling that $A\equiv \Id$ in $\Om$, we obtain
 \cref{thm_strong_compactness}~\cref{thm_strong_compactness_ii}.

\begin{proof}[Proof of \cref{prop_entropy_prof_of_u}] Let $u\e$ be a family satisfying the assumptions of \cref{thm_strong_compactness_Omovr} and such that $u_{\eps_j}\to u$ for some $\eps_j\dw0$ and let us fix $0<r<\olr$. We have by lower semicontinuity,
\[
\dfrac12\int_{\Om_{r}}(\Div Au)^2\, \le \liminf_{j\up\oo} \dfrac12\int_{\Om_{r}}(\Div Au_{\eps_j})^2.
\]
Since the right-hand side is bounded by~\cref{nrj_bound_split_1,nrj_bound_split_2} and \cref{coro_DivAu}, this proves the first part of the proposition.\medskip

Next, using \cref{lem_identity_divM}  with $M=A$ , $v=u_{\eps_j}$ and $\om=\Om_{r}$,  we have for $\lambda\in\Co^\oo(\T)$,
\begin{multline}\label{Identity_divMphi_2}
\Div(A\Phi_\lambda\circ u_{\eps_j})=
(A\Psi_\lambda(u_{\eps_j}))\cd\nb(1-|u_{\eps_j}|^2) \\
+\alpha_\lambda(u_{\eps_j}) \Div(Au_{\eps_j}) +
\Tr\lt( DA\lt[\Phi_\lambda(u_{\eps_j})-\alpha_\lambda (u_{\eps_j}) u_{\eps_j}\rt]\rt)\\
\eqqcolon f_{1,j}+f_{2,j}+f_{3,j}.
\end{multline}
First, by dominated convergence, we have $\Phi_\lambda\circ u_{\eps_j}\to\Phi_\lambda\circ u$ in $L^p(\Om_r)$ as $j\up\oo$ for every $p\ge1$. Hence
 \be
\label{proof_prop_entropy_prof_of_u_0}
\Div(A\Phi_\lambda\circ u_{\eps_j})\longto\ \Div(A\Phi_\lambda\circ u)\qquad\text{ in }\mc{D}'(\Om_{\olr}).
\ee
Let us now pass to the limit in the three terms $f_{1,j},f_{2,j},f_{3,j}$. Let $\zeta\in\Co_c^1(\Om_{\olr})$. As in~\cref{estimate_f1} in the proof of \cref{lem_DivMv}, we compute
\begin{multline*}
\lt|\int_{\Om_{r}} f_{1,j}\zeta\,\rt|
\le C(\lambda,r) \lt\|1-|u_{\eps_j}|^2\rt\|_{L^2(\Om_r)} \big\{ ( \|\nb \zeta\|_{L^2(\Om_r)} +\|\zeta\|_\oo) +  \|\nb u_{\eps_j}\|_{L^2(\Om_r)} \|\zeta\|_\oo\big\}.
\end{multline*}
It then follows from~\cref{nrj_bound_split_1} that
\be
\label{proof_prop_entropy_prof_of_u_1}
f_{1,j}\, \st{j\up\oo}\longto\ 0\qquad\text{ in }\mc{D}'(\Om_{\olr}).
\ee
For the second term, we first notice that $\Div (Au_{\eps_j})\to\Div (Au)$ weakly in
$L^2\loc(\Om_{\olr})$ since the convergence holds distributionally and $(\Div (Au_{\eps_j}))_j$ is bounded in $L^2$. Moreover, $\alpha_\lambda(u_{\eps_j})\to \alpha_\lambda(u)$ in $L^p(\Om_{\olr})$ for every $1\leq p<\infty$. Hence, by weak-strong convergence, it holds
\be
\label{proof_prop_entropy_prof_of_u_2}
f_{2,j}\, \st{j\up\oo}\longto\ \alpha_\lambda(u) \Div(A u)\qquad\text{weakly in }L^1\loc(\Om_{\olr}).
\ee
 Similarly,
 \be
\label{proof_prop_entropy_prof_of_u_3}
f_{3,j}\, \st{j\up\oo}\longto\ \Tr\lt(DA\lt[\Phi_\lambda(u)-\alpha_\lambda (u)u\rt]\rt) \qquad\text{ in }L^p\loc(\Om_{\olr}),
 \ee
 for every $1\leq p<\infty$. Passing to the limit in~\cref{Identity_divMphi_2} using~\cref{proof_prop_entropy_prof_of_u_0,proof_prop_entropy_prof_of_u_1,proof_prop_entropy_prof_of_u_2,proof_prop_entropy_prof_of_u_3} yields~\cref{Identity_divAPhiu}.
\end{proof}



\section{Zero states, blow-up and trace of \texorpdfstring{$u$}{u}}
\label{S4}

In this section, we exploit the fact that the blow-up of the vector field $u$ provided by \cref{thm_strong_compactness_Omovr} with respect to a point $x\in\ol\Om$ yields a zero-state in the sense of~\cite{JOP02}:

\begin{definition}~\label{def_zerostate}
Let  $v\in L^1\loc(\R^2,\Sp^1)$. We say that $v$ is a zero-state if $\Div(\Phi\circ v)=0$ for every $\Phi\in \ENT$ \ds{in the sense of distributions}. Recall that $\Phi=\Id$ is an entropy so that, in particular, $\Div v=0$ in $\R^2$.
\end{definition}

 \begin{proposition}
\label{prop_wandering_blow_up_to_zero_state}
  Let $u$ be a limit provided by \cref{thm_strong_compactness_Omovr}. For $x\in\ol\Om$ and $0<r<\olr$, we define
 \[
 u_{x,r}(y)\coloneqq u(x+ry)\qquad\text{for }y\in\dfrac1r \lt(\Om_{\olr}-x\rt).
 \]
 Let $x_j\in \ol\Om$, $r_j\dw0$ be two sequences.  There exists a zero-state $v$ such that up to extraction of a subsequence,
\[
u_{x_j,r_j}\longto  v \quad\text{ in }L^1\loc(\R^2)\quad\text{ as }j\up\oo.
\]
Moreover,
\be
\label{prop_wandering_blow_up_to_zero_state_1}
\Div( [Au]_{x_j,r_j})\longto \Div v =0 \text{ in }L^2\loc(\R^2)\quad\text{ as }j\up\oo.
\ee
 \end{proposition}

 \begin{proof}
Let $\Phi=\Phi_\lambda\in\ENT$. By~\cref{Identity_divAPhiu} in \cref{prop_entropy_prof_of_u} and scaling we have for $j\ge1$,
\begin{multline*}
\Div(A_{x_j,r_j}\Phi_\lambda\circ u_{x_j,r_j})=\\
\alpha_\lambda(u_{x_j,r_j}) \Div([Au]_{x_j,r_j}) +
\Tr\lt[D A_{x_j,r_j}\lt(\Phi_\lambda(u_{x_j,r_j})-\alpha_\lambda (u_{x_j,r_j})u_{x_j,r_j}\rt)\rt].
 \end{multline*}
Let $R>0$ and let  $\zeta\in \Co^1_c(B_R)$. We have $\supp\zeta \sub B_R \sub\dfrac1{r_j} \lt(\Om_{\olr}-x_j\rt)$ for $j$ large enough. Using the previous identity and Cauchy--Schwarz we compute
\begin{multline}
\label{proof_prop_wandering_blow_up_to_zero_state_1}
\lt|\int_{B_R}\Div(A_{x_j,r_j}\Phi_\lambda\circ u_{x_j,r_j})\,\zeta\, \rt|\\
\le C(\lambda)\lt(\lt\|  DA_{x_j,r_j}\rt\|_{L^2(B_R)}+  \norm*{\Div ([Au]_{x_j,r_j})}_{L^2(B_R)}\rt)  \|\zeta\|_{L^2}.
\end{multline}
On the one hand, since $A\in \Co^{0,1}(\Om_{\olr/2})$, we have $D [A_{x_j,r_j}]\to 0$ in $L^\oo(B_R)$ and on the other hand it holds
\be
\label{proof_prop_wandering_blow_up_to_zero_state_2}
 \norm*{\Div ([Au]_{x_j,r_j})}_{L^2(B_R)} = \norm*{\Div (Au)}_{L^2(B_{Rr_j}(x_j))}
 \ee
 which goes to 0 as $r_j\dw0$ because $\Div (Au)\in L^2\loc(\Om_{\olr})$. We conclude that the right-hand side of~\cref{proof_prop_wandering_blow_up_to_zero_state_1} goes to 0.
 By \cref{thm_EntropyImpliesCompactness}, we deduce that there exists $v\in L^1\loc(\R^2,\Sp^1)$ such that, up to extraction of a subsequence, $u_{x_j,r_j}\to v$ in $L^1\loc(\R^2)$ as $j\up\oo$. Now since $x_j\in \ol\Om$ we have $A_{x_j,r_j}\to \Id$ in $L^\oo(B_R)$ and passing to the limit $j\up\oo$, we obtain
 \[
A_{x_j,r_j}\Phi_\lambda\circ u_{x_j,r_j}\ \longto\ \Phi_\lambda\circ v\quad\text{ in }L^1(B_R)\quad\text{ as }j\up\oo,
\]
Passing to the limit in~\cref{proof_prop_wandering_blow_up_to_zero_state_1} we conclude that
\[
\Div(\Phi_\lambda\circ v)=0 \qquad\text{in }\mc{D}'(B_R).
\]
Since this holds true for every $R>0$ and every $\lambda\in \Co^\oo(\T)$, we conclude that $v$ is a zero-state (in particular $\Div v=0$).

Passing to the limit in~\cref{proof_prop_wandering_blow_up_to_zero_state_2}, we see that $\Div
([Au]_{x_j,r_j})$ converges to $0$ in $L^2\loc(\R^2)$ and since it also converges to $\Div v$ in the
sense of distributions the last point of the proposition is established.
 \end{proof}

It turns out that zero-states are completely characterized in~\cite{JOP02}.

\begin{theorem}[{\cite[Theorem~1.1]{JOP02}}]\label{thm_zero_states}
Let $v:\R^2\to\Sp^1$ be a zero-state then, either $v\equiv v_0$  for some $v_0\in\Sp^1$ or there exist $x_0\in\R^2$ and $\sigma_0\ds{\in\{\pm1\}}$ such that
\[
v(x)=\sigma_0\dfrac{(x-x_0)^\perp}{|x-x_0|}\qquad\text{in }\R^2.
\]
 \end{theorem}

As a consequence we obtain a characterization of blow-up limits of $u$ at a point $x\in\pt\Om$. The idea
is that, by the classification of zero-states, such a blow-up
limit $v$ must fall in one of the following categories: (1) either a constant map, which must be
tangent to the boundary because of the tangential boundary condition, i.e. $v=\pm\tau(x)$, or (2) a
divergence-free vortex $v=\frac{(\cdot\,-x)^\perp}{|\cdot\, -x|}$; however, the latter case is
incompatible with the tangential boundary condition.

  \begin{proposition}
  \label{prop_unique_blow_ups}
 Let $u$ be a limit provided by \cref{thm_strong_compactness_Omovr}. For every connected component
 $\Gamma$ of $\pt\Om$, there exists $\sigma=\sigma(u,\Gamma)\in\{\pm 1\}$ such that the
 following holds.
For every $x_0\in\Gamma$, we have
\begin{equation}\label{prop_unique_blow_ups_res1}
u_{x,r}\to \sigma \tau(x_0)\qquad\text{in }L^1\loc(\R^2)\text{, as }(x,r)\to (x_0,0) \text{ in
}\Gamma \times\R_+^*,
\end{equation}
where $u_{x,r}$ is the blow-up of $u$ at $x$ at scale $r$, defined by
 \[
 u_{x,r}(y)\coloneqq u(x+ry)\qquad\text{for }y\in\dfrac1r \lt(\Om_{\olr}-x\rt).
 \]
 As a consequence,
\be\label{equation_unique_blow_ups}
\lim_{r\dw 0}\sup_{x\in\Gamma}  \dfrac1{r^2}\int_{B_r(x)\cap\Om} |u(y)-\sigma\tau(x)|\dif y=0.
\ee
\end{proposition}

\begin{proof}
The proof is divided into three steps.\\
\noindent\textit{Step 1. Blow-up limits near a fixed boundary point.}\\[5pt]
Let $x\in\partial\Om$ and let $(x_j,r_j)$ be a sequence in $\pt\Om\times\R_+$ such that
$(x_j,r_j)\to (x,0)$. We show that, up to the extraction of a subsequence,
$(u_{x_j,r_j})_j$ converges in $L^1_\mathrm{loc}(\R^2)$ to a constant map, either $-\tau(x)$ or $\tau(x)$.\\
Indeed, by \cref{prop_wandering_blow_up_to_zero_state}, up to the extraction of a subsequence,
$(u_{x_j,r_j})_j$ converges in $L^1_\mathrm{loc}(\R^2)$ to a zero-state $v$.  Let $\zeta\in
\Co^1_c(B_R)$, for some $R>0$.
Since $u$ admits null normal traces in $H_{\Div}(\Om,\R^2)$, for every $j$ large enough we have the identity
\[
\int_{\frac1{r_j} (\Om-x_j)} u_{x_j,r_j}\cd  \nb\zeta + \Div (u_{x_j,r_j})\zeta\, =0.
\]
Passing to the limit and taking into account~\cref{prop_wandering_blow_up_to_zero_state_1} we get\\
\be
\label{proof_prop_blow_ups_on_dOm_1}
\int_{H(x)} v\cd  \nb\zeta\, =0,
\ee
where $H(x)$ is the half space
\[
H(x)=\lt\{y\in\R^2:\nu(x)\cd y<0\rt\}.
\]
Since $R$ and $\zeta\in\Co^1_c(B_R)$ are arbitrary, we deduce that
\cref{proof_prop_blow_ups_on_dOm_1} holds for every $\zeta\in \Co_c^1(\R^2)$.
Recalling the classification of zero-states in \cref{thm_zero_states}, we see that the only
zero-states satisfying~\cref{proof_prop_blow_ups_on_dOm_1} are the constant mappings
$\tau(x)$ or $-\tau(x)$. This concludes the first step.

\medskip
\noindent\textit{Step 2. Proof of \cref{prop_unique_blow_ups_res1} -- Blow-up limits on a connected component of the boundary.}\\
We prove that there exists $\sigma=\sigma(u,\Gamma)$ such that for every sequence $(x_j,r_j)\to (x,0)$ in $\Gamma\times\R_+^*$, the corresponding sequence $(u_{x_j,r_j})_j$ converges in $L^1_\mathrm{loc}$ to $\sigma \tau(x)$.

By Step 1, such limits are given by $-\tau(x)$ or $\tau(x)$. Assume by contradiction that for two
sequences $(x_j^\pm,r_j^\pm)\to (x,0)$ in $\Gamma\times\R_+^*$, one has
that $(u_{x_j^{\pm},r_j^{\pm}})_j$ converges in
$L^1_{\mathrm{loc}}$ respectively to $\pm\tau(x)$.

We define for $(x,r)\in\Gamma\times (0,\olr)$,
\[
f(x,r)\coloneqq \frac{1}{\pi r^2}\int_{B_r(x)}u(y)\cdot\tau(x) \dif y
=\frac{1}{\pi}\int_{B_1(0)}u_{x,r}(y)\cdot\tau(x) \dif y.
\]
The first expression of $f$ shows that $f$ is continuous in $\Gamma\times (0,\olr)$ by dominated
convergence. Moreover, by $L^1$-convergence, we have that $f(x_j^\pm,r_j^\pm)\to\pm 1$ as
$j\to\infty$. Since $f$ is continuous and the set $X_j\coloneqq \Gamma\times (0,\max(r_j^-,r_j^+))$
is connected, we have that $f(X_j)$ is connected. Hence, for every $j$, there exists $(x_j,r_j)\in X_j$ such that $f(x_j,r_j)=0$.

Now, up to extraction of a subsequence, $(x_j,r_j)\to (x,0)$ for some $x\in\Gamma$ by compactness of $\Gamma$, and $u_{x_j,r_j}\to \tilde\sigma\tau(x)$ in $L^1_\mathrm{loc}$ for some $\tilde\sigma=\pm 1$ by Step 1. In particular, $f(x_j,r_j)\to \tilde\sigma\neq 0$, a contradiction.

\medskip
\noindent\textit{Step 3. Proof of \cref{equation_unique_blow_ups}.}\\
We take a sequence $(x_j,r_j)_j$ in $\Gamma\times (0,\olr)$ such that
\[
\limsup_{r\dw 0} \left(\sup_{x\in\Gamma} \dfrac1{r^2}\int_{B_r(x)\cap\Om}
|u(y)-\sigma\tau(x)|\right)
=
\lim_{j\to\infty}
\dfrac1{r_j^2}\int_{B_{r_j}(x_j)\cap\Om} |u(y)-\sigma\tau(x)|.
\]
Up to extraction of a subsequence, by Steps 1\,\&\,2, we have that $(x_j,r_j)\to (x,0)$ with $x\in\Gamma$ and $u_{x_j,r_j}\to \sigma\tau(x)$ in $L^1_\mathrm{loc}$. But
\[
\dfrac1{r_j^2}\int_{B_{r_j}(x_j)\cap\Om} |u(y)-\sigma\tau(x)|\dif y=\int_{B_1}|u_{x_j,r_j}(y)-\sigma\tau(x)| \dif y,
\]
and the right-hand side goes to $0$ by $L^1$ convergence. This concludes the proof.
\end{proof}

As a consequence, we obtain the existence of a $L^1$-trace of $u$ on $\partial\Om$:
\begin{corollary}\label{cor_boundary_trace}
Let $u$, $\Gamma$ and $\sigma=\sigma(u,\Gamma)$ be as in \cref{prop_unique_blow_ups}. Then, we have
\[
\lim_{r\dw 0}\dfrac1r \int_{\Gamma_r}|u(x)-\sigma\tau(x)| \dif x =0,
\]
where $\Gamma_r=\{x\in\R^2:\dist(x,\Gamma)<r\}$.
\end{corollary}

\begin{proof}
Let $r\in (0,\olr)$. We first take a maximal set of $N_r$ disjoint balls $B_r(x_i)$ such that for
every $i$, $x_i\in\Gamma$. By disjointness, one has $2N_r r\le \mathcal{H}^1(\Gamma)$, while by
maximality, we obtain $\Gamma\subset \bigcup_{i=1}^{N_r} B_{2r}(x_i)$. Hence,
\begin{equation*}
N_r\leq\frac{\mathcal{H}^1(\Gamma)}{2r}
\quad\text{and}\quad
\Gamma_r\subset\bigcup_{i=1}^{N_r}B_{3r}(x_i).
\end{equation*}
We thus have the upper bound
\[
I_r\coloneqq\frac{1}{r}\int_{\Gamma_r}|u(y)-\sigma(\Gamma)\tau(y)| \dif y
\leq\frac{1}{r}\sum_{i=1}^{N_r}\int_{B_{3r}(x_i)}|u(y)-\sigma(\Gamma)\tau(y)|\dif y.
\]

We then take a sequence $(r_n)_n\dw 0$ such that $I_{r_n}\to \limsup_{r\dw 0}I_r$ and for each $n$,
we choose $i_n\in \{1,\dotsc,N_{r_n}\}$ such that $\int_{B_{3r_n}(x_{i_n})}|u(y)-\sigma(\Gamma)\tau(y)|$ is maximal. Thus,
\begin{align*}
\limsup_{r\dw 0}I_r
&\leq\limsup_{n\to\infty}\frac{N_{r_n}}{r_n}
\int_{B_{3r_n}(x_{i_n})}|u(y)-\sigma(\Gamma)\tau(y)|\\
&\leq \limsup_{n\to\infty}\frac{\mathcal{H}^1(\Gamma)}{2r_n^2}
\int_{B_{3r_n}(x_{i_n})}|u(y)-\sigma(\Gamma)\tau(y)|\\
&= \limsup_{n\to\infty}\frac{\mathcal{H}^1(\Gamma)}{2} \int_{B_3(0)}|u_{x_{i_n},r_n} - \sigma(\Gamma)\tau_{x_{i_n},r_n}|.
\end{align*}
Now, up to extraction of a subsequence $x_{i_n}\to x\in\Gamma$ as $n\to\infty$. Moreover, by
\cref{prop_unique_blow_ups_res1}, $u_{x_{i_n},r_n}\to \sigma(\Gamma)\tau(x)$ in $L^1(B_3(0))$, and
$\tau_{x_{i_n},r_n}\to\tau(x)$ uniformly since $\tau$ is continuous. In particular, the last
integral goes to $0$ as $n\to\infty$, which concludes the proof.
\end{proof}

\section{Besov regularity}
\label{S5}
In this section, $u\e\in W^{1,2}_T(\Om,\R^2)$ is a family of mappings satisfying the energy bounds~\cref{nrj_bound_split_1,nrj_bound_split_2}.
Let us fix $\breve\chi\in \Co^\oo(\R_+)$ nondecreasing and such that $\breve\chi\equiv0$ on $[0,1/4]$ and $\breve\chi\equiv 1$ on $[1/2,+\oo)$. We set
\be
\label{def_veps}
v\e\coloneqq\breve\pi\circ u\e,\quad\text{ with }\breve\pi(z)\coloneqq \dfrac{\breve\chi(|z|)}{|z|}
z,~\forall z\in\R^2.
\ee
We still denote $v\e$ its extension $Ev\e$ to $\Om_{\olr}$.

The main goal of the section is to establish that $v\e$ has some Besov regularity
$B^s_{p,\oo,\Loc}$ with $s=1/(1+a)$, $p=2+a$ for $a>1$, valid down to space scales of
order $\eps^c$ for some $c>0$: see \cref{thm_reg_veps} and the remark below.
The proof uses compensated regularity properties coming from the interplay between the
constraint $|v\e|=1$ (outside a set of small measure) and the control of the entropy
productions $\Div[\Phi(v\e)]$ for $\Phi\in\ENT$. It makes a crucial use of the so-called
\emph{trigonometric entropies} $\Phi^n$ introduced in~\cite{GMPS23}.

Let us describe the mechanism, writing $D_h f\coloneq f(\cdot+h)-f(\cdot)$. For each odd
$n=2m+1$, the algebraic identity of~\cref{prop_Phin}~\cref{prop_Phin_iii} applies to the
wedge product
\[
D_h[\Phi^{n}(v\e)]\we D_h[\Phi^{-n}(v\e)],
\]
which is the essential part of
\[
D_h[A\Phi^{n}(v\e)]\we D_h[A\Phi^{-n}(v\e)].
\]
It expresses it as a difference of two consecutive terms of the form $|D_h(v\e^{2m})|^2/(2m)^2$,
that is, of the finite differences of the even powers $v_\eps^{2m}$ (the even
harmonics of $v_\eps$ in the Fourier sense, since $|v\e|=1$ outside a small set).
The (weighted) sum of the wedge products $D_h[A\Phi^{n}(v\e)]\we D_h[A\Phi^{-n}(v\e)]$ is then
estimated from both sides, each bound resting on a different property: the algebraic identity above
for the lower bound, and the control of the entropy productions for the upper bound.
\begin{itemize}
\item On the one hand, and this is where the whole family is needed, thanks to
\cref{prop_Phin}~\cref{prop_Phin_iii}, summing the wedge products over a dyadic block
$m\in\{2^k,\dots,2^{k+1}-1\}$ makes the sum telescopic: only the two extreme terms survive, and
their difference is a perfect fourth power (see \cref{hatQk_lb}), hence nonnegative.
It is moreover bounded from below by the contribution of the points where $|D_h v\e|$ is of order
$2^{-k}$. Summing the contributions over the relevant blocks yields, up to a controlled remainder,
a control from below by the quantity $\int |D_h v\e|^{2+a}\zeta^2$ with $a>1$.
\item On the other hand, since the entropy productions
$\Div[\Phi^{\pm n}(v\e)]$ are controlled, the wedge products have a div-curl structure:
writing $\Phi^{n}(v\e)$ as $\nb^\perp F$ up to a controlled remainder and integrating by
parts, we bound them from above by a quantity of order $|h|\|D_h v\e\zeta\|_{L^2}$ for a cut-off
function $\zeta$, with a constant depending polynomially on~$n$.
\end{itemize}

Combining the bounds from below and from above of the sum of these quantities yields the announced
control of $\int |D_h v\e|^{2+a}$ in terms of $|h|$.

The restriction to scales $|h|\gtrsim\eps^c$ comes from the two differences with the
setting of~\cite{GMPS23}: the entropy productions do not vanish here but are merely
controlled, and $v\e$ coincides with $u\e/|u\e|$ only on the set where $|u\e|\ge1/2$,
whose complement has measure of order $\eps^2\log(1/\eps)$ by~\cref{nrj_bound_split_1}.

The section is organized as follows. In \cref{S51}, as a preliminary, we establish basic properties
of $v\e$ and we recall the definition of the trigonometric entropies and some of their properties
from~\cite{GMPS23}. Then the main result \cref{thm_reg_veps} is stated and proved in \cref{S53}.

\subsection{First properties of \texorpdfstring{$v\e$}{v\_epsilon} and trigonometric entropies}
\label{S51}

We first show that $v\e$ is a good approximation of $u\e$.
\begin{lemma}\label{lem_GLveps}
We have by construction $v\e\in W^{1,2}_T(\Om,\R^2)$ with $|v\e|\le1$. Moreover, $v\e$ enjoys the following properties.
\begin{enumerate}[(i)]
\item \label{lem_GLveps_i}
For $0<r<\olr$, we have
\[
\GL\e(v\e;\Om_r)\le C(r) \log(1/\eps)
\]
\item \label{lem_GLveps_ii}
For $0<r<\olr$, we have
\[
\lt|\{x\in\Om_r:|v\e(x)|\ne1\}\rt|\le C(r)\eps^2\log(1/\eps).
\]

\item \label{lem_GLveps_iii}
There hold
\[
v\e- u\e\longto 0 \quad\text{in }{L^4\loc(\Om_{\olr})}\qquad\text{ and }\qquad
J{v\e}-J{u\e}\xrightarrow{\flt} 0\quad\text{in }[\Co^{0,1}_c(\Om_{\olr})]'.
\]
\item \label{lem_GLveps_iv}
Setting
\[
\breve\alpha(\xi)\coloneqq\dfrac{\breve\chi(|\xi|)}{|\xi|}
\qquad\text{ and }\qquad
\breve\Psi(\xi)=\dfrac{\breve\chi(|\xi|)-\breve\chi'(|\xi|)|\xi|}{2|\xi|^3}\xi,
\]
we have
\[
\Div (Av\e) =\breve\alpha(u\e)\Div (Au\e) + (A\breve\Psi(u\e))\cd\nb(1-|u\e|^2)\qquad\text{ in }\Om_{\olr}.
\]
Remark that $\breve\alpha,\breve\Psi\in \Co^\oo(\R^2)$ with

\[
|D^k\breve\alpha(\xi)|\le C(k)/(1+|\xi|)^{k+1}
\qquad\text{ and }\qquad|D^k\breve\Psi(\xi)|\le C(k)/(1+|\xi|)^{k+2}
\]
for all $k\ge0$ and $\xi\in\R^2$.

\end{enumerate}
\end{lemma}

\begin{proof}
We have $v\e\in W^{1,2}_T(\Om,\R^2)$ by construction. For~\cref{lem_GLveps_i}, we notice that
 $\breve\pi$ is globally Lipschitz in $\R^2$ so that, by \cref{def_veps}, $|\nb v\e|\le
\|\nabla\breve\pi\|_{L^\oo} |\nb u\e|$. Moreover, we obtain $|1-|v\e||\le 2 |1-|u\e||$ by considering separately the cases $|u\e|\leq 1/2$ and $|u\e|\ge 1/2$. Hence, \cref{lem_GLveps_i} follows from~\cref{nrj_bound_split_1} and \cref{lemma_WT_W}.

Now, we fix $0<r<\olr$ and we notice that, by the definition of $v\e$, we have $|v\e|\ne 1\Longrightarrow |u\e|\le 1/2$, hence
\[
|\{x\in\Om_r:|v\e(x)|\ne 1\}|
\le \frac{16}{9} \int_{\Om_r\cap\{|u\e|\le 1/2\}}(1-|u\e|^2)^2
\le \left(\frac{64}{9}\right)\eps^2\GL\e(u\e;\Om_r).
\]
The inequality of~\cref{lem_GLveps_ii} follows since $\GL\e(u\e;\Om_r)\le C(r)\log(1/\eps)$.

For~\cref{lem_GLveps_iii}, we observe that, in view of \cref{def_veps}, we have $\breve\pi (z)=z$ if
$z\in\Sp^1$, and we deduce that in $\Om_{\olr}$, it holds
\[
|v\e-u\e|=|(\breve\pi-\mathrm{Id})\circ u\e|\le \|D\breve\pi-\mathrm{Id}\|_{\oo}
\dist(u\e,\Sp^1) \le C \sqrt{\lt|1 - |u\e|^2\rt|}.
\]
It follows again from~\cref{nrj_bound_split_1} and \cref{lemma_WT_W} that for $0<r<\olr$,
\begin{align*}
\|v\e-u\e\|_{L^4(\Om_r)}
&\le \lt( 4C\eps^2\GL\e(u\e;\Om_r)\rt)^{1/4} \le C(r) \sqrt{\eps}\lt[\log(1/\eps)\rt]^{1/4} \st{\eps\dw0}\longto\ 0.
\end{align*}
We also have by Cauchy--Schwarz, using the previous inequality,
\begin{multline*}
\|v\e-u\e\|_{L^2(\Om_r)} \lt(\|\nb u\e\|_{L^2(\Om_r)} +\|\nb v\e\|_{L^2(\Om_r)}\rt)\\
 \le C \sqrt{\eps} |\Om_r|^{1/4}\lt(\GL\e(u\e;\Om_r)\rt)^{1/4} \lt[\lt(\GL\e(u\e;\Om_r)\rt)^{1/2} +\lt(\GL\e(v\e;\Om_r)\rt)^{1/2}\rt]\ \\
\le C(r) \sqrt{\eps}(\log(1/\eps))^{3/4}\ \st{\eps\dw0}\longto\ 0.
\end{multline*}
We deduce from~\cite[Lemma~2.1]{AP14} that $J{v\e}-J{u\e}$ converges to $0$ in $\lt[\Co^{0,1}_c(\Om_{\olr})\rt]'$ as $\eps\dw0$.

The identity of~\cref{lem_GLveps_iv} follows by direct computation and the bounds on the derivatives of $\breve\alpha$ and $\breve\Psi$ follow from their definitions.
\end{proof}

Let us now extend the space of entropies $\Phi_\lambda$ to complex valued functions $\lambda$.

 \begin{definition}
 Let $\lambda\in \Co^\oo(\T,\C)$, we define $\Phi_\lambda\in \Co^\oo(\Sp^1,\C^2)$ as in \cref{def_entrop2}. Namely,
\[
\Phi_\lambda\binom{\cos\te}{\sin\te} = \lambda(\te) \binom{\cos\te}{\sin\te} +\lambda'(\te) \binom{-\sin \te}{\ \cos\te}.
\]
We also extend $\Phi_\lambda$ as a mapping in $\Co^\oo_c(\R^2,\C^2)$ by setting
\[
\Phi_\lambda(\xi)=\chi_0(|\xi|)\Phi_\lambda(\xi/|\xi|)\qquad\text{for }\xi\in\R^2,
\]
where $\chi_0$ is the cut-off function of \cref{def_entrop}.
\end{definition}

We are ready to define the sequence of trigonometric entropies $\Phi^n$, $n\in\Z$.

 \begin{definition}[{\cite[Definition~1.7 and Lemma~4.3]{GMPS23}}]
 \label{def_Phi_n}
For $n\in\Z$, we set  $\Phi^n\coloneqq \Phi_{2 e_n}$,
 where $e_n$ is the trigonometric monomial $\te\in\R\mapsto e^{in\te}\in\C$. We call these functions
 \emph{trigonometric} entropies.
More explicitly, for $n\in \Z$ and $z\in\Sp^1\sub\C$ and $r\ge0$
\be\label{formula_Phin}
\Phi^n(r z)=\chi_0(r)\lt[(1-n) z^{n+1} \binom1{-i} + (1+n) z^{n-1} \binom1i\rt].
\ee
 \end{definition}

Finally, we recall the properties of the trigonometric entropies that are used in \cref{S53}.

\begin{proposition}[From {\cite[Properties 4.1 \& 4.3 and Lemma 4.4]{GMPS23}}]~
  \label{prop_Phin}
  \begin{enumerate}[(i)]
 \item   \label{prop_Phin_i}
  For $n\in\Z$, we have $\Phi^{-n}=\ol{\Phi^n}$.

\item\label{prop_Phin_ii}
With the notation of \cref{lem_entrop}, denoting $\Psi^n\coloneqq\Psi_{2 e_n}$ and $\alpha^n\coloneqq\alpha_{2e_n}$ for $n\in\Z\sm\{0\}$, we have for $k\ge0$,
\begin{align}
\label{normPhin}
\|D^k\Phi^n\|_\oo \le C(k) |n|^{k+1},\\
\label{normPsin}
\|D^k \Psi^n\|_\oo \le C(k) |n|^{k+2},\\
\label{normalphan}
\|D^k \alpha^n\|_\oo \le C(k) |n|^{k+2}.
\end{align}

\item \label{prop_Phin_iii}
Let $n\in \Z$ and $z,w\in\Sp^1$. It holds,
 \begin{multline}
\label{Phinwedge_3}
\frac{1}{(n-1)^2(n+1)^2}[ \Phi^{n}(z)-\Phi^{n}(w)]\we [ \Phi^{-n}(z)-\Phi^{-n}(w)]\\
=2i\lt(
\frac{\lt|w^{n+1}-z^{n+1}\rt|^2}{(n+1)^2}-\frac{\lt|w^{n-1}-z^{n-1}\rt|^2}{(n-1)^2}\rt).  \end{multline} \end{enumerate}
 \end{proposition}

 \begin{proof}
Point~\cref{prop_Phin_i} and estimate~\cref{normPhin} directly follow from the
formula~\cref{formula_Phin}. Estimates~\cref{normPsin,normalphan} follow from the identities~\cref{lem_entrop_Psi,lem_entrop_alpha} applied with $\lambda=2e_n$. Finally, the identity~\cref{Phinwedge_3} is obtained from~\cref{formula_Phin} by standard algebraic manipulations. We refer to~\cite{GMPS23} for the details.
\end{proof}

\subsection{Besov regularity of \texorpdfstring{$v\e$}{v\_epsilon} down to scales of order
\texorpdfstring{$\eps^c$}{epsilon to the power c}}
\label{S53}

We know that for a fixed $\eps>0$, we have $v\e\in W^{1,2}(\Om_{\olr/2},\R^2)$. However this
regularity is not uniform in $\eps$. We show that $v\e$ satisfies a Besov-type
$B_{p,\oo,\Loc}^s$ regularity estimate \emph{uniformly with respect to $\eps$}, valid down to scales
of order $\eps^c$ for some (explicit) $c>0$.
\begin{theorem}\label{thm_reg_veps}
Let $a>1$,  $\zeta\in \Co_c^{1,1}(\Om_{\olr/2},\R_+)$ and $h\in \R^2$ with $|h|\le \olr/4$. Denoting
$D_h f(x)\coloneqq f(x+h)-f(x)$, there holds
\begin{equation}
 \label{estimBesov_veps}
\lt(\int_{\Om_{\olr/2}} |D_h  v\e|^{2+a} \zeta^2\,\rt)^{\frac1{2+a}}
\le
C(a,\zeta)\left(\abs{h}^{\frac1{1+a}}+ \eps^{\alpha}\right),
\end{equation}
where $\alpha=\dfrac1{4(2+a)}$.
\end{theorem}

\begin{remark}
Let $\om\sub\R^2$ be an open domain. Let $0<s<1\le p$. A function $f\in L^1\loc(\om)$ belongs to the Besov space $B_{p,\oo,\Loc}^s(\om)$ if for every $\zeta\in \Co^1_c(\om)$ there exists $C(\zeta)\ge0$ such that for every $h\in\R^2$ with $|h|\le \dist(\supp\zeta,\R^2\sm\om)/2$, it holds
\[
\lt(\int_{\om} |D_h  f|^p \zeta^2\,\rt)^{\frac1p}
\le C(\zeta) |h|^s.
\]
By~\cref{estimBesov_veps}, this estimate is valid with $f=v\e$ and $\om=\Om_{\olr/2}$, $p=2+a$ and $s=1/(1+a)$ for
\[
|h|\gtrsim \eps^{\alpha(1+a)}=\eps^{\frac{1+a}{4(2+a)}}\eqqcolon h_0(\eps).
\]
In this sense, we can say that $v\e$ has Besov regularity $B_{p,\oo,\Loc}^s(\Om_{\olr/2})$ down to
scale $h_0(\eps)$ uniformly with respect to $\eps$. To cover the small scales, in \cref{S6.1} we
regularize $v\e$ by convolution to obtain another approximation of $u\e$ with true
$B_{p,\oo,\Loc}^s(\Om_{\olr/4})$ regularity (at all scales).
\end{remark}

Passing to the limit $\eps\dw0$ in the estimate of the theorem, we obtain the following.
\begin{corollary}
Let $u\in L^1(\Om,\Sp^1)$ be a limit obtained by \cref{thm_strong_compactness_Omovr}. We have $u\in B_{2+a,\oo,\Loc}^{1/(1+a)}(\Om_{\olr/2})$ for every $a>1$.
\end{corollary}
Notice that since we cannot choose $a=1$ the regularity obtained by this method is slightly weaker than the $B_{3,\oo,\Loc}^{1/2}$-regularity stated in \cref{coro_uBesov}.

\subsection{Proof of \texorpdfstring{\cref{thm_reg_veps}}{Theorem}}

\subsubsection{Definition of relevant quantities}

Let us fix $\eps\in(0,1/2]$ and $h\in\R^2$ with $|h|\le\olr/4$.
We define the good and bad sets as
\[
\G \coloneqq
\{x\in \Om_{\olr/2} : |v\e(x)|=|v\e(x+h)|=1\}
\quad\text{and}\quad
\B\coloneqq\Om_{\olr/2}\setminus\G.
\]
By \cref{lem_GLveps}~\cref{lem_GLveps_ii}, it holds
\be\label{bound_badset}
|\B| \le C\eps^2\log(1/\eps)
\le C \eps.
\ee
For every $x\in\G$, there exists a unique $\delta_h(x)\in(-1,1]$ such that
\[
v\e(x+h)=e^{i\pi\delta_h(x)}v\e(x).
\]
Now, let us recall the notation
\[
D_h f(x)\coloneqq f(x+h)-f(x),
\]
and for every $n\ge 2$ and every $x\in\Om_{\olr/2}$, let us define
\[
q_n(x) \coloneqq\dfrac{i}{8(n-1)^2(n+1)^2} \left[D_h[A\Phi^n(v\e)](x)\we
D_h[A\Phi^{-n}(v\e)](x)\right],
\]
where the $\Phi^n$ are the trigonometric entropies of \cref{def_Phi_n}.
Recall from the introduction of the section that the whole
argument relies on this quantity: the algebraic identity of~\cref{prop_Phin}~\cref{prop_Phin_iii}
makes the sums over dyadic blocks telescopic and nonnegative, yielding a lower bound on the weighted
sums of these quantities, while the control of the entropy productions $\Div[A\Phi^{\pm n}(v\e)]$
provides a div-curl structure, yielding an upper bound.\\
As in the proof of \cite[Proposition~6.1]{GMPS23} we consider for $k\ge1$ the sum over a dyadic block
\be\label{def_Q_k}
Q_{k}(x)\coloneqq \sum_{m=2^{k-1}}^{2^k-1} q_{2m+1}(x).\\
\ee
We also set for $k=0$,
\[
Q_{0}(x)\coloneqq \dfrac98 q_{2}(x).
\]
Let $\zeta\in \Co^{1,1}_c(\Om_{\olr/2},\R_+)$ and $a>1$. We set, for $k\ge0$,
\[
\mc{Q}_{k} \coloneqq \int_{\Om_{\olr/2}} Q_{k}(x)\zeta^2(x)\dif x,
\]
and the weighted sum
\begin{equation}\label{defQ}
\mc{Q}\coloneqq\sum_{k\geq 0} 2^{-ka} \mc{Q}_{k}.
\end{equation}
This last quantity is the one we estimate from below and then from above to deduce the desired
estimate \cref{estimBesov_veps}.
In the rest of the section, we use $\les$ for inequalities up to a factor $C\ge0$ possibly depending on $a$, $\zeta$, $C_0$ and $\Om$.

\subsubsection{Estimate from below}

This section is dedicated to the proof of the lower bound stated in the following proposition.

\begin{proposition}\label{prop_frombelow}
We have the estimate
\[
 \int_{\Om_{\olr/2}} |D_hv\e|^{2+a}\zeta^2\, \les \mc{Q} + |h|^2+ |h| \lt(\int_{\Om_{\olr/2}}
 |D_hv\e|^2\zeta^2\,\rt)^{\frac12} +\eps.
 \]
\end{proposition}

We first replace the integral over $\Om_{\olr/2}$ on the left-hand side by an integral over
the good set $\G$ where $|v\e|=1$, and the increment $D_hv\e$ can be expressed through the angle
$\delta_h$.  The contribution of the bad set is a remainder of order $\eps$.

\begin{lemma}\label{lem_Dhv_in_B}
There holds
\[
\int_{\Om_{\olr/2}} |D_hv\e|^{2+a}\zeta^2\,\les \int_{\G} |\delta_h|^{2+a}\zeta^2\, +\eps
\]
\end{lemma}
\begin{proof}
For  $x\in\G$ we have
\[
|D_hv\e(x)|=\lt|e^{i\pi\delta_h(x)}-1\rt|\le\pi|\delta_h(x)|,
\]
so
\[
\int_{\G} |D_hv\e|^{2+a}\zeta^2\,\le\pi^{2+a} \int_{\G} |\delta_h|^{2+a}\zeta^2\,.
\]
For $x\in\B$, we use $|D_hv\e|(x)\le2$ and we deduce from~\cref{bound_badset} that
\[
\int_{\B} |D_hv\e|^{2+a}\zeta^2\,\les \eps,
\]
which proves the lemma.
\end{proof}
We show that we can also reduce the study of the right-hand side to the good set $\G$.
\begin{lemma}\label{lem_Q_in_B}
Setting
\[
\widetilde{\mc{Q}}\coloneqq\sum_{k\geq 0} 2^{-ka}  \int_{\G} Q_{k}(x)\zeta^2(x)\dif x
\]
we have $\widetilde{\mc{Q}}\les  \mc{Q} + \eps$.
\end{lemma}
\begin{proof}
We write for $x\in\Om_{\olr/2}$ and $n\ge2$,
\begin{align*}
|q_n(x)|
&=\dfrac{1}{8(n-1)^2(n+1)^2} \lt|\left[D_h[A\Phi^n(v\e)](x)\we
D_h[A\Phi^{-n}(v\e)](x)\right]\rt|\\
&\le \dfrac{1}{2(n-1)^2(n+1)^2} \|A\|_{L^\oo(\Om_{3\olr/4})}^{2}\|\Phi^n\|_\oo^{2}.
\end{align*}
Since $\|A\|_{L^\oo(\Om_{3\olr/4})}\le C$ and $\|\Phi^n\|_\oo\les n$ by~\cref{normPhin}, we deduce
\[
|q_n(x)| \les \dfrac1{n^2}.
\]
Recalling the definition~\cref{def_Q_k} of $Q_k(x)$, it follows that for $k\ge0$
\[
|Q_k(x)|\les 2^{-k}.
\]
Multiplying by $2^{-ka}\zeta^2$, summing over $k\ge0$ and integrating on $\mc{B}$, we get
\begin{align*}
\lt|\mc{Q} - \widetilde{\mc{Q}}\rt| = \int_\B\lt|\sum_{k\ge0}2^{-ka} Q_k(x) \rt|\zeta^2(x)\dif x\les |\B|\les\eps.
\end{align*}
This proves the lemma.
\end{proof}

We point out that in order to establish \cref{prop_frombelow} it is sufficient to prove the
following, in view of the two previous lemmas.

\begin{lemma}\label{lem_frombelow}
For $x\in\G$, it holds
\[
|\delta_h|^{2+a}(x) \les \sum_{k\geq 0} 2^{-ka} Q_k(x) + |h|^2 + |h||\delta_h|(x).
\]
\end{lemma}
\begin{proof}[Proof of \cref{prop_frombelow}] Multiplying the estimate of \cref{lem_frombelow} by $\zeta^2(x)$ and integrating over $\G$ we get
\begin{align*}
\int_{\G} |\delta_h|^{2+a}(x)\zeta^2(x)\dif x
& \les  \widetilde{\mc{Q}} +|h|^2+ |h| \int_{\G} |\delta_h(x)|\zeta^2(x)\dif x\\
&\les \widetilde{\mc{Q}} +|h|^2+ |h| \lt(\int_{\Om_{\olr/2}} |D_hv\e(x)|^2\zeta^2(x)\dif
x\rt)^{\frac12},
\end{align*}
where we used $|\delta_h|(x)\le (2/\pi)|D_hv\e|(x)$ and the Cauchy--Schwarz inequality. The
proposition then follows from \cref{lem_Dhv_in_B,lem_Q_in_B}.
\end{proof}

\begin{proof}[Proof of \cref{lem_frombelow}]

Let $n\ge2$, using the identity
\[
D_h[A\Phi^{\pm n}(v_\eps)](x)
= D_h A(x) \Phi^{\pm n}(v_\eps(x+h)) + A(x) D_h[ \Phi^{\pm n}(v_\eps)](x)
\]
we split $q_n(x)$ into
\[
q_n(x) = \hat{q}_n(x) + r_n(x)+r_{-n}(x)+s_n(x),
\]
where:
\begin{align*}
\hat{q}_n(x)& \coloneqq \dfrac{i}{8(n-1)^2(n+1)^2} \left[\big(A(x)D_h[\Phi^n(v\e)](x)\big)\we
\big(A(x)D_h[\Phi^{-n}(v\e)](x)\big)\right]\\
&=\dfrac{i\Det A(x)}{8(n-1)^2(n+1)^2} \left[D_h[\Phi^n(v\e)](x)\we D_h[\Phi^{-n}(v\e)](x)\right],
\end{align*}
for $\sigma=\pm1$,
\[
r_{\sigma n}(x)
\coloneqq \dfrac{\sigma i}{8(n-1)^2(n+1)^2}
\left[\big(D_h A(x)\Phi^{\sigma n}(v\e(x+h))\big)\we
\big(A(x)D_h[\Phi^{-\sigma n}(v\e)](x)\big)\right]
\]
and
\[
s_n(x)
\coloneqq \dfrac{i}{8(n-1)^2(n+1)^2}
\left[\big(D_h A(x)\Phi^{n}(v\e(x+h))\big)\we
\big(D_h A(x)\Phi^{-n}(v\e(x+h))\big)\right].
\]
We also set for $k\ge1$,
\[
\widehat{Q}_{k}(x)\coloneqq \sum_{m=2^{k-1}}^{2^k-1} \hat{q}_{2m+1}(x),
\]
and
\[
\widehat{Q}_0(x)\coloneqq \frac{9}{8}\hat{q}_2(x).
\]
Recall that $\norm{A}_{\Co^{0,1}(\Om_{3\olr/4})}\le C$ by \cref{lem_DivAu}. With
\cref{prop_Phin}~\cref{prop_Phin_ii}, we deduce that for $n\ne\pm1$,
\[
\abs{r_{\pm n}(x)} \les  \frac{\abs{h}\abs{\delta_h(x)}}{n}
\qquad\text{and}\qquad
\abs{s_{n}(x)} \les \frac{\abs{h}^2}{n^2}.
\]
Thus, we have
\[
\abs{\hat{q}_n(x) - q_n(x)} \les \frac{\abs{h}^2}{n^2}
+\frac{\abs{h}\abs{\delta_h(x)}}{n}.
\]
It follows that for $k\ge0$ and $x\in\Om_{\olr/2}$
\[
\abs{\widehat{Q}_k(x)-{Q}_k(x)}\les \dfrac{|h|^2}{2^k} + |h||\delta_h(x)|.
\]
Multiplying by $2^{-ka}$ and summing over $k\ge0$, we deduce
\be\label{hatmcQ-mcQ}
\lt|\sum_{k\ge0}2^{-ka}\lt(\widehat{Q}_k(x)- Q_k(x)\rt)\rt|\les |h|^2 + |h||\delta_h(x)|.
\ee\medskip
We need a bound from below of the following quantity for $x\in\G$
\[
\sum_{k\ge0}2^{-ka}\widehat{Q}_k(x).
\]
Using the identity~\cref{Phinwedge_3} of \cref{prop_Phin}, we have for $x\in\G$,
\begin{align*}
\nonumber
\hat{q}_n(x)
&= \dfrac{\Det A(x)}4\left[\frac{\abs{v\e(x+h)^{n-1}-v\e(x)^{n-1}}^2}{(n-1)^2}
-\frac{\abs{v\e(x+h)^{n+1}-v\e(x)^{n+1}}^2}{(n+1)^2}\right]\\
\nonumber
&= \dfrac{\Det A(x)}4\left[\frac{\abs{e^{i\pi(n-1)\delta_h(x)}-1}^2}{(n-1)^2}
-\frac{\abs{e^{i\pi(n+1)\delta_h(x)}-1}^2}{(n+1)^2}\right].
\end{align*}
In virtue of the identity $|e^{i\alpha}-1|^2=4\sin^2(\alpha/2)$, this yields
\begin{equation}
\label{hatqn_id}
\hat{q}_n(x)=\Det A(x)\left[\frac{\sin^2((\pi/2)(n-1)\delta_h(x))}{(n-1)^2}
-\frac{\sin^2((\pi/2)(n+1)\delta_h(x))}{(n+1)^2}\right].
\end{equation}
We first consider the case $k=0$ and estimate $\widehat{Q}_0(x)=(9/8)\hat{q}_2(x)$ from below. We have, denoting $\theta=(\pi/2)\delta_h(x)$,
\begin{align}
\nonumber
\widehat{Q}_0(x)
&=\dfrac 98 \Det A(x)\lt(\sin^2(\theta) -\frac 19 \sin^2(3\theta)\rt)\\
\nonumber
&=\dfrac{\Det A(x)}8\lt(9\sin^2(\theta) - \lt[\sin(\theta)(3-4\sin^2(\theta))\rt]^2\rt)\\
\nonumber
&=\Det A(x)\sin^4(\theta) \lt(3-2\sin^2(\theta)\rt)\\
\label{hatQ0_lb}
&\ge\dfrac13\sin^4(\theta)= \dfrac13\sin^4((\pi/2)\delta_h(x)),
\end{align}
where in the last line we used the fact that for $x\in \Om_{\olr/2}$, we have
\[
\Det A(x)=\frac{1+\kappa h}{1-\kappa h}(x)
\geq \frac{1-1/2}{1+1/2} = 1/3,
\]
since $|\kappa h|\le \frac 12$ by \cref{bound_ovr} and $x\mapsto \frac{1+x}{1-x}$ is increasing on $(-\infty,1)$.

Let us now treat the case $k\ge1$. We apply~\cref{hatqn_id} with $n=2m+1$ and sum over $m\in\{2^{k-1},\dotsc,2^k-1\}$ to get the telescoping sum
\begin{align*}
\widehat{Q}_{k}(x)
& =\dfrac{\Det A(x)}4 \sum_{m=2^{k-1}}^{2^k-1}
\left[\frac{\sin^2(\pi m\delta_h(x))}{m^2}
-\frac{\sin^2(\pi (m+1)\delta_h(x))}{(m+1)^2}\right]\\
& =\dfrac{\Det A(x)}4
\left(\frac{\sin^2(\pi 2^{k-1}\delta_h(x))}{2^{2(k-1)}}
-\frac{\sin^2(\pi2^k \delta_h(x))}{2^{2k}}\right).
\end{align*}
Denoting $\theta=2^{k-1}\pi\delta_{h}(x)$, we have for $x\in\G$,
\begin{align}
\nonumber
\widehat{Q}_{k}(x)
&=\dfrac{\Det A(x)}{4\cd 2^{2k}}\lt(4\sin^2(\theta)-\sin^2(2\theta)\rt)\\
\label{hatQk_lb}
&=\dfrac{\Det A(x)}{2^{2k}} \sin^4(\theta)
\ge\frac{1}{3}\frac{\sin^4(2^k(\pi/2)\delta_{h}(x))}{2^{2k}}.
\end{align}
Notice that from~\cref{hatQ0_lb,hatQk_lb}, we have
\be\label{hatQk>=0}
\widehat{Q}_k(x)\ge0\qquad\text{for }x\in\G\text{ and }k\ge0.
\ee
Now, for every $k\geq 0$, we set
\[
\omega_k \coloneqq \left\{ x \in \G : 2^{-(k+1)} < \abs{\delta_h(x)} \leq 2^{-k}\right\}.
\]
The family $\{\om_k\}_{k\ge0}$ forms a partition of $\G$. Let $x\in\G$ and let $k_x\ge0$ such that $x\in\om_{k_x}$. Using the fact that $\abs{\sin\theta}\geq (2/\pi)\abs{\theta}$ for $\abs{\theta}\leq\pi/2$, we deduce from~\cref{hatQ0_lb} if $k_x=0$ and from~\cref{hatQk_lb} if $k_x\ge1$, that
\[
\widehat{Q}_{k_x}(x)
\ge \dfrac 13 \dfrac{(2^{k_x}|\delta_h(x)|)^4}{2^{2k_x}}
= \dfrac{2^{2k_x}}3\abs{\delta_h(x)}^4.
\]
Using that $2^{-k_x a}\ge |\delta_h|^a$ and $2^{k_x}\ge (2|\delta_h(x)|)^{-1}$ in $\om_{k_x}$, we get,
\[
2^{-k_xa}\widehat{Q}_{k_x}(x)
\ge \frac 13 \, 2^{-k_xa}\, 2^{2k_x}\, |\delta_h(x)|^4
\ge \dfrac{\abs{\delta_h(x)}^{2+a}}{12}.
\]
Taking into account~\cref{hatQk>=0}, we conclude that,
\[
\sum_{k\ge0}2^{-ka}\widehat{Q}_k(x)\ge \dfrac{\abs{\delta_h(x)}^{2+a}}{12}\qquad\text{for every }x\in\G.
\]
With~\cref{hatmcQ-mcQ}, this proves the lemma.
\end{proof}

\subsubsection{Estimate from above}

This section is devoted to the proof of the upper bound stated in the following proposition.

\begin{proposition}\label{prop_fromabove}
We have the estimate
\[
\mc{Q} \les |h|^2 + |h| \lt(\int_{\Om_{\olr/2}}|D_hv\e|^2 \zeta^2\,\rt)^{\frac12} + \eps^{1/4},
 \]
where we recall that $\mc{Q}$ is defined in \cref{defQ}.
\end{proposition}

We split the proof of the proposition into three substeps.\\[4pt]
\textit{Step 1. Div-curl estimate.}\\[5pt]
By definition, we have for $n\ge2$,
\be
\label{step_divcurl_1}
\int_{\Om_{\olr/2}} q_n \zeta^2\,
= \frac{i}{8(n-1)^2(n+1)^2}\int_{\Om_{\olr/2}} \left(\zeta D_h[A\Phi^{n}(v\e)]\right)\we
\left(\zeta D_h[A\Phi^{-n}(v\e)]\right).
\ee
To estimate the integral in the right-hand side we use the following well-known result.
\begin{lemma}\label{lem:divcurl}
Let  $A,B\in L^2(\mathbb{R}^2,\R^2)$. It holds
\[
\int A\we B\,\le\norm*{\Div A}_{\dot H^{-1}}\norm{B}_{L^2}+\norm{A}_{L^2}\norm*{\Div B}_{\dot H^{-1}},
\]
where the $\dot H^{-1}$-seminorm of a distribution $T$ on $\R^2$ is defined as
\[
\norm*{T}_{\dot H^{-1}}\coloneqq \sup\lt\{\lt<T,\vhi\rt> : \vhi\in\Co^\oo_c(\R^2),\ \|\nb \vhi\|_{L^2}\le1\rt\}.
\]
\end{lemma}

For the sake of completeness, we recall the short proof of this estimate.
\begin{proof}
We set $f=(-\Delta)^{-1}\Div B\in H^1(\R^2)$ and write the Helmholtz decomposition $B=\nb f
+\nb^\perp g$, with $g\in H^1(\R^2)$. We have
\[
\|\nb f\|_{L^2}=\norm*{\Div B}_{\dot H^{-1}}\qquad\text{and}\qquad\|\nb f\|_{L^2}^2+\|\nb
g\|_{L^2}^2=\|B\|_{L^2}^2.
\]
We compute
\begin{multline*}
\int A\wedge B\, = \int A^\perp\cd B\,
=\int A^\perp\cd\nb f\,+\int A\cd\nb g\,=\int A^\perp\cd\nb f\,-\int  g\Div A\,\\
\le\|A\|_{L^2}\|\nb f\|_{L^2}+\|\nb g\|_{L^2}\norm*{\Div A}_{\dot H^{-1}},
\end{multline*}
which yields the claim.
\end{proof}
Applying the lemma to the right-hand side of~\cref{step_divcurl_1}, we get for $n\ge2$,
\be
\label{besov:eq1}
\int_{\Om_{\olr/2}} q_n\zeta^2
\les n^{-4}\sum_{\sigma\in\{-1,1\}} \norm*{\Div(\zeta D_h[A\Phi^{\sigma n}(v\e)])}_{\dot H^{-1}}
\lt\|\zeta D_h[A\Phi^{-\sigma n}(v\e)]\rt\|_{L^2}.
\ee
We first consider the last factor.  Using the identity
\[
D_h[A\Phi^{-\sigma n}(v\e)](x) = A(x+h) D_h[\Phi^{-\sigma n}(v\e)](x) + D_hA(x)\Phi^{-\sigma n}(v\e(x)),
\]
the facts that $\zeta$ is supported in $\Om_{\olr/2}$ and that we only consider values of $h$
with $|h|\le \frac{\olr}{4}$, we deduce
\begin{align*}
\abs{\zeta D_h[A\Phi^{-\sigma n}(v\e)]}
&\le
\zeta \|A\|_{L^\oo(\Om_{3\olr/4})}\min\lt(2\|\Phi^{-\sigma n}\|_\oo, \|D\Phi^{-\sigma n}\|_\oo|D_hv\e|\rt)
\\
&\qquad\qquad
+\zeta \lt\|\Phi^{-\sigma n}(v\e)\rt\|_{\oo}\|DA\|_{L^\oo(\Om_{3\olr/4})} |h|
\\
&\les \min(n,n^2 |D_hv\e|) \zeta + n|h| \zeta.
\end{align*}
where we used $\norm{A}_{\Co^{0,1}(\Om_{3\olr/4})}\les 1$ and the estimates~\cref{normPhin} of \cref{prop_Phin}. Taking the $L^2$-norm, we obtain
\begin{equation}\label{besov:estimDhAPhi}
\|\zeta D_h[A\Phi^{-\sigma n}(v\e)]\|_{L^2}
\les n|h|+ n \lt\|\min(1,n |D_hv\e|)\zeta\rt\|_{L^2}.
\end{equation}
Next, we estimate the first factor in the right-hand side of~\cref{besov:eq1}.\medskip

\noindent
\textit{Step 2. Estimate of $\norm*{\Div(\zeta D_h[A\Phi^{\sigma n}(v\e)])}_{\dot H^{-1}}$.}\\[5pt]
This is the purpose of the following lemma.

\begin{lemma}\label{lem_bound_H-1}
For $n\ge2$ and $\sigma=\pm1$ it holds
\[
\norm*{\Div(\zeta D_h[A\Phi^{\sigma n}(v\e)])}_{\dot H^{-1}}\les n^2|h|+n^3\eps^{1/4}.
\]
\end{lemma}
\begin{proof}
Let us denote
\[
T\coloneqq\Div F,\quad\text{ with }\quad F=\zeta D_h[A\Phi^{\sigma n}(v\e)].
\]
First, we remark that since $T$ is a divergence and $F$ is compactly supported in $\Om_{\olr/2}$, we
have in fact
\begin{equation}\label{bound_equivH-1}
\norm{T}_{\dot H^{-1}(\R^2)} \lesssim \norm{T}_{H^{-1}(B_R)},
\end{equation}
where $R$ is a fixed radius such that $\ol{\Om_{\olr}}\sub B_R$ and $H^{-1}(B_R)$ is the
topological dual of $H^1_0(B_R)$, endowed with the norm
\[
\norm{T}_{H^{-1}(B_R)}
\coloneqq \sup\lt\{\langle T,\vhi\rangle : \vhi\in \Co^\oo_c(B_R),\ \|\nb \vhi\|_{L^2}\le1\rt\}.
\]
In the definition above we use the $H^1$-seminorm for test functions thanks to the Poincaré inequality.
To show \cref{bound_equivH-1}, let $\eta \in \Co^\oo_c(B_R;[0,1])$ be a fixed cut-off function such
that $\eta\equiv 1$ in $\Om_{\olr/2}$, and for any test function $\vhi\in \Co^\oo_c(\R^2)$ such that
$\norm{\nabla\varphi}_{L^2}\leq 1$, let us define
\[
\widetilde\vhi \coloneqq \eta(\vhi-(\vhi)_{B_R}),
\quad\text{ where } \quad
(\vhi)_{B_R} \coloneqq \frac{1}{|B_R|}\int_{B_R} \vhi.
\]
Then since $T$ is a divergence and $\nabla\eta\equiv 0$ on $\supp F$, we have
\begin{equation}\label{bound_H-1_eq0}
\langle T, \vhi\rangle
= -\langle F, \nabla [\vhi-(\vhi)_{B_R}]\rangle
= -\langle F, \nabla \widetilde\vhi\rangle
= \langle T, \widetilde\vhi\rangle.
\end{equation}
In addition, by the Poincaré--Wirtinger inequality in $B_R$, we find
\[
\norm{\nabla\widetilde\vhi}_{L^2}
\leq \norm{\eta}_{L^\oo}\norm{\nabla\vhi}_{L^2}+\norm{\nabla \eta}_{L^\oo}
\norm{\vhi-(\vhi)_{B_R}}_{L^2(B_R)}
\leq C(\eta,R).
\]
Since $\widetilde\vhi$ is compactly supported in $B_R$, $C(\eta,R)^{-1}\widetilde\vhi$ is an
admissible test function for the $H^{-1}(B_R)$ norm, so that from \cref{bound_H-1_eq0} we
deduce
\[
|\langle T, \vhi\rangle|
\leq C(\eta,R) \norm{T}_{\dot H^{-1}(B_R)}.
\]
Taking the supremum over $\vhi$, and using that $R$ and $\eta$ depend only on $\Om$ we obtain
\cref{bound_equivH-1}.

To prove the result, we may thus estimate $\norm{T}_{H^{-1}(B_R)}$.
Let us fix a test function $\vhi\in\Co^\oo_c(B_R)$ with $\|\nabla\vhi\|_{L^2}\leq 1$. Since $\vhi$
is compactly supported in $B_R$, by the Poincaré inequality, $\vhi$ actually satisfies
\begin{equation}\label{bound_H-1_H1vhi}
\|\vhi\|_{H^1} \lesssim 1.
\end{equation}

Using continuous and discrete integration by parts, we compute
\begin{align}
\nonumber
\lt<T,\vhi\rt>
&= \int \zeta\varphi\Div D_h[A\Phi^{\sigma n}(v\e)]
+\int D_h[A\Phi^{\sigma n}(v\e)]\cdot (\nabla\zeta)\varphi\\
\label{|div|H-1_1}
&=\int \Div (A\Phi^{\sigma n}(v\e))D_{-h}[\zeta\varphi]
+\int A\Phi^{\sigma n}(v\e)\cdot D_{-h}[\varphi\nabla\zeta].
\end{align}
We first estimate the last term. Since $\supp\zeta\sub \Om_{\olr/2}$ and $|h|\le\olr/4$,
$D_{-h}[\vhi\nabla\zeta]$ is compactly supported in $\Om_{3\olr/4}$, thus, using the Cauchy--Schwarz
inequality and \cref{bound_H-1_H1vhi} we estimate
\begin{multline}\label{|div|H-1_2}
\int A\Phi^{\sigma n}(v\e)D_{-h}[\varphi\nabla\zeta]
\le \|A\|_{L^\oo(\Om_{3\olr/4})} \|\Phi^{\sigma n}\|_\oo \int |D_{-h}[\varphi\nabla\zeta]|\\
\les n |h|\lt\| D[\varphi\nabla\zeta]\rt\|_{L^1}
\les n|h| \|\zeta\|_{\Co^{1,1}} \norm{\vhi}_{H^1}
\les n|h|.
\end{multline}
In the above, and as in the rest of this proof, we also use implicitly that $A\in
\Co^{0,1}\loc(\Om_{\olr})$ by~\cref{lem_DivAu}.
Let us now estimate the first term in the right-hand side of~\cref{|div|H-1_1}, that is,
\[
\int \Div (A\Phi^{\sigma n}(v\e))D_{-h}[\zeta\varphi]\,.
\]
By \cref{lem_identity_divM} we have
\begin{multline*}
\Div(A\Phi^{\sigma n}(v\e))\\
=[A\Psi^{\sigma n}(v\e)]\cd\nb(1-|v\e|^2) +\alpha^{\sigma n}(v\e) \Div(Av\e) +
\Tr\lt(D A\lt[\Phi^{\sigma n}(v\e)-\alpha^{\sigma n}(v\e) v\e\rt]\rt).
\end{multline*}
Using the identity of \cref{lem_GLveps}~\cref{lem_GLveps_iv} to express $\Div(Av\e)$, we obtain,
after reordering the terms,
\begin{align*}
\Div(A\Phi^{\sigma n}(v\e))
&= \alpha^{\sigma n}(v\e) [A\breve\Psi(u\e)]\cd\nb(1-|u\e|^2)
+[A\Psi^{\sigma n}(v\e)]\cd\nb(1-|v\e|^2) \\
&\quad+ \alpha^{\sigma n}(v\e) \breve\alpha(u\e)\Div (Au\e)+
\Tr\lt(D A\lt[\Phi^{\sigma n}(v\e)-\alpha^{\sigma n}(v\e) v\e\rt]\rt)\\
&\eqqcolon f_1 + f_2 + f_3 + f_4.
\end{align*}
We estimate successively
\[
I_j\coloneqq\int f_j D_{-h}[\zeta\varphi]\,
\]
for $j=1,2,3,4$.\medskip

\noindent
\textit{Estimate of $I_1$.}  We write
\begin{multline*}
\alpha^{\sigma n}(v\e) [A\breve\Psi(u\e)]\cd\nb(1-|u\e|^2)\\
 =\Div\lt((1-|u\e|^2) \alpha^{\sigma n}(v\e) [A\breve\Psi(u\e)]\rt)
- (1-|u\e|^2)\Div\lt(\alpha^{\sigma n}(v\e) [A\breve\Psi(u\e)]\rt),
\end{multline*}
and integrating by parts, we see that
\begin{multline}
\label{def_I11_I12}
I_1  =-\int (1-|u\e|^2) \alpha^{\sigma n}(v\e) [A\breve\Psi(u\e)] \cd\nb D_{-h}[\zeta\varphi]\,\\
- \int(1-|u\e|^2)\Div\lt(\alpha^{\sigma n}(v\e) [A\breve\Psi(u\e)]\rt)D_{-h}[\zeta\varphi]\,
\eqqcolon I_{1,1}+I_{1,2}.
\end{multline}
For the first term, we estimate
\[
\| \alpha^{\sigma n}(v\e) [A\breve\Psi(u\e)] \|_{L^\oo(\Om_{3\olr/4})}\les \|A\|_{L^\oo(\Om_{3\olr/4})} \|\breve\Psi\|_\oo\|\alpha^{\sigma n}\|_\oo\les n^2
\]
by~\cref{normalphan} and, using~\cref{bound_H-1_H1vhi},
\[
\lt\|\nb D_{-h}[\zeta\varphi]\rt\|_{L^2}\le 2\lt\|\nb [\zeta\varphi]\rt\|_{L^2}\les 1.
\]
By the Cauchy--Schwarz inequality, these estimates imply
\be\label{bound_I11}
I_{1,1}\les n^2\|(1-|u\e|^2)\|_{L^2(\Om_{3\olr/4})} \le 2 n^2\eps \sqrt{\GL\e(u\e;\Om_{3\olr/4})}\les n^2\eps^{1/2}.
\ee
Here we also used the energy bound \cref{nrj_bound_split_1}.
For the second term, using the bounds on $\breve\Psi(u\e)$ and $D\breve\Psi(u\e)$ of
\cref{lem_GLveps}~\cref{lem_GLveps_iv} and the estimates~\cref{normalphan}, in $\Om_{3\olr/4}$
there holds
\begin{align}
\nonumber
\abs*{\Div\lt(\alpha^{\sigma n}(v\e) [A\breve\Psi(u\e)]\rt)}
&\les  \|A\|_{L^\oo(\Om_{3\olr/4})}\|\alpha^{\sigma n}\|_\oo \frac{|\nb u\e|}{(1+|u\e|)^{3}} \\
\nonumber
&\quad + \|A\|_{L^\oo(\Om_{3\olr/4})}\|D\alpha^{\sigma n}\|_\oo
\frac{|\nb v\e|}{(1+|u\e|)^{2}}
+\|\alpha^{\sigma n}\|_\oo \frac{|DA|}{(1+|u\e|)^2}\\
\nonumber
&\les n^2 \frac{|\nb u\e|}{(1+|u\e|)^{3}} + n^3 \frac{|\nb
v\e|}{(1+|u\e|)^{2}}+n^2\frac{|DA|}{(1+|u_\eps|)^2}\\
\label{I_21_step1}
 &\eqqcolon g_1+g_2+g_3.
\end{align}
Setting
\[
I_{1,2,i}\coloneqq -\int (1-|u\e|^2) g_i D_{-h}[\zeta\varphi]\,
\]
for $i=1,2,3$, we have
\[
I_{1,2} \les I_{1,2,1}+I_{1,2,2}+I_{1,2,3}.
\]
We bound the three terms successively.
\medskip

\noindent
\textit{Estimate of $I_{1,2,1}$.}
We apply Hölder's inequality with parameters $(p,q,r)=(4,2,4)$ (we have indeed $\frac14+\frac12+\frac14=1$). We get
\be\label{with_denominator}
I_{1,2,1}\le n^2 \lt\|\dfrac{1-|u\e|^2}{(1+|u\e|)^{3}}\rt\|_{L^4(\Om_{3\olr/4})}
\lt\|\nb u\e\rt\|_{L^2(\Om_{3\olr/4})}
 \lt\| D_{-h}[\zeta\varphi]  \rt\|_{L^4(\Om_{3\olr/4})}.
\ee
We estimate successively the three factors in the right-hand side. Using
\[
\lt|\dfrac{1-|\xi|^2}{(1+|\xi|)^{3}}\rt|^4\les |1-|\xi|^2|^2\qquad\text{for }\xi\in\R^2,
\]
and \cref{nrj_bound_split_1} we have
\begin{equation}\label{with_denominator_2}
\lt\|\dfrac{1-|u\e|^2}{(1+|u\e|)^{3}}\rt\|_{L^4(\Om_{3\olr/4})} \les
\lt\|1-|u\e|^2\rt\|_{L^2(\Om_{3\olr/4})}^{1/2}\le \lt(4\eps^2 \GL\e(u\e;\Om_{3\olr/4})\rt)^{1/4}\les \eps^{1/2}(\log(1/\eps))^{1/4}.
\end{equation}
Next,
\[
\lt\|\nb u\e\rt\|_{L^2(\Om_{3\olr/4})}\le \lt(2\GL\e(u\e;\Om_{3\olr/4})\rt)^{1/2}\les (\log(1/\eps))^{1/2}.
\]
For the last term, by Sobolev embedding $H^1_0(\Om_{\olr/2})\sub L^4(\Om_{\olr/2})$ and
\cref{bound_H-1_H1vhi}, we have
\[
\lt\| D_{-h}[\zeta\varphi]  \rt\|_{L^4(\Om_{3\olr/4})}\le 2\lt\| \zeta\varphi  \rt\|_{L^4(\Om_{\olr/2})}\les \|\nb[ \zeta\varphi ]\|_{L^2(\Om_{\olr/2})}\les 1.
\]
We conclude that
\be\label{bound_I121}
I_{1,2,1}\les n^2 \eps^{1/2}(\log(1/\eps))^{3/4} \les n^2 \eps^{1/4}.
\ee
\vspace{-\belowdisplayskip}
\vspace{2pt}

\noindent
\textit{Estimate of $I_{1,2,2}$.}
The treatment of the term $I_{1,2,2}$ is similar, using $\GL\e(v\e;\Om_{3\olr/4})\les\log(1/\eps)$
instead of $\GL\e(u\e;\Om_{3\olr/4})\les\log(1/\eps)$.  We obtain
\be\label{bound_I122}
I_{1,2,2}\les n^3 \eps^{1/2}(\log(1/\eps))^{3/4} \les n^3 \eps^{1/4}.
\ee
\vspace{-\belowdisplayskip}
\vspace{2pt}

\noindent
\textit{Estimate of $I_{1,2,3}$.} For this term we simply apply the Cauchy--Schwarz inequality and use
the fact that $\|\vhi\|_{H^1}\les 1$ to get
\begin{align}
\nonumber
I_{1,2,3} &\les  n^2\|DA\|_{L^\oo(\Om_{3\olr/4})} \lt\|(1-|u\e|^2)\rt\|_{L^2(\Om_{3\olr/4})}  \lt\|D_{-h}[\zeta\varphi]\rt\|_{L^2(\Om_{3\olr/4})} \\
\label{bound_I123}
&\les n^2\eps(\log(1/\eps))^{1/2}|h|\les n^2\eps^{1/2}.
\end{align}
Collecting~\cref{bound_I121,bound_I122,bound_I123} we deduce
\[
I_{1,2}\les n^3\eps^{1/4}
\]
so that with~\cref{bound_I11}, we conclude
\be
\label{bound_I1}
I_1 \les n^3\eps^{1/4}.
\ee
\medskip

\vspace{-\belowdisplayskip}
\vspace{2pt}

\noindent
\textit{Estimate of $I_2$.}
We treat the term $I_2$ as the term $I_1$ using~\cref{normPsin} instead of~\cref{normalphan}. This
case is even simpler. Indeed, since $|v\e|\leq1$ we have $\|1-|v\e|^2\|_{L^4}\le
\|1-|v\e|^2\|_{L^2}^{1/2}$ and we do not need to use a factor $1/(1+|v\e|)$ as
in~\cref{with_denominator_2}. We obtain similarly
\be
\label{bound_I2}
I_2 \les n^3\eps^{1/4}.
\ee
\vspace{-\belowdisplayskip}
\vspace{2pt}

\noindent
\textit{Estimate of $I_3$.} Using~\cref{normalphan}, $\|\breve\alpha\|_\oo\les1$ and $\norm*{\Div
(Au\e)}_{L^2(\Om_{3\olr/4})}\les1$ by \cref{coro_DivAu}, by the Cauchy--Schwarz inequality we have
\be
\label{bound_I3}
I_3
\les \lt\|D_{-h}[\zeta\varphi]\rt\|_{L^2}\lt\|\alpha^{\sigma n}(v\e)\rt\|_{L^\oo}
\les |h| n^2
\ee
\vspace{-\belowdisplayskip}
\vspace{2pt}

\noindent
\textit{Estimate of $I_4$.} Using \cref{normPhin,normalphan} and recalling that $|v\e|\leq 1$, we have
\be
\label{bound_I4}
I_4\le \lt(\|\Phi^{\sigma n}\|_{\oo}+\|\alpha^{\sigma n}\|_\oo\rt)
\lt\|DA\rt\|_{L^2(\Om_{3\olr/4})}\lt\|D_{-h}[\zeta\varphi]\rt\|_{L^2}\les n^2|h|.
\ee
\medskip

\noindent
\textit{Conclusion.} Collecting~\cref{bound_I1,bound_I2,bound_I3,bound_I4}, we get
\be
\int \Div (A\Phi^{\sigma n}(v\e)) D_{-h}[\zeta\varphi]\,\les n^2|h| + n^3\eps^{1/4}.
\ee
With~\cref{|div|H-1_1,|div|H-1_2} this concludes the proof of \cref{lem_bound_H-1}.
\end{proof}\medskip

\noindent
\textit{Step 3.} We now proceed to the proof of \cref{prop_fromabove}.\\[5pt]
Plugging the estimate of \cref{lem_bound_H-1} and \cref{besov:estimDhAPhi} into~\cref{besov:eq1}
and using the simple inequality $\lt\|\min(1,n |D_hv\e|)\zeta\rt\|_{L^2}\le
n\lt\|D_hv\e\zeta\rt\|_{L^2}$, we obtain
\begin{align}
\nonumber
\int_{\Om_{\olr}} q_n(x)\zeta^2(x)\dif x
&\les n^{-4} \Bigl(n|h|+ n \lt\|\min(1,n |D_hv\e|)\zeta\rt\|_{L^2}\Bigr)
\Bigl( n^2|h|+n^3\eps^{1/4}\Bigr)\\
\nonumber
&\les n^{-1}|h|^2 +|h|\eps^{1/4}  +|h| \lt\|(D_hv\e) \zeta\rt\|_{L^2} + \eps^{1/4}\\
\label{estim_intqnzeta2}
&\les n^{-1}|h|^2 + |h| \lt\|(D_hv\e) \zeta\rt\|_{L^2} + \eps^{1/4}.
\end{align}
Let us recall that
\be\label{series}
\mc{Q}=\dfrac98\int_{\Om_{\olr}} q_2(x)\zeta^2(x)\dif x + \sum_{k\ge1}2^{-ka}
\sum_{m=2^{k-1}}^{2^k-1}\int_{\Om_{\olr}} q_{2m+1}(x)\zeta^2(x)\dif x.
\ee
Using~\cref{estim_intqnzeta2}, we deduce
\begin{align*}
\mc{Q}\les \lt(\sum_{k\ge0} 2^{-k(a+1)}\rt)|h|^2 + \lt(\sum_{k\ge0} 2^{k(1-a)}\rt) \lt( |h| \lt\||D_hv\e| \zeta\rt\|_{L^2} + \eps^{1/4}\rt).
\end{align*}
Since  $a>1$ we deduce
\[
\mc{Q}\les |h|^2 + |h| \lt(\int_{\Om_{\olr/2}}|D_hv\e|^2 \zeta^2\,\rt)^{1/2} + \eps^{1/4}.
\]
This proves \cref{prop_fromabove}.

\subsubsection{Conclusion}
\begin{proof}[Proof of \cref{thm_reg_veps}]
Combining the estimate from below of \cref{prop_frombelow} and the estimate from above of \cref{prop_fromabove}, we obtain
\[
 A\coloneqq \int_{\Om_{\olr/2}} |D_hv\e|^{2+a}\zeta^2\,
 \les
  |h|^2 + |h| \lt(\int_{\Om_{\olr/2}}|D_hv\e|^2 \zeta^2\,\rt)^{\frac12} + \eps^{1/4}.
\]
By Hölder's inequality, we get
\[
A\les  |h|^2 + A^{1/(2+a)} |h|+\eps^{1/4}.
\]
By Young's inequality with exponents $2+a$ and $(2+a)/(1+a)$ , we deduce for all $\eta>0$,
\[
A\les |h|^2 +\eta A +C(\eta) |h|^{(2+a)/(1+a)} +\eps^{1/4}.
\]
Choosing $\eta>0$ small enough
depending only on $a$, $\zeta$, $C_0$ and $\Om$, we get
\[
A\les |h|^2 + |h|^{\frac{2+a}{1+a}} +\eps^{1/4} \les |h|^{\frac{2+a}{1+a}} +\eps^{1/4}.
\]
We conclude that
\[
\lt(\int_{\Om_{\olr/2}} |D_hv\e|^{2+a}\zeta^2\,\rt)^{\frac{1}{2+a}} = A^{\frac{1}{2+a}}\les
|h|^{\frac{1}{1+a}} +\eps^{\frac{1}{4(2+a)}}.
\]
This proves the theorem.
\end{proof}

\section{Relation between \texorpdfstring{$u$}{u} and \texorpdfstring{$J$}{J}. Proof of
\texorpdfstring{\cref{thm_limit_properties_2,thm_limit_properties_3}}{Theorems}}
\label{S6}

As in the previous section, we assume that $u\e\in W^{1,2}_T(\Om,\R^2)$ is a family of functions
satisfying~\cref{nrj_bound_split_1,nrj_bound_split_2}. We define $v\e$ as in \cref{def_veps} and we
apply \cref{thm_reg_veps} with $a=2$ (so that $\alpha\coloneqq\alpha(2)=1/16$). We have
for every $\zeta\in \Co_c^{1,1}(\Om_{\olr/2},\R_+)$ and $h\in \R^2$ with $|h|\le \olr/4$,
\begin{equation}
 \label{estimBesov_veps_1}
\lt(\int_{\Om_{\olr/2}} |D_h  v\e|^{4} \zeta^2\,\rt)^{1/4}
\le
C(a,\zeta)\left(\abs{h}^{1/3}+ \eps^{1/16}\right).
\end{equation}

\subsection{Regularization of \texorpdfstring{$v\e$}{v\_epsilon}}\label{S6.1}

We first define a regularization by convolution of $v\e$ which satisfies~\cref{estimBesov_veps_1} without the extra term $\eps^{1/16}$. Let $\rho\in \Co^\oo_c(\R^2,\R_+)$ be a nonnegative radial function supported in $B_1$ and such that $\int\rho\,=1$. We set
\be
\label{beta}
\beta\coloneqq\dfrac18,
\ee
and
\[
\rho_{\eps^{\beta}}(y)\coloneqq \eps^{-2\beta}\rho(\eps^{-\beta}y).
\]
Then we define for $0<\eps\le1/2$ such that $\eps^\beta<\olr/8$,
\be\label{def_tildevepsit}
\widetilde v\e\coloneqq \rho_{\eps^\beta}*v\e\qquad\text{in }\Om_{3\olr/8}.
\ee
Remark that there is no reason for the restriction of $\widetilde v\e$ to $\Om$ to satisfy the
tangential boundary condition. By standard results about convolutions, we have
\begin{multline}
    \label{properties_tildeveps}
\|\widetilde v\e\|_{L^\oo(\Om_{3\olr/8})}\le 1,
\quad \|\nb \widetilde v\e\|_{L^2(\Om_{3\olr/8})}\le  \|\nb v\e\|_{L^2(\Om_{\olr/2})}
\quad\text{and}
\\
\|\widetilde v\e - v\e\|_{L^2(\Om_{3\olr/8})}
\le \|\nb v\e\|_{L^2(\Om_{\olr/2})}\eps^{\beta}.
\end{multline}

\begin{lemma}\label{lem_GLtildeveps}~
The family of maps $(\widetilde v\e)_\eps$ enjoys the following properties:
\begin{enumerate}[(i)]
\item \label{lem_GLtildeveps_i}
$
\GL_{\eps^{\beta/2}}(\widetilde v\e; \Omega_{3\olr/8})\le C \log(1/\eps).
$
\item \label{lem_GLtildeveps_ii}
$
J{\widetilde v\e}-J{u\e}\xrightarrow{\flt} 0\quad\text{in }[\Co^{0,1}_c(\Om_{3\olr/8})]'$ and $\|\widetilde v\e- u\e\|_{L^1(\Om_{3\olr/8})}\to 0
$ as $\eps\dw 0$.
\end{enumerate}
\end{lemma}

\begin{proof}~\\
Using $1/\eps^2\ge 1/\eps^{\beta}$, and the second inequality of~\cref{properties_tildeveps}, we compute
\begin{align*}
\GL_{\eps^{\beta/2}}(\widetilde v\e;\Om_{3\olr/8})
&\le \GL\e(v\e;\Om_{\olr/2}) +\dfrac1{4\eps^{\beta}} \int_{\Om_{3\olr/8}}(1-|\widetilde v\e|^2)^2-(1-| v\e|^2)^2\,.
\end{align*}
The first term is bounded by $C\log(1/\eps)$. For the second term, we use that $(1-|\cdot|^2)^2$ is
$2$-Lipschitz in $\ol{B_1}$,  the last inequality of~\cref{properties_tildeveps} and then~\cref{nrj_bound_split_1}  to compute
\begin{multline*}
 \int_{\Om_{3\olr/8}} (1-|\widetilde v\e|^2)^2-(1-| v\e|^2)^2\,
 \le 2 \int_{\Om_{3\olr/8}} |\widetilde v\e- v\e| \,\\
 \le C\|\widetilde v\e- v\e\|_{L^2(\Om_{3\olr/8})}
 \le C \|\nb v\e\|_{L^2(\Om_{\olr/2})}\eps^{\beta}
\le C \eps^{\beta}\sqrt{\log(1/\eps)} \le C \eps^{\beta} \log(1/\eps).
\end{multline*}
This proves~\cref{lem_GLtildeveps_i}.

Now, the convergence of $J{\widetilde v\e}-J{u\e}$ in \cref{lem_GLtildeveps_ii} is equivalent to
that of $J{\widetilde v\e}-J{v\e}$ by \cref{lem_GLveps}~\cref{lem_GLveps_iii}. For the convergence of $J{\widetilde v\e}-J{v\e}$ in $[\Co^{0,1}_c(\Om_{3\olr/8})]'$, we refer to \cite[Lemma 2.1]{AP14}.
The convergence of $\widetilde v\e - u\e$ in \cref{lem_GLtildeveps_ii} is a consequence of
\cref{lem_GLveps}~\cref{lem_GLveps_iii} and~\cref{properties_tildeveps} since $\|\nb \widetilde
v\e\|_{L^2(\Om_{3\olr/8})}\les \sqrt{\log(1/\eps)}$.

\end{proof}

%

We now establish that $\widetilde v\e$ has the expected Besov regularity.

\begin{proposition}
\label{prop_reg_tildeveps}
The  family $\widetilde v\e$ is uniformly bounded in $B_{4,\oo,\Loc}^{1/3}(\Om_{3\olr/8})$. More precisely, for every  $\zeta\in \Co^1_c(\Om_{3\olr/8},\R_+)$ and  $h\in\R^2$ such that $|h|<\dist(\supp\zeta,\pt\Om_{3\olr/8})$, it holds,
\be\label{prop_reg_tildeveps_ineq}
\lt(\int |D_h\widetilde v\e|^4\zeta^2\,\rt)^{\frac14}\le C(\zeta) |h|^{1/3}.
\ee
\end{proposition}

\begin{proof} By~\cref{estimBesov_veps_1}, the estimate~\cref{prop_reg_tildeveps_ineq} holds true
for $|h|\ge\eps^{3/16}$. For $|h|<\eps^{3/16}$, starting from the definition~\cref{def_tildevepsit}
of $\widetilde v_\eps$ and using Young's inequality for convolutions together with
$\norm{v\e}_{L^\infty}\le 1$,  we compute
\begin{multline*}
  \lt(\int |D_h\widetilde v\e|^4\zeta^2\,\rt)^{\frac14}
  \leq \norm{\zeta}_{L^\infty}^{1/2}\norm{D_h\rho_{\eps^\beta}*v\e}_{L^4}
  \les \norm*{D_h\rho_{\eps^\beta}}_{L^1}\norm{v\e}_{L^\oo(\Om_{3\olr/8})}\\
  \les  |h|\eps^{-\beta}\norm{\nabla\rho}_{L^1}
  \les |h|^{1-(16/3)\beta}=C |h|^{1/3}.
\end{multline*}
where we have used $\beta=1/8$ by definition~\cref{beta}.
This proves the proposition.
\end{proof}

In the sequel, we use Sobolev regularity rather than Besov regularity. Let us recall some definitions.
\begin{definition}\label{def_frac_Sobolev_spaces}
Let $p\ge1$ and $0<s<1$ and let $\om$ be an open domain in $\R^n$ or $\om=\Sp^1$. For $w\in L^1\loc(\om)$ we define the seminorm
\[
\seminorm{w}_{W^{s,p}(\om)}\coloneqq \lt(\int_\om\int_\om \dfrac{|w(x)-w(y)|^p}{|x-y|^{n+sp}} \dif x\dif y\rt)^{1/p},
\]
with the convention $n=1$ if $\om=\Sp^1$. Then we set $\|w\|_{W^{s,p}(\om)}\coloneqq
\|w\|_{L^p(\om)} +\seminorm{w}_{W^{s,p}(\om)}$ and we define the Sobolev space
\[
W^{s,p}(\om)\coloneqq \lt\{ w\in L^1\loc(\om) : \|w\|_{W^{s,p}(\om)}<\oo\rt\}.
\]
\end{definition}

Recall that for $0\le s'<s\le 1$ and $p\ge 1$ we have $B_{p,\oo}^s(\om)\sub
B_{p,p}^{s'}(\om)=W^{s',p}(\om)$, see~\cite[2.3~Proposition~2]{Triebel1983}. In particular, from the
uniform bound in $B_{4,\oo,\Loc}^{1/3}$ given by \cref{prop_reg_tildeveps}, since $5/16<1/3$ we
deduce as a corollary a uniform bound of $\widetilde v\e$ in $W^{5/16,4}$.

\begin{corollary}
\label{coro_tildeveps_Sobolev}
We have $\widetilde v\e\in W^{5/16,4}(\Om_{\olr/4})$ with
\[
\|\widetilde v\e\|_{W^{5/16,4}(\Om_{\olr/4})}\le C.
\]
\end{corollary}

The crucial point for the analysis of the next subsection is that the product of the integrability
and regularity parameters exceeds 1 (that is, $4\cd\frac5{16}=\frac54>1$).
Since the restrictions of $\widetilde v\e$ on, say the circles $\pt B_r(x_0)$ with varying radii $r$
and fixed center $x_0\in\ol\Om$ almost all lie in $W^{5/16,4}(\pt B_r(x_0)\cap\Om_{\olr/4})$ (see
~\cref{prop_Fubini_property} below),  these restrictions are continuous by Morrey--Sobolev
embedding. As a consequence, the topological degree (or winding number) of $\widetilde v\e$ on those
circles where $|\widetilde v\e|\ge 1/2$ is well-defined.


\begin{remark}      
Let us emphasize however that the regularity of functions in $W^{5/16,4}(\omega)$ is not
sufficient to define a proper Jacobian. 
Indeed, for unconstrained $\R^2$-valued maps the distributional Jacobian
$\mathrm{Det}(D u)$ is well defined (in the sense that the map $u\mapsto\mathrm{Det}(Du)$,
defined on smooth maps, admits a continuous extension) on $W^{s,p}(\om,\R^2)$ if and only if
$W^{s,p}(\om)\subseteq W^{1/2,2}(\om)$ by \cite[Theorem~4]{BrezisNguyen2011}.
This is not the case here, since $s=5/16<1/2$, even though $p>2$.
The threshold is lower for $\mathbb{S}^1$-valued maps: by \cite{BBM05},
$\mathrm{Det}(Du)$ is well defined on $W^{s,p}(\om,\mathbb{S}^1)$ as soon as $sp\ge1$.
This is the tool used in \cite{BGLS2025} to pass to the limit in the identity $Jv=0$,
valid for every $\mathbb{S}^1$-valued map $v\in H^1(\om)$, thereby excluding vortices
from their set of bounded-energy limits. This route is however not available here,
where vortices do occur: the maps $\widetilde v\e$ are not bounded away from zero,
hence not $\mathbb{S}^1$-valued, and their Jacobians do not vanish but concentrate
at the vortex cores.

In our case, although the Jacobians $J\widetilde v\e$ converge to a mesure $\hat J$, this limit can therefore not be linked to the limit map, in particular, we cannot deduce $\hat
J(B_r(x_0))=\pi\deg(u,\partial B_r(x_0))$ for a.e. $r$, which would follow from Stokes' 
formula if a Jacobian were available. Establishing this relation is the purpose of
\cref{thm_limit_properties_2}, whose proof relies on a blow-up argument instead.

\end{remark}

Next, as in~\cref{def_veps}, we define $w\e\in W^{1,2}(\Om_{\olr/4},\R^2)$ by \be\label{def_weps}
w\e\coloneqq \breve\pi\circ\widetilde v\e\quad\text{with }
\breve\pi (z)\coloneqq
\dfrac{\breve\chi(|z|)}{|z|} z,
\ee
with $\breve\chi$ as in \cref{def_veps}.
The vector field $ w\e$ has similar properties as $\widetilde v\e$ but is of magnitude 1 on most of $\Om_{\olr/4}$.

\begin{lemma}\label{lem_properties_weps}~
We have the following properties.
\begin{enumerate}[(i)]
\item \label{lem_properties_weps_i}
The family $w\e$ is uniformly bounded in $W^{5/16,4}\loc(\Om_{\olr/4})$.
\item \label{lem_properties_weps_iii}
The family $w\e$ enjoys the energy bound
\[
\mathrm{GL}_{\eps^{1/16}}(w_\eps;\Om_{\olr/4})\le C\log(1/\eps).
\]
\item  \label{lem_properties_weps_ii}
There hold $J{ w\e}-J{u\e}\xrightarrow{\flt} 0$ in $[\Co^{0,1}_c(\Om_{\olr/4})]'$ and $\| w\e- u\e\|_{L^4(\Om_{\olr/4})}\to 0$.
\end{enumerate}
\end{lemma}

\begin{proof}
Point~\cref{lem_properties_weps_i} follows from \cref{coro_tildeveps_Sobolev} and the fact that
$\breve\pi$ is Lipschitz continuous on~$\R^2$.
The proof of~\cref{lem_properties_weps_iii} is exactly the same as
\cref{lem_GLveps}~\cref{lem_GLveps_i}, and in view of \cref{lem_GLtildeveps}, we prove
\cref{lem_properties_weps_ii} by proceeding as for \cref{lem_GLveps}~\cref{lem_GLveps_iii}.\\
\end{proof}

%

\subsection{Degrees of \texorpdfstring{$u$}{u} on almost every circle and relation with \texorpdfstring{$\hat J$}{Jhat}}
\label{S6.2}

In this subsection we prove \cref{thm_limit_properties_2}.

In the following, we apply \cref{thm_cvJe} and use its notation (the measures $\hat J$, $J$, the singular points $x_i^*$, $y_j^*$, $x_k^*$ and the integers $d(x_i^*)$, $d(y_j^*)$, $d(x_k^*)$).
%

\noindent From now on, we consider a fixed ball $B_R(x_0)\sub\Om_{\olr/4}$ with $x_0\in\ol \Om$ such that

\begin{enumerate}[(i)]
\item either $B_R(x_0)$ does not intersect $\supp \hat J=
\{x_i^*\}\cup\{y_j^*\}\cup\{x_k^*\}$,
\item or $B_R(x_0)\cap \supp \hat J=\{x_0\}$.
\end{enumerate}

We localize our study to $B_R(x_0)$ and restrict $u\e$, $w\e$, $u$ and $\hat J$ to $\ol B_R(x_0)$.
We recall below a few facts obtained in the previous sections:
\begin{enumerate}[1.]
\item  By \cref{lem_properties_weps}~\cref{lem_properties_weps_ii} and
 \cref{thm_strong_compactness_Omovr}, up to extraction of a subsequence, $u\e$ and $w\e$ both
 converge in $L^4(B_R(x_0))$ to some $u\in L^1(B_R(x_0),\Sp^1)$.
  \item By \cref{lem_properties_weps}~\cref{lem_properties_weps_i}, $w\e$ is bounded in
  $W^{5/16,4}(B_R(x_0))$. In particular, up to extraction of a subsequence, $w\e$ converges towards $ u$ weakly in
$W^{5/16,4}(B_R(x_0))$ and strongly in $W^{s,4}(B_R(x_0))$ for every $0\le s<\frac5{16}$.
  \item By \cref{lem_properties_weps}~\cref{lem_properties_weps_iii}, the family $w\e$ satisfies
\begin{equation}\label{GL_bound_weps}
\mathrm{GL}_{\eps^{1/16}}(w_\eps;B_R(x_0))\le C\log(1/\eps).
\end{equation}
\item By \cref{nrj_bound_split_2} of \cref{prop_split_bound} and \cref{coro_DivAu}, we have
\[
\int_{B_R(x_0)} (\Div(A u\e))^2 \leq C.
\]
Recall also that $u\e\cd\nu=0$ on $\pt\Om \cap B_R(x_0)$.
\item By \cref{prop_entropy_prof_of_u}~\cref{prop_entropy_prof_of_u_i}, we have
\[
u\in W^{1,2}_{\Div(A\,\cd)}(B_R(x_0),\R^2)\coloneqq\{u\in L^2(B_R(x_0),\R^2):\Div (Au)\in L^2\}
\]
and $u\cd\nu=0$ on $\pt\Om\cap B_R(x_0)$.
\end{enumerate}

 In the sequel, given $w:B_R(x_0)\to\R^2$ and $r\in(0,R)$, we denote $w(x_0+r\,\cdot)_{\vert\Sp^1}$, or simply $w(x_0+r\,\cdot)$ when no confusion is possible, the map $\theta\mapsto w(x_0+r\,\theta)$ defined on $\Sp^1$.

We now recall the so-called Fubini property for fractional Sobolev spaces.
\begin{proposition}[{\cite[Section~2.5.13]{Triebel1983} or~\cite[Theorem~6.35]{Leoni2023} in
dimension $N=2$}]
\label{prop_Fubini_property}
~\\Let $p\in[1,\infty)$, $s\in(0,1)$ and $w\in W^{s,p}(B_R(x_0),\R^2)$. Then, we have
$w(x_0+r\,\cdot)\in W^{s,p}(\Sp^1,\R^2)$ for almost every $r\in(0,R)$. Moreover the mapping
$r\mapsto \seminorm{w(x_0+r\,\cdot)}_{W^{s,p}(\Sp^1)}$ is measurable and for every $r_0\in(0,R)$,
there exists $C=C(r_0,R,s,p)>0$ such that
\[
\int_{r_0}^R \seminorm{w(x_0+r\,\cdot)}_{W^{s,p}(\Sp^1)}^p\dif r \le C(r_0,R,s,p) \seminorm{w}_{W^{s,p}(B_R(x_0))}^p.
\]
\end{proposition}
In the given references the result is stated for functions in $W^{s,p}(\R^N)$
and for families of lines rather than families of circles. However, we obtain \cref{prop_Fubini_property} in the same way with obvious changes. Details are left to the reader.

We also need the following classical representation formula for the Jacobian determinant, that we
prove for the sake of completeness.

\begin{lemma}\label{representation_Jacobian}
For every map $\xi\in \Co^1(\ol B,\R^2)$ defined on a ball $\ol B\subset\R^2$, we have
\[
J\xi(B)=\dfrac12\int_{\pt B} [(\tau \cd \nb) \xi]\cd\xi^\perp\dif\h^1.
\]
\end{lemma}
\begin{proof} Assume first that $\xi$ is $\Co^2$. Using the identity $\Det \lt(D\xi\rt)=\frac12\Div ((\nb^\perp \xi_1)\xi_2 - (\nb^\perp \xi_2)\xi_1)$ and the divergence theorem, we compute
\begin{align*}
J\xi(B)&=\dfrac12\int_{\pt B}\nu\cd \lt[(\nb^\perp \xi_1)\xi_2 - (\nb^\perp \xi_2)\xi_1\rt]\dif\h^1\\
&=\dfrac12\int_{\pt B}\tau \cd  \lt[ (\nb \xi_2)\xi_1 - (\nb \xi_1)\xi_2\rt]\dif\h^1 \\
&=\dfrac12\int_{\pt B}[(\tau \cd \nb) \xi]\cd  \xi^\perp\dif\h^1.
\end{align*}
The result extends to the case where $\xi$ is $\Co^1$ by density.
\end{proof}

The following lemma relates the winding number of the limit map on a
circle to the mass of the limit Jacobian at the center of the disk.
\begin{lemma}\label{lem_jacobian_degree}
Let $B_R(x_0)\subset\R^2$ and let $(u_n)_{n\ge1}$ be a sequence of maps in $\Co^1(B_R(x_0),\R^2)$ such
that, for some $d\in\R$,
\be\label{lem_jacobian_degree_J}
Ju_n\to \pi d\,\delta_{x_0}\qquad\text{weakly in }(\Co^{0,1}(B_R(x_0)))',
\ee
and such that for some $r\in(0,R)$,
\be\label{lem_jacobian_degree_riemann}
\int_{\pt B_r(x_0)}|(\tau\cdot\nb)u_n|\,|1-|u_n|^2|\,\dif\h^1\underset{n\to\infty}{\longrightarrow}0,
\ee
and $u_n\to u$ uniformly on $\pt B_r(x_0)$ for some map $u:\pt B_r(x_0)\to\Sp^1$.
Then
\[
d=\deg\lt(u(x_0+r\,\cdot)_{|\Sp^1}\rt).
\]
\end{lemma}
\begin{proof}
The uniform convergence implies that $u$ is continuous on $\pt B_r(x_0)$ and that $|u_n|\to1$
uniformly there. Testing~\cref{lem_jacobian_degree_J}
against a Lipschitz function equal to $1$ on $\ol B_r(x_0)$, we get
\be\label{lem_jacobian_degree_Br}
Ju_n(B_r(x_0))\underset{n\to\infty}{\longrightarrow} \pi d.
\ee
By~\cref{representation_Jacobian}, for every $n$,
\[
Ju_n(B_r(x_0))=\frac12\int_{\pt B_r(x_0)}[(\tau\cdot\nb)u_n]\cdot u_n^\perp\dif\h^1.
\]
For $n$ large we have $|u_n|\ge1/2$ on $\pt B_r(x_0)$, so we can write $u_n=|u_n|\widetilde u_n$ with
$\widetilde u_n\coloneqq u_n/|u_n|$, and the above identity becomes
\begin{multline*}
Ju_n(B_r(x_0))
=\frac12\int_{\pt B_r(x_0)}|u_n|^2[(\tau\cdot\nb)\widetilde u_n]\cdot\widetilde u_n^\perp\dif\h^1\\
=\pi\deg\lt(\widetilde u_n(x_0+r\,\cdot)_{|\Sp^1}\rt)
+\frac12\int_{\pt B_r(x_0)}(|u_n|^2-1)[(\tau\cdot\nb)\widetilde u_n]\cdot\widetilde u_n^\perp\dif\h^1.
\end{multline*}
The last integral tends to $0$ by~\cref{lem_jacobian_degree_riemann}, since
$|(\tau\cdot\nb)\widetilde u_n|\les|(\tau\cdot\nb)u_n|$ on $\pt B_r(x_0)$ (the map $z\mapsto z/|z|$ is
Lipschitz near $\Sp^1$). Passing to the limit in~\cref{lem_jacobian_degree_Br} and using the uniform
convergence of $\widetilde u_n(x_0+r\,\cdot)$ to $u(x_0+r\,\cdot)$ on $\Sp^1$, which gives
$\deg(\widetilde u_n(x_0+r\,\cdot))=\deg(u(x_0+r\,\cdot))$ for $n$ large,
we conclude that $d=\deg\lt(u(x_0+r\,\cdot)_{|\Sp^1}\rt)$.
\end{proof}

We now establish the main result of this subsection, relating the degree of $u$ on circles around
$x_0$ to the mass of the Jacobian $\hat J(\{x_0\})$.

\begin{proof}[Proof of \cref{thm_limit_properties_2}]
We will use that $(w\e)_\eps$ is bounded in $W^{5/16,4}(B_R(x_0))$.
Note that each $w_\eps$ is of class $\Co^1$ (in fact $\Co^\oo$) on $\Om_{\olr/4}$: indeed
$w_\eps=\breve\pi\circ\widetilde v_\eps$ with $\widetilde v_\eps=\rho_{\eps^\beta}*v_\eps$ and
$\breve\pi\in\Co^\oo(\R^2,\R^2)$ by~\cref{def_veps}. For every $r_0\in (0,R)$, by the
Morrey--Sobolev embedding $W^{s,p}(\Sp^1)\sub \Co^{0,s-1/p}(\Sp^1)$ (see~\cite[Theorem~8.2]{DNPV11})
and \cref{prop_Fubini_property}, for $(s,p)=(5/16,4)$, we obtain that the smooth maps $w\e$ enjoy the uniform bound
\begin{equation}\label{prop_degree_limit_map:eq1}
\sup_{\eps>0}\int_{r_0}^R \seminorm{w\e(x_0+r\,\cdot)}_{\Co^{0,\frac1{16}}(\Sp^1)}^4\dif r <+\infty
\end{equation}
 where $\seminorm{\cdot}_{\Co^{0,\alpha}(\Sp^1)}$ denotes the standard $\alpha$-Hölder seminorm on $\Sp^1$.
In addition, by \cref{GL_bound_weps} and Young's inequality, we have
\begin{equation}\label{prop_degree_limit_map:eq2}
0=\lim_{\eps\dw 0}\int_{B_R(x_0)}|\nabla w_\eps|\,|1-|w_\eps|^2|=\lim_{\eps\dw 0}\int_0^R\int_{\pt B_r(x_0)}|\nabla w_\eps|\,|1-|w_\eps|^2|\dif\h^1.
\end{equation}
By the Fatou lemma, \cref{prop_degree_limit_map:eq1,prop_degree_limit_map:eq2} entail that for almost
every $r\in (r_0,R)$, say for every $r\in I$ with $|(r_0,R)\setminus I|=0$, one has
\[
\liminf_{\eps\dw 0}\int_{\partial B_r(x_0)}|\nabla w_\eps|\,|1-|w_\eps|^2|\dif\h^1 = 0
\quad\text{ and }\quad
\liminf_{\eps\dw 0}~
\seminorm{w\e(x_0+r\,\cdot)}_{\Co^{0,\frac{1}{16}}(\Sp^1)}<+\infty.
\]
Hence, for every $r\in I$, there exists a sequence $(\eps_{r,j})_j\dw 0$ such that
\begin{equation}\label{estimate_subsequence}
\lim_{j\to\infty}\int_{\partial B_r(x_0)}|\nabla w_{\eps_{r,j}}|\,|1-|w_{\eps_{r,j}}|^2|\dif\h^1 = 0
\quad\text{ and }\quad
\sup_{j\ge 0}~
\seminorm{w_{\eps_{r,j}}(x_0+r\,\cdot)}_{\Co^{0,\frac{1}{16}}(\Sp^1)} <+\infty.
\end{equation}
Together with the bound $|w\e|\le 1$, the second estimate implies by the Ascoli theorem that for every
$r\in I$, up to further extraction of a subsequence, the sequence
$(w_{\eps_{r,j}}(x_0+r\,\cdot)_{\vert\Sp^1})_j$ converges uniformly. Since we also know that $w\e\to
u$ in $L^4(B_R(x_0))$, up to removing a negligible set from $I$, we obtain that for all $r\in I$,
$(w_{\eps_{r,j}}(x_0+r\,\cdot))_j\to u(x_0+r\,\cdot)$ uniformly on $\Sp^1$. Recall that the limit map $u$ is valued into $\Sp^1$.\\
Now, by \cref{thm_weak_conv_Jac} and  \cref{lem_properties_weps}~\cref{lem_properties_weps_ii}, we
have the weak convergence $Jw_{\eps_{r,j}}\to\hat J$ in $\Co^{0,1}(\ol B_R(x_0))'$, in fact even strongly. In particular, since $|\hat J|(B_R(x_0)\setminus\{x_0\})=0$ by the assumption on $B_R(x_0)$ (see the
beginning of the subsection), we have for all $r\in I$,
\begin{equation}\label{weak_convergence_Jacobian}
Jw_{\eps_{r,j}}(B_r(x_0))\underset{j\to\infty}{\longrightarrow} \hat J(B_r(x_0))= \pi d(x_0).
\end{equation}

Applying \cref{lem_jacobian_degree} to the maps $u_j\coloneqq w_{\eps_{r,j}}$ on
$B_R(x_0)$, with $d=d(x_0)$ and using the first estimate
of~\cref{estimate_subsequence}, we obtain that for
every $r\in I$, $u(x_0+r\,\cdot)$ is continuous, $\Sp^1$-valued, and
\[
d(x_0)=\deg(u(x_0+r\,\cdot)_{\vert\Sp^1}),
\]
that is,~\cref{formula_d(x)} holds for almost every $r\in(0,R)$. This concludes the proof.
\end{proof}

With the same method, we can prove the following more general result.
The details are left to the reader.
\begin{proposition}\label{prop_degree_on_Jordan_curves}
Let $I\sub\R$ be an interval and let $f\in\Co^1(\T\times I,\Om_{\olr/4}\sm\supp \hat J)$. Assume
that $\pt_tf\wedge\pt_sf \ne 0$ on $\T\times I$ then for almost every $s\in I$, $u_s\coloneqq u\circ
f(\cd,s)\in\Co^{0,1/16}(\Sp^1,\Sp^1)$ and
\[
\pi \deg(u_s)= \sum_{x\in\Om_{\olr/4}} \hat J(\{x\}) \Ind( f(\cd,s),x),
\]
where $\Ind( f(\cd,s),x)$ is the winding number of $f(\cd,s)$ around $x$.
\end{proposition}

\subsection{Relation between the blow-up of \texorpdfstring{$u$}{u} and \texorpdfstring{$\hat J$}{Jhat}}
\label{S6.3}

We are finally in a position to prove \cref{thm_limit_properties_3}, starting with
\cref{thm_limit_properties_iii}.

\begin{proposition}\label{prop_blowups_and_degrees}
Let $x\in \ol \Om$. Using the notation of \cref{thm_weak_compactness}~\cref{thm_weak_compactness_ii}, we have
\begin{enumerate}[(i)]
\item either $d(x)=0$ and all the limits of blow ups of $u$ at $x$ are constant unit vector fields,
\item or $d(x)=1$ and, denoting $u_{x,r}(y)\coloneqq u(x+ry)$, we have
\[
u_{x,r} \longrightarrow \sigma(x)\dfrac{y^\perp}{|y|}
\quad\text{ in }L^1\loc(\R^2)\text{ as }r\dw 0,
\]
where $\sigma(x)=\pm 1$ only depends on $x$.
\end{enumerate}
\end{proposition}

A consequence is the following corollary:

\begin{corollary}\label{coro_N}~
We have the following alternative for the weak limit $J$ of $Ju\e$ on $\ol\Om$:
\begin{enumerate}[(i)]
\item \label{coro_N_i}
If $N=0$, then $J=\pi\delta_{x^*}$ for some $x^*\in \Om$.
\item
If $N=1$, then $J=0$.
\item \label{coro_N_ii}
If $N\ge2$ there is no family $(u\e)$ satisfying~\cref{nrj_bound_split_1,nrj_bound_split_2}.
\end{enumerate}
\end{corollary}

\begin{proof}[Proof of \cref{prop_blowups_and_degrees}]

We assume without loss of generality that $x=0$. Let $v_0$ be a zero-state provided by
\cref{prop_wandering_blow_up_to_zero_state} which is the $L^1\loc$-limit of the blow-ups $u_{0,r_j}$
as $j\to\infty$ with $r_j\dw 0$. Since $u_{\eps_j}\to u$ in $L^1(\Om_{\olr/2})$ for some sequence
$\eps_j\dw 0$, we have that, up to further extraction of a subsequence of $(\eps_j)_j$ if necessary, the sequence of maps $\xi_j\coloneqq u_{\eps_j}(r_j\,\cdot)$ converges as $j\to\infty$ to $v_0$ in $L^1\loc(\R^2)$. Besides, we may assume $\eps_j\le (r_j)^2$ for all $j$.

Now, since $(u\e)\e$ is bounded in $L^2(\Om)$ by the energy bound
\cref{nrj_bound_split_1}, \cref{coro_DivAu} and \cref{nrj_bound_split_2} imply that $\Div
(Au\e)$ is bounded in $L^2(\Om_{\olr/2})$. Hence,
\be\label{prof_prop_blowups_and_degrees_1}
\int_{\frac1{r_j}\Om_{\olr/2}} \Div^2(A(r_j\,\cd)\xi_j) =
\int_{\Om_{\olr/2}} \Div^2(Au_{\eps_j})
\le C.
\ee
Moreover
\begin{align*}
\GL_{\eps_j/r_j}(\xi_j;\tfrac1{r_j}\Om_{\olr/2})
& =\dfrac12 \int_{\frac1{r_j}\Om_{\olr/2}} |\nb \xi_j|^2\, + \dfrac1{4(\eps_j/r_j)^2}  \int_{\frac1{r_j}\Om_{\olr/2}}(1-|\xi_j|^2)^2\,\\
& = \dfrac12 \int_{\Om_{\olr/2}}|\nb  u_{\eps_j}|^2\, + \dfrac1{4(\eps_j)^2} \int_{\Om_{\olr/2}} (1-| u_{\eps_j}|^2)^2\,\\
&=\GL_{\eps_j}(u_{\eps_j}; \Om_{\olr/2})\le C\log(1/\eps_j).
\end{align*}
Recalling that $\eps_j\le (r_j)^2$ and denoting $\eta_j\coloneqq\eps_j/r_j$, we get
\be\label{proof_prop_blowups_and_degrees_2}
\GL_{\eta_j}(\xi_j;\tfrac1{r_j}\Om_{\olr/2})\le  C\log(1/\eps_j)\le C\log\lt( \dfrac1{\eps_j}\dfrac{r_j^2}{\eps_j}\rt)=2C\log(1/\eta_j),
\ee
with $\eta_j\dw0$. The estimates~\cref{prof_prop_blowups_and_degrees_1,proof_prop_blowups_and_degrees_2} allow us to apply the results of \cref{S5} (in particular \cref{thm_reg_veps}) to the sequence $\xi_j$ instead of $u\e$ and with $\eta_j$ instead of~$\eps$. Now we observe that
\[
J\xi_j = \lt[\tfrac{\cd}{r_j}\rt]\pf  Ju_{\eps_j}\ \longto\ \hat J(\{0\})\delta_0\quad\text{ in }
[\Co^{0,1}\loc(\R^2)]'.
\]
Then, applying \cref{lem_jacobian_degree} to the smooth regularization of the sequence
$\xi_j$ (constructed as in \cref{S6.1,S6.2}) gives
\be\label{proof_prop_blowups_and_degrees_3}
\pi \deg(v_0,\pt B_r)=\hat J(\{0\})=\pi d(0),
\ee
for almost every $r>0$. Using the classification of zero-states recalled in \cref{thm_zero_states}, we conclude that:
\begin{enumerate}[(i)]
\item\label{prop_blowups_and_degrees_3} either $d(0)=0$ and $v_0$ is a constant unit vector field,
\item\label{prop_blowups_and_degrees_4}  or $d(0)=1 $ and $v_0(y)=\sigma y^\perp/|y|$ for $\sigma=\pm1$.
\end{enumerate}
Let us assume now that $d(0)=1$ and that  there exist two sequences $r_j$, $\tilde r_j\dw0$ such that
\[
u_{r_j}\to  y^\perp/|y|,\qquad u_{\tilde r_j}\to - y^\perp/|y|\qquad\text{in }L^1\loc(\R^2)\quad\text{as }j\up\oo.
\]
Let $\chi\in \Co^1_c(\R^2)$ with $\int \chi\,  =1$. We have
\[
\int \chi(y) u_{r_j}(y)\cd\dfrac{y^\perp}{|y|}\,\to 1\qquad\text{and}\qquad\int \chi(y) u_{\tilde r_j}(y)\cd\dfrac{y^\perp}{|y|}\,\to -1.
\]
By continuity of the integral, we deduce that there exists a sequence $s_j\dw0$ such that
\[
\int \chi(y) u_{s_j}(y)\cd \dfrac{y^\perp}{|y|}\,=0\qquad\text{for }j\ge 1.
\]
Since, up to extraction of a subsequence, $u_{s_j}$ converges in $L^1\loc(\R^2)$ to $y\mapsto\sigma' y^\perp/|y|$ for some $\sigma'=\pm1$, we get a contradiction. We conclude that in the case~\cref{prop_blowups_and_degrees_4}, $\sigma$ is the same for all the blow-up limits. This ends the proof of the proposition.
\end{proof}

\begin{proof}[Proof of \cref{coro_N}]
Using the notation of the previous proof, if $0\in\pt\Om$, then we know from
\cref{prop_unique_blow_ups} that $v_0=\pm\tau(0)$. It follows that $d(0)=0$ and we get that there is
no boundary singular point $y_j^*$. By \cref{prop_blowups_and_degrees} we always have $d(x_i^*)=1$ for $x_i^*\in \supp J$. Recalling $\sum d(x^*_i)=1-N$, the corollary follows.
\end{proof}

\begin{proof}[Proof of \cref{thm_limit_properties_3}]
\emph{Point~\cref{thm_limit_properties_iii}.} This is contained in \cref{coro_N}.\\
\emph{Point~\cref{thm_limit_properties_iv}.} We prove $\VMO$ regularity of any limit map $u$ of $(u\e)\e$ away from $\supp J$.
Let $\rho>0$ and $r_j\dw0$ and $(x_j)_j$ be a sequence of elements of $\ol\Om\sm B_\rho(\supp
J)$ such that
\begin{multline}\label{prop_VMO_1}
\lim_{j\to\infty}\dfrac1{(r_j)^4}\int_{B_{r_j}(x_j)\cap\Om_{\olr/2}}\int_{B_{r_j}(x_j)\cap\Om_{\olr/2}}|u(y)
- u(z)|\dif y\dif z\\
=\lim_{r\dw0}\sup_{\substack{x\in\ol\Om\\\dist(x,\supp J)\ge \rho }}
\dfrac1{r^4}\int_{B_r(x)\cap\Om_{\olr/2}}\int_{B_r(x)\cap\Om_{\olr/2}}|u(y) - u(z)|\dif y\dif z.
\end{multline}
We establish that the sequence on the left-hand side of \cref{prop_VMO_1} goes to zero by showing
that from any subsequence, we may extract a further subsequence which goes to zero.\\
Without relabeling, we consider an arbitrary subsequence.
We proceed as in the proof of \cref{prop_blowups_and_degrees} with $\zeta_j\coloneqq u(x_j+r_j\,\cd)$ instead
of $u(r_j\,\cd)$. With the same reasoning we obtain that, up to extraction of a further subsequence,
$\zeta_j$ converges towards a zero-state $v_0$ in~$L^1\loc(\R^2)$.\\
Moreover denoting $f_j(y)=x_j+r_j y$, we have by assumption
\[
J\zeta_j =(f_j)\pf Ju \xrightarrow{\mathrm{flat}} 0 \quad\text{ in }[\Co\loc^{0,1}(\R^2)]'.
\]
Consequently, applying \cref{lem_jacobian_degree} to the smooth regularization of the sequence
$\zeta_j$, as in the proof of~\cref{proof_prop_blowups_and_degrees_3} and with $d=0$ since
$J\zeta_j\xrightarrow{\mathrm{flat}}0$, we deduce that for almost every $r>0$,
$\deg(v_0,\pt B_r) = 0$.
From the classification of zero-states given by \cref{thm_zero_states}, we conclude that $v_0$ is
constant. Recalling that $\zeta_j\to v_0$ in $L^1(B_1)$, this implies
\begin{multline*}
\dfrac1{(r_j)^4}\int_{B_{r_j}(x_j)\cap\Om_{\olr/2}}\int_{B_{r_j}(x_j)\cap\Om_{\olr/2}}|u(y)
- u(z)|\dif y\dif z\\
=\int_{B_1\cap\lt((\Om_{\olr/2}-x_j)/r_j\rt)}\int_{B_1\cap\lt((\Om_{\olr/2}-x_j)/r_j\rt)}
|\zeta_j(y) - \zeta_j(z)|\dif y\dif z
\xrightarrow[j\to\infty]{} 0.
\end{multline*}
This concludes the proof.
%
\end{proof}

\noindent
\textbf{Acknowledgments.}

This project originated during a visit of A.~Monteil and M.~Pegon to McMaster University, and
benefited from discussions held at the Mathematisches Forschungsinstitut Oberwolfach. The authors
thank both institutions for their hospitality.
L.~Bronsard is supported by an NSERC Discovery Grant.
This research was partially funded by the French National Research Agency (ANR) under the projects ESSTOS (\url{https://doi.org/10.67599/ANR-25-CE40-4799}), STOIQUES (\url{https://doi.org/10.67599/ANR-24-CE40-2216}) and REGALE (\url{https://doi.org/10.67599/ANR-26-CE40-1076}). B.~Merlet and M.~Pegon also acknowledge the support of
the CDP C2EMPI, as well as the French State under the France-2030 programme, the
University of Lille, the Initiative d'Excellence of the University of Lille, and the
European Metropolis of Lille, for their funding and support of the R-CDP-24-004-C2EMPI
project.

\bigskip
\noindent
\textbf{Use of generative AI.}

No generative AI tools were used at any stage of the preparation of this manuscript.

\setlength{\emergencystretch}{2em}
\printbibliography

\end{document}